\documentclass[11pt]{article}
\usepackage{authblk}

\usepackage{latexsym,amsfonts,euscript,amsmath,graphicx}
\usepackage{amssymb}
\usepackage{amsthm}
\usepackage{stmaryrd}
\usepackage{mathrsfs}
\usepackage{leftidx}
\usepackage{indentfirst}
\usepackage{color}
\usepackage{diagbox}
\usepackage{longtable}
\usepackage[shortlabels]{enumitem}

\setenumerate[1]{itemsep=0pt,partopsep=0pt,parsep=\parskip,topsep=5pt}
\setdescription{itemsep=0pt,partopsep=0pt,parsep=\parskip,topsep=5pt}

\usepackage{imakeidx}
\usepackage{xr-hyper}
\usepackage{xr}
\usepackage[all]{xy}
\usepackage[pagebackref]{hyperref}
\hypersetup{
    colorlinks=false,
    linkcolor=black,
    citecolor=black,
    urlcolor=black,
    linkbordercolor={1 0 0},
    citebordercolor={0 1 0},
    urlbordercolor={0 0 1},
    pdfborder={0 0 1.2}
}
\usepackage{setspace}
\usepackage{bm}

\usepackage{tabu,multirow,multicol,makecell,booktabs,float}

\renewcommand\arraystretch{1.1}

\DeclareFontFamily{U}{mathx}{\hyphenchar\font45}
\DeclareFontShape{U}{mathx}{m}{n}{
	<5> <6> <7> <8> <9> <10> gen * mathx
	<10.95> mathx10 <12> <14.4> <17.28> <20.74> <24.88> mathx12
}{}
\DeclareSymbolFont{mathx}{U}{mathx}{m}{n}

\DeclareMathSymbol{\bigplus}{1}{mathx}{"A0}
\DeclareMathSymbol{\bigtimes}{1}{mathx}{"A1}

\usepackage{fonttable}

\makeatletter 
\@addtoreset{equation}{section}
\makeatother  

\def\la{\langle}

\newcommand{\Aut}{{\mathrm{Aut}}}

\newcommand{\Irr}{{\mathrm{Irr}}}

\newcommand{\SL}{\mathrm{SL}}
\newcommand{\SU}{\mathrm{SU}}

\newcommand{\PSp}{\mathrm{PSp}}

\newcommand{\PSL}{\mathrm{PSL}}
\newcommand{\PGL}{\mathrm{PGL}}
\newcommand{\PSU}{\mathrm{PSU}}

\newcommand{\GL}{\mathrm{GL}}

\newcommand{\bG}{{\mathbf{G}}}

\newcommand{\cE}{\mathcal{E}}
\newcommand{\Z}{\mathrm{Z}}

\newcommand{\bL}{{\mathbf{L}}}
\newcommand{\bT}{{\mathbf{T}}}

\newcommand{\C}{\mathrm{C}}

\newcommand{\cH}{\mathcal{H}}

\newcommand{\fA}{{\mathsf{A}}}
\newcommand{\fS}{{\mathsf{S}}}

\def\pmod#1{~({\rm mod}~#1)}

\let\eps=\epsilon

\let\la=\lambda

\let\eps=\epsilon

\newtheorem{lem}{ \bf Lemma}[section]

\newtheorem{pro}[lem]{\bf Proposition}
\newtheorem{thm}[lem]{\bf Theorem}
\newtheorem{rem}[lem]{\bf Remark}

\newtheorem{cor}[lem]{\bf Corollary}
\newtheorem{hy}[lem]{\bf Hypothesis}

\newtheorem{mainthm}{Theorem}

\newtheorem{maincor}[mainthm]{Corollary}

\title{Principal $p$-blocks with exactly one irreducible \\ character of degree divisible by $p$}

\author{ Fuming Jiang\footnote{School of Mathematical Sciences, Chongqing University of Technology, Chongqing, 400054, China.\\ Email: fuming.jiang@hotmail.com}, Yu Zeng\footnote{Department of Mathematics, Suzhou University of Technology, Changshu, Jiangsu, 215500, China.\\ Email: yuzeng2004@163.com}
}

\date{}
\begin{document}
	\maketitle
	\begin{abstract}
Let $p$ be a prime.
We classify the finite groups whose principal $p$-block contains exactly one irreducible character of degree divisible by $p$.
For groups with no nontrivial normal $p'$-subgroup, we also describe their Sylow $p$-subgroups and outer automizers, showing that the latter are cyclic whenever the Sylow $p$-subgroups are not normal.
As a consequence, we prove that a finite group whose principal $p$-block contains at most one irreducible character of degree divisible by $p$ has metabelian Sylow $p$-subgroups.
\end{abstract}
	
	\noindent\textbf{2020 AMS Subject Classification:} Primary: 20C15, 20D20; secondary: 20C33.
	
	\noindent\textbf{Keywords:} finite groups, principal block, character degrees.
	
	\section{Introduction}
	
	Character degrees provide a direct link between the ordinary representation theory of a finite
	group and its local structure.
	The celebrated It\^{o}--Michler theorem \cite{Ito51,Michler86} states that a prime $p$ divides no irreducible character degree of a finite group $G$ if and only if $G$ has a normal abelian Sylow $p$-subgroup (see \cite{Nav16} for related results).
	Isaacs, Moret\'{o}, Navarro, and Tiep \cite{IMNT09} studied groups with exactly one distinct irreducible character degree divisible by $p$.
	Goldstein, Guralnick, Lewis, Moret\'{o}, Navarro, and Tiep \cite{goldstein14} subsequently classified the finite groups with exactly one irreducible character of degree divisible by $p$.
	
	For the analogous question in block theory, let $B_0(G)$ denote the principal $p$-block of $G$.
	The principal-block case of Brauer's height zero conjecture, proved by Malle and Navarro \cite[Theorem~A]{malle21}, states that the Sylow $p$-subgroups of $G$ are abelian if and only if every irreducible character in $B_0(G)$ has degree prime to $p$.
	The full conjecture was settled in \cite{NMST24}.
	In this paper, we classify the finite groups whose principal $p$-block contains exactly one irreducible character of degree divisible by $p$.
	This gives a principal-block analogue of \cite[Main Theorem]{goldstein14}.
	
	Inflation identifies the irreducible characters in $B_0(G/\mathrm{O}_{p'}(G))$ with those in $B_0(G)$ and preserves their degrees.
	It therefore suffices to state the classification under the assumption $\mathrm{O}_{p'}(G)=1$.
	Recall that a $p$-group $P$ is \emph{semi-extraspecial} if $P/N$ is extraspecial for every maximal subgroup $N$ of $\mathrm{Z}(P)$.
	We write $\mathrm{PSL}_n^{\eps}(q)$ for $\mathrm{PSL}_n(q)$ when $\eps=1$ and for $\mathrm{PSU}_n(q)$ when $\eps=-1$, and use the analogous convention for $\mathrm{PGL}_n^{\eps}(q)$.
	
	\begin{mainthm}\label{thmA}
		Let $p$ be a prime, let $G$ be a finite group with $\mathrm{O}_{p'}(G)=1$, and let $P\in\mathrm{Syl}_p(G)$.
		Then the principal $p$-block of $G$ contains exactly one irreducible character of degree divisible by $p$ if and only if one of the following holds:
		\begin{enumerate}[itemsep=0pt,topsep=0pt,label=\emph{(\arabic*)}]
			\item $p=2$ and $G$ is an extraspecial $2$-group.
			\item $p=2$ and $G\cong\mathsf{S}_4$.
			\item $p=3$ and $G\cong\mathrm{ASL}_2(3)$.
			\item $G=P\rtimes H$, where $P$ is semi-extraspecial, $|H|=|P'|-1$, and $P'H$ is a doubly transitive Frobenius group.
			\item $G$ has an elementary abelian normal $p$-subgroup $V$ of order $q^2$ such that $G/V\cong\mathrm{SL}_2(q)$ and $V$ is its natural $2$-dimensional module over $\mathbb F_q$, where $q=p^a\geq4$.
			\item $p=2$, and one of the following holds: $\mathrm{PSL}_2(q)\leq G\leq\mathrm{O}^{2}(\mathrm{P\Sigma L}_2(q))$ with $(q-\eps)_2=8$ for some $\eps\in\{\pm1\}$; $\PGL_2(q)\leq G\leq\mathrm{Aut}(\mathrm{PSL}_2(q))$ with $q\geq5$ and $q\equiv\pm3\pmod8$; or $G\cong\mathsf{A}_7$ or $\mathrm{PSL}_3(4)$.
			\item $p=3$, $G$ is almost simple with socle $\mathrm{PSL}_3^{\eps}(q)$, and $G=H\mathrm{C}_G(P)$, where $H=\mathrm{PGL}_3^{\eps}(q)\leq G$, $\eps\in\{\pm1\}$, and $3\parallel q-\eps$.
			\item $p$ is odd, $G$ is almost simple, $P$ is non-abelian metacyclic of order $p^3$, and $\mathrm{N}_G(P)/P\mathrm{C}_G(P)$ is cyclic of order $p-1$.
		\end{enumerate}
	\end{mainthm}
	
	In cases (1)--(5), $B_0(G)$ is the unique $p$-block of $G$, and the classification follows from \cite[Main Theorem]{goldstein14}.
	The remaining cases are almost simple.
	
	The global classification also shows that if $G$ has exactly one irreducible character of degree divisible by $p$ and $P\in\mathrm{Syl}_p(G)$ is not normal in $G$, then $\mathrm{N}_G(P)$ is maximal in $G$ \cite[Corollary]{goldstein14}.
	This maximality conclusion fails for principal blocks.
	For example, when $G\cong\mathsf{A}_7$ and $p=2$, the normalizer $\mathrm{N}_G(P)=P\cong\mathsf{D}_8$ is not maximal in $G$.
	Theorem~\ref{thmA} nevertheless gives the following restriction on the quotient $\mathrm{N}_G(P)/P\mathrm{C}_G(P)$.
	
	\begin{maincor}\label{cor:normalizer-quotient}
		Let $p$ be a prime, let $G$ be a finite group with $\mathrm{O}_{p'}(G)=1$, and let $P\in\mathrm{Syl}_p(G)$.
		Suppose that $P$ is not normal in $G$.
		If the principal $p$-block of $G$ contains exactly one irreducible character of degree divisible by $p$, then $\mathrm{N}_{G}(P)/P\mathrm{C}_{G}(P)$ is cyclic.
	\end{maincor}
	
	\begin{rem}
		{\rm The nonnormality hypothesis above is necessary.
			In fact,
			in case (4) of Theorem~\ref{thmA}, $P\unlhd G$ and $\mathrm{N}_G(P)/P\mathrm{C}_G(P)\cong H$, where $H$ is the Frobenius complement acting regularly on $P'\smallsetminus\{1\}$ and need not be cyclic.
			For instance, \cite[Theorem~1.20]{goldstein14} constructs such groups with $H\cong\mathrm{SL}_2(3)$.}
	\end{rem}
	
	Theorem~\ref{thmA} also shows that the Sylow subgroups themselves are metabelian.
	Combining this with \cite[Theorem~A]{malle21} gives the following consequence.
	
	\begin{maincor}\label{corB}
		Let $G$ be a finite group and let $P\in\mathrm{Syl}_p(G)$.
		If the principal $p$-block of $G$ contains at most one irreducible character of degree divisible by $p$, then $P$ is metabelian.
	\end{maincor}
	
	This conclusion is related to Moret\'{o}'s conjecture \cite[Conjecture~C]{Moreto04} that the derived length of the defect group of a block is bounded in terms of the number of distinct heights of its irreducible characters.
	Cossey, Lewis, Schaeffer Fry, and Tong-Viet \cite[Theorems~1 and~4]{CLST26} bounded the derived length of a Sylow $p$-subgroup by one plus the number of irreducible characters of degree divisible by $p$, and proved the analogous bound for blocks of $p$-solvable groups in terms of the number of positive-height characters.
	In the principal block, positive height is equivalent to divisibility of the degree by $p$.
	Thus Corollary~\ref{corB} establishes the latter bound for principal blocks with at most one positive-height character, without a $p$-solvability assumption.
	
	The paper is organized as follows.
	Section~\ref{sec:Prelim} collects the required facts on characters, blocks, and finite reductive groups.
	Using the classification of finite simple groups, Sections~\ref{sec:simpleabelSyl} and~\ref{sec:simplenon-abelSyl} treat almost simple groups whose socles have abelian and non-abelian Sylow $p$-subgroups, respectively.
	In Section \ref{sec:semiregularpartition}, required facts on partitions for permutation groups are obtained.
	In Section~\ref{sec:Thm}, these ingredients yield a reduction to almost simple groups when $\mathrm{O}_p(G)=1$, while groups with $\mathrm{O}_p(G)>1$ reduce to the unique-block cases in \cite{goldstein14}.
	We then derive the corollaries.

	\section{Preliminaries}\label{sec:Prelim}

	We begin by collecting a number of preliminary notions and results that will be useful in what follows.
	Throughout the paper, $G$ denotes a finite group, $p$ and $r$ denote primes, and all characters are ordinary complex characters.
	Given a positive integer $n$ and a prime $p$, write $n_p$ for the \emph{$p$-part} of $n$, i.e., the largest power of $p$ dividing $n$, and $n_{p'}$ for the \emph{$p'$-part} $n/n_p$ of $n$.
	Furthermore, we refer to \cite{huppert67} as a source for finite group theory, and \cite{isaacsbook,navarrobook} for character theory and block theory of finite groups.

	\subsection{Notation and basic results}

	Let $G$ be a finite group.
	We write $\mathrm{Irr}(G)$ for the set of irreducible characters of $G$, $1_G$ for its principal character, and $\mathrm{cd}(G)$ for the set of irreducible character degrees of $G$.
	For a character $\chi$ of $G$, we denote by $\chi(1)$ its degree and by $\ker(\chi)$ its kernel.
	
	Let $p$ be a prime, and let $B_0(G)$ be the principal $p$-block of $G$. The set of irreducible characters in the principal block is characterized by
	\[
	\mathrm{Irr}(B_0(G))
	=\{\chi\in\mathrm{Irr}(G) \mid\sum_{g\in G^{\circ}}\chi(g)\neq 0\},
	\]
	where $G^{\circ}$ denotes the set of $p$-regular elements of $G$. We write $\mathrm{cd}(B_0(G))$ for the corresponding set of character degrees.
	
	We write $\mathrm{Irr}_p(G)$ for the subset of $\mathrm{Irr}(G)$ consisting of all irreducible characters whose degree is divisible by $p$.
	We then define $\mathrm{Irr}_p(B_0(G))$ as the intersection $\mathrm{Irr}_p(G) \cap \mathrm{Irr}(B_0(G))$, which comprises exactly the irreducible characters in the principal $p$-block with degree divisible by $p$.
	
	Let $N \unlhd G$ and let $\theta \in \mathrm{Irr}(N)$. We always identify each character in $\mathrm{Irr}(G/N)$ with its inflation to $G$, thereby viewing $\mathrm{Irr}(G/N)$ as a subset of $\mathrm{Irr}(G)$.
	We denote by $\mathrm{Irr}(G|N)$ the complement of $\mathrm{Irr}(G/N)$ in $\mathrm{Irr}(G)$, and by $\mathrm{Irr}(G |\theta)$ the set of irreducible characters of $G$ lying over $\theta$, i.e.
	\[
	\mathrm{Irr}(G|\theta)=\{ \chi\in \mathrm{Irr}(G)\mid [\chi_N,\theta]\neq 0 \}.
	\]
	The corresponding sets of character degrees are denoted by $\mathrm{cd}(G| N)$ and $\mathrm{cd}(G|\theta)$, respectively. The inertia subgroup of $\theta$ in $G$ is denoted by $G_\theta$, and we set
	$\mathrm{Irr}(B_0(G)|\theta)=\mathrm{Irr}(B_0(G))\cap \mathrm{Irr}(G|\theta)$.

	We now recall some basic facts about central products of finite groups.
	Let $H_1, H_2, \dots, H_t$ be distinct subgroups of $G$ such that $H_i$ and $H_j$ centralize each other whenever $i \neq j$.
   Write $Z=\bigcap_{i=1}^t H_i$ and assume that $G = \prod_{i=1}^{t} H_i$ and that $(\prod_{j\neq i} H_j) \cap H_i=Z$ for all $i$.
   Then we say that $G$ is the \emph{central product} of its subgroups $H_i$, and write $G = H_1 * H_2 * \cdots * H_t$.
	Note that in this case, $H_i \unlhd G$ for all $i$, and $H_i \cap H_j \leq \mathrm{Z}(G)$ whenever $i \neq j$.
	
	We next record several basic facts about principal blocks that will be used throughout the paper.

	\begin{lem}\label{basicfactsofprincipalblock}
		Let $N$ be a normal subgroup of a finite group $G$.
		Then the following hold.
		
		\begin{enumerate}[itemsep=1pt,topsep=1pt,label=\emph{(\arabic*)}]%
			\item $\mathrm{Irr}(B_0(G/N))\subseteq \mathrm{Irr}(B_0(G))$.
			\item If $p\nmid |N|$, then $\mathrm{Irr}(B_0(G/N))=\mathrm{Irr}(B_0(G))$.
			\item For every $\theta\in \mathrm{Irr}(B_0(N))$, there exists some $\chi \in \mathrm{Irr}(B_0(G))$ lying over $\theta$.
			\item For every $\chi \in \mathrm{Irr}(B_0(G))$, every irreducible constituent of $\chi_N$ lies in $\mathrm{Irr}(B_0(N))$.
			\item Suppose that $B_0(G)$ is the unique block of $G$ covering $B_0(N)$.
			Then $\mathrm{Irr}(G|\theta) \subseteq \mathrm{Irr}(B_0(G))$ for every $\theta \in \mathrm{Irr}(B_0(N))$.
			This hypothesis holds, for instance, if $G/N$ is a $p$-group or if $\mathrm{C}_G(P)\leq N$ for some $P\in \mathrm{Syl}_{p}(N)$.
			\item Suppose that $G$ is the central product of its subgroups $H_i$ for $1 \leq i\leq t$.
			Let $Z = \bigcap_{i=1}^{t} H_i$, and let $\lambda\in \mathrm{Irr}(Z)$.
			If $Z$ is a $p$-group,
			then there is a natural bijection
			\[
			\Lambda_\la\colon \mathrm{Irr}(B_0(H_1)|\lambda)\times \mathrm{Irr}(B_0(H_2)|\lambda) \times  \cdots \times\mathrm{Irr}(B_0(H_t)|\lambda) \rightarrow \mathrm{Irr}(B_0(G)|\lambda)
			\]
			satisfying
			\[
			\Lambda_{\lambda}(\alpha_1,\alpha_2,\dots,\alpha_t)(h_1h_2\cdots h_t)=\alpha_1(h_1)\alpha_2(h_2)\cdots\alpha_t(h_t)
			\]
			for all $\alpha_i\in \mathrm{Irr}(B_0(H_i)|\lambda)$ and $h_i\in H_i$.
			In particular, $\Lambda_{\lambda}(\alpha_1,\alpha_2,\dots,\alpha_t)(1)=\prod_{i=1}^{t} \alpha_i(1)$.
		\end{enumerate}
	\end{lem}
	
	\begin{proof}
		Part (1) follows because $B_0(G)$ dominates $B_0(G/N)$ (see \cite[pp.~198--199]{navarrobook}).
		Parts (2)--(4) follow from \cite[Theorems~9.9, 9.4, and 9.2]{navarrobook}, respectively.
		Part (5) follows from \cite[Corollary~9.6]{navarrobook} and \cite[Lemma~3.1]{NT12}, while part (6) is \cite[Lemma~4.1]{malle23}.
	\end{proof}

	In the following, we denote $\Lambda_{\lambda}(\alpha_1,\alpha_2,\dots,\alpha_t)$ in the above lemma simply by $\alpha_1* \alpha_2* \cdots* \alpha_t$ for every $\lambda\in \mathrm{Irr}(Z)$ and $\alpha_i\in \mathrm{Irr}(B_0(H_i)|\lambda)$.

	We will also use the Alperin--Dade theory of isomorphic blocks.

	\begin{lem}\label{isoblock}
		Let $N$ be a normal subgroup of a finite group $G$, and let $p$ be a prime.
		Assume that $G/N$ has order coprime to $p$ and that $G=N \mathrm{C}_{G}(P)$ for some $P\in \mathrm{Syl}_{p}(N)$.
		Then restriction of characters defines a bijection between $\mathrm{Irr}(B_{0}(G))$ and $\mathrm{Irr}(B_{0}(N))$.
	\end{lem}
	\begin{proof}
		This is a well-known result: the case where $G/N$ is solvable was proved in \cite{Isomorphicblocks1}, and the general case was established in \cite{Isomorphicblocks}.
	\end{proof}

	The following lemma may be regarded as an analog of Gallagher's theorem for the principal block.
A proof can be found in \cite[Lemma~2.1]{giannelli22}.
	
	\begin{lem}\label{lem: galagher for B0}
		Let $N$ be a normal subgroup of a finite group $G$, and let $\theta \in \mathrm{Irr}(B_0(N))$.
		If $\theta$ extends to $\chi \in \mathrm{Irr}(B_0(G))$, then $\{\beta \chi \mid \beta \in \mathrm{Irr}(B_0(G/N))\} \subseteq \mathrm{Irr}(G|\theta) \cap \mathrm{Irr}(B_0(G))$.
	\end{lem}

	The following result constructs characters of a group from characters of its normal subgroups.
A proof can be found in \cite[Lemma~2.2]{giannelli22}.

	\begin{lem}\label{lem: induction in B0}
		Let $G$ be a finite group, and let $N=S_1\times\cdots\times S_t\unlhd G$, where the subgroups $S_i$ are transitively permuted by $G$ via conjugation.
		Set $S=S_1$.
		Suppose there exists $\alpha\in\mathrm{Irr}(\mathrm{N}_G(S)/\mathrm{C}_G(S))$ lying in the principal block with $S\nleq\ker(\alpha)$.
		Then $\alpha^G\in\mathrm{Irr}(B_0(G))$.
	\end{lem}

	For any element $g$ of a finite group $G$ and any prime $p$, there exist a unique $p$-element $g_p\in G$ and a unique $p'$-element $g_{p'}\in G$ such that $g = g_p g_{p'} = g_{p'} g_p$.
	Here $g_p$ and $g_{p'}$ are called the $p$-part and $p'$-part of $g$, respectively.
	A proof can be found in \cite[Lemma 8.18]{isaacsbook}.
	
	\begin{lem}\label{extendcharinprincipalblock}
		Let $N$ be a normal subgroup of a group $G$.
		\begin{enumerate}[itemsep=1pt,topsep=1pt,label=\emph{(\arabic*)}]%
			\item Suppose that $G/N$ is abelian.
			Then the following hold.
			\begin{enumerate}[\rm (i)]
				\item If $\theta \in \mathrm{Irr}(B_0(N))$ extends to $G$, then $\theta$ extends to some character $\chi \in \mathrm{Irr}(B_0(G))$.
				\item $|\mathrm{cd}(G|\alpha)|=1$ for every $\alpha\in \mathrm{Irr}(N)$, and $\mathrm{cd}(B_0(G))=\bigcup_{\alpha\in \mathrm{Irr}(B_0(N))} \mathrm{cd}(G|\alpha)$.
			\end{enumerate}
			\item Let $\lambda=\lambda_p$ be a linear character  in $\mathrm{Irr}(B_0(N))$.
			If $\lambda$ extends to $G$, then $\lambda$ extends to some character $\chi \in \mathrm{Irr}(B_0(G))$.
			\item Assume that $\mathrm{Irr}_p(B_0(N))\neq \varnothing$.
			Then the number of $G$-orbits on $\mathrm{Irr}_p(B_0(N))$ is at most $|\mathrm{Irr}_p(B_0(G))|$.
		\end{enumerate}
	\end{lem}
	\begin{proof}
		(1) By Gallagher's theorem \cite[Corollary 6.17]{isaacsbook}, every character in $\mathrm{Irr}(G|\theta)$ is an extension of $\theta$.
		Therefore, (1)(i) follows immediately from Lemma \ref{basicfactsofprincipalblock}(3).
		
		We now prove (1)(ii).
		For any $\alpha \in \mathrm{Irr}(N)$, since $G/N$ is abelian, all characters in $\mathrm{Irr}(G |\alpha)$ have the same degree (see, e.g., \cite[Problem~6.2]{isaacsbook}).
		Applying Lemma~\ref{basicfactsofprincipalblock}(3,4), we obtain
		\[
		\mathrm{cd}(B_0(G)) = \bigcup_{\alpha \in \mathrm{Irr}(B_0(N))} \mathrm{cd}(G |\alpha).
		\]

		(2) Let $\alpha\in \mathrm{Irr}(G)$ be an extension of $\lambda$.
		Since $\alpha(1)=1$, we write $\alpha=\alpha_p \alpha_{p'}$.
		Since $\lambda=\alpha_N=(\alpha_p)_N (\alpha_{p'})_N$, a comparison of the orders of $\lambda$ and $(\alpha_p)_N (\alpha_{p'})_N$ yields $\lambda=(\alpha_p)_N$.
		Consequently, $\chi=\alpha_p\in \mathrm{Irr}(B_0(G/G')) \subseteq \mathrm{Irr}(B_0(G))$ is an extension of $\lambda$.
		
		(3) For each $G$-orbit $\{\theta^g \mid g\in G\} \subseteq \mathrm{Irr}_p(B_0(N))$, Clifford's theorem and Lemma \ref{basicfactsofprincipalblock}(3) guarantee the existence of some $\chi\in \mathrm{Irr}_p(B_0(G))$ lying over this orbit.
		For $\alpha,\beta\in\mathrm{Irr}(G)$, observe that $\alpha\neq\beta$ whenever $\alpha_N\neq\beta_N$.
		We therefore conclude that the number of $G$-orbits on $\mathrm{Irr}_p(B_0(N))$ is at most $|\mathrm{Irr}_p(B_0(G))|$.
	\end{proof}

	\subsection{Finite reductive groups}

	We now assemble some standard facts on finite reductive groups and on automorphism machinery needed for the simple groups of Lie type considered later.
	For further details, we refer to \cite{carterbook,CE04,GeckMalle,MT11}.

	Throughout this subsection, let $\mathbf{G}$ be a connected reductive group defined over $\mathbb{F}$, an algebraic closure of a field of positive characteristic $r$, and let $F: \mathbf{G}\longrightarrow\mathbf{G}$ be a Steinberg endomorphism endowing $\mathbf{G}$ with an $\mathbb{F}_q$-structure for some power $q$ of $r$.
	The fixed-point group $G:=\mathbf{G}^F$ is called a \emph{finite reductive group}.
	By abuse of notation, we also refer to the pair $(\mathbf{G},F)$ as a finite reductive group.
	Let $(\mathbf{G}^*,F^*)$ be in duality with $(\mathbf{G},F)$, and set $G^*:=(\mathbf{G}^*)^{F^*}$.

	For the remainder of the paper, we adopt the following convention for finite simple groups of Lie type other than the Tits group ${}^2F_4(2)'$.

	\begin{hy}\label{hy}
		{\rm Let $S$ be a finite simple group of Lie type in characteristic $r$.
			Thus, $S=[G,G]$, where $G=\mathbf{G}^F$, $\mathbf{G}$ is a suitably chosen simple algebraic group of adjoint type over $\mathbb F$, and $F$ is a Steinberg endomorphism such that $F^\eta$, for some $\eta\in\{1,2\}$, is a Frobenius endomorphism defining an $\mathbb F_{q^\eta}$-rational structure on $\mathbf{G}$, where $q^\eta$ is a power of $r$.
			We further require that $r\nmid |G:S|$ (this excludes the Tits group ${}^2\!F_4(2)'$).
			
			Let $(\mathbf{G}^*,F^*)$ be dual to $(\mathbf{G},F)$, and set $G^*:=(\mathbf{G}^*)^{F^*}$.
			We say that $S$, $G$, and $G^*$ are finite groups of Lie type defined over $\mathbb F_{q^\eta}$ in defining characteristic $r$.
			When $\eta=2$, we call $F$ \emph{very twisted} and refer to $S$ (resp., $G$ and $G^*$) as a Suzuki or Ree group.
		}
	\end{hy}

	\subsubsection{Automorphisms}\label{sec: auto}\label{sec: auto gls}
	
	Let $\mathbf{G}$, $F$, $G$, $\mathbf{G}^*$, $F^*$, and $G^*$ be as above.
	We first recall the notion of dual automorphisms from \cite[Section~2.4]{cabanes13}.
	If $\widetilde\sigma:\mathbf{G}\longrightarrow\mathbf{G}$ is a bijective morphism of algebraic groups satisfying $\widetilde\sigma F=F\widetilde\sigma$, then its restriction $\sigma:=\widetilde\sigma|_G$ is an automorphism of $G=\mathbf{G}^F$.
	We denote by $\Aut_{\mathbb F}(G)$ the group of automorphisms obtained in this way, and define $\Aut_{\mathbb F}(G^*)$ similarly.
	
	Duality of isogenies gives a group isomorphism
	\begin{equation}\label{dual}
		\Aut_{\mathbb{F}}(G)/\mathrm{Inn}(\mathbf{G}_{\mathrm{ad}}^F)
		\cong
		\Aut_{\mathbb{F}}(G^*)/\mathrm{Inn}(\mathbf{G}_{\mathrm{ad}}^{*F^*}).
	\end{equation}
	We use the term \emph{dual automorphisms} in the sense of
\cite[Definition~2.1]{cabanes13}, and denote a dual
automorphism of $\sigma$ by $\sigma^*$.

		We now assume Hypothesis~\ref{hy}.
		We describe the automorphisms of $G$ and $G^*$ using the standard representatives in \cite[Section~2.5]{cfsg3}.
		Conjugation identifies $G$ with the group of inner-diagonal automorphisms of $S$ by \cite[Lemma~2.5.8(a) and Definition~2.5.10]{cfsg3}.
		Choose an $F$-stable maximal torus $\mathbf{T}$ contained in an $F$-stable Borel subgroup $\mathbf{B}$, together with Chevalley generators $x_\alpha(t)$ for $\alpha\in\Phi=\Phi(\mathbf{G},\mathbf{T})$, so that $F$ is in standard form as in \cite[Theorem~2.2.3]{cfsg3}, and let $\Delta$ be the corresponding base.
		The standard field endomorphism $\widetilde F_r$ is given by
		\[
		\widetilde F_r(x_\alpha(t))=x_\alpha(t^r)
		\qquad(\alpha\in\Phi,\ t\in\mathbb F).
		\]
		It commutes with $F$, and we write $F_r=\widetilde F_r|_G$.
		If $F$ is not very twisted, write $F=\widetilde F_r^m\widetilde\gamma_0$, where $m\geq1$ and $\widetilde\gamma_0$ is induced by a symmetry $\gamma_0$ of $\Delta$.
		
		For $(\mathbf{G},r)$ of type $(B_2,2)$, $(F_4,2)$, or $(G_2,3)$, let $\widetilde g:\mathbf{G}\longrightarrow\mathbf{G}$ be the exceptional isogeny given by
			\[
			\widetilde g(x_\alpha(t))=
			\begin{cases}
				x_{\rho(\alpha)}(t),&\text{if $\alpha$ is long},\\
				x_{\rho(\alpha)}(t^r),&\text{if $\alpha$ is short},
			\end{cases}
			\qquad(\alpha\in\Phi,\ t\in\mathbb F),
			\]
			where $\rho$ is the angle-preserving permutation of $\Phi$ that exchanges long and short roots and preserves $\Delta$.
			By \cite[Theorem~1.15.4(b)]{cfsg3}, we have $\widetilde g^{\,2}=\widetilde F_r$.
			In standard form, $F$ is a power of $\widetilde F_r$ in the untwisted case and has the form $F=\widetilde F_r^m\widetilde g$ with $m\geq0$ in the very twisted case (see \cite[Theorem~2.2.3]{cfsg3}).
			Thus $\widetilde g$ commutes with $F$, and we set $g:=\widetilde g|_G\in\Aut_{\mathbb F}(G)$, so that $g^2=F_r$.
		
		If $F$ is untwisted, let $\Gamma_S$ be the set of graph representatives in \cite[Theorem~2.5.1(d)]{cfsg3}, viewed as automorphisms of $G$ through Lemma~\ref{lem: ad auto}.
		The ordinary representatives are restrictions to $G$ of the standard algebraic automorphisms $\widetilde\gamma$ induced by Dynkin-diagram symmetries $\gamma$, characterized by $\widetilde\gamma(x_\alpha(t))=x_{\gamma(\alpha)}(t)$ for $\alpha\in\pm\Delta$ and $t\in\mathbb F$.
		In the three exceptional untwisted families, $\Gamma_S$ also contains $g$.
		If $F$ is twisted or very twisted, set $\Gamma_S=\{1\}$, since the corresponding graph representatives give no additional automorphisms beyond $\langle F_r\rangle$ (see \cite[Lemmas~2.5.5(b) and~2.5.8(c)]{cfsg3}).
		Since $F_r$ commutes with every element of $\Gamma_S$, we set
		\begin{equation}\label{eq:fr}
			\Gamma:=\langle\Gamma_S\rangle,\qquad E:=\langle F_r\rangle\Gamma.
		\end{equation}
		In the three exceptional untwisted families, $E$ is cyclic and $|E:\langle F_r\rangle|=2$ by \cite[Theorem~2.5.12(e)]{cfsg3}.
		
		We construct $F_r^*$ and $\Gamma^*$ on $G^*$ in the same way, using compatible Chevalley generators for the dual root system, and set $E^*:=\langle F_r^*\rangle\Gamma^*$.
		By \cite[Theorems~2.5.12(a) and~2.5.14]{cfsg3} and Lemma~\ref{lem: ad auto}, we may identify
		\begin{equation}\label{eq:autg}
			\Aut(S)=\Aut(G)=G\rtimes E.
		\end{equation}
		Similarly,
		\begin{equation}\label{eq:autg*}
			\Aut(G^*)=\mathbf{G}_{\mathrm{ad}}^{*F^*}\rtimes E^*,
		\end{equation}
		where $\mathbf{G}_{\mathrm{ad}}^{*F^*}$ is identified with its faithful image in $\Aut(G^*)$.
		By Lemma~\ref{lem: ad auto}, every automorphism of $G$ or $G^*$ is induced by a bijective morphism of the corresponding algebraic group commuting with $F$ or $F^*$, respectively.

		We choose dual representatives induced by dual isogenies as in \cite[Definition~2.1]{cabanes13}.
		The field representatives $F_r$ and $F_r^*$ are dual, and for an ordinary diagram symmetry $\gamma$ we take $\gamma^*=(\gamma^\vee)^{-1}$, where $\gamma^\vee$ is the corresponding symmetry of the dual base (see \cite[Section~2.4]{spath25}).
		For the exceptional representatives, choose dual bijective morphisms and then restrict them to the finite groups.
		With these choices, duality gives an anti-isomorphism
		\begin{equation}\label{eq:dual field graph}
			*:E\longrightarrow E^*,\qquad \sigma\longmapsto\sigma^*,
			\qquad
			(\sigma_1\sigma_2)^*=\sigma_2^*\sigma_1^*.
		\end{equation}
			Taking inverses gives the associated group isomorphism $\sigma\mapsto\sigma^{*-1}$ from $E$ onto $E^*$, where $\sigma^{*-1}:=(\sigma^*)^{-1}$.
		Passing to the quotients by inner-diagonal automorphisms gives an isomorphism as in \eqref{dual}.
		If $G$ is not of untwisted type $D_4$, then $E$ and $E^*$ are abelian by \cite[Theorem~2.5.12(d)--(f)]{cfsg3}, so $\sigma\mapsto\sigma^*$ is itself a group isomorphism.
		
		When referring to an individual automorphism as a field automorphism, we use \cite[Definition~2.5.13]{cfsg3}.
		For untwisted groups and Suzuki--Ree groups, a field automorphism of $S$ is an $\Aut(S)$-conjugate of an element of $\langle F_r\rangle$.
		For a twisted (Steinberg) group, let $d\in\{2,3\}$ be the order of the diagram twist.
		In this case, a field automorphism is an $\Aut(S)$-conjugate of an element of $\langle F_r\rangle$ whose order is relatively prime to $d$.
		Under the same definition, the exceptional representatives in $E\setminus\langle F_r\rangle$ are called graph-field automorphisms.

	We finish with three results that will be used later.

\begin{lem}\label{lem: ad auto}
Assume Hypothesis~\ref{hy}.
Then restriction to $S$ induces a group isomorphism $\Aut(G)\cong\Aut(S)$.
Moreover, $\Aut_{\mathbb{F}}(G)=\Aut(G)$ and $\Aut_{\mathbb{F}}(G^*)=\Aut(G^*)$.
\end{lem}

	\begin{proof}
		Since $S$ is characteristic in $G$, restriction defines a homomorphism $\iota:\Aut(G)\longrightarrow\Aut(S)$.
		Suppose that $\sigma\in\ker(\iota)$.
		For $g\in G$ and $s\in S$, since $g^{-1}sg\in S$, we have $g^{-1}sg=\sigma(g)^{-1}s\sigma(g)$.
		Hence $\sigma(g)g^{-1}\in \mathrm{C}_G(S)$.
		As $G$ is almost simple with socle $S$, we have $\C_G(S)=1$, and therefore $\sigma=1$.
		Thus $\iota$ is injective.
		
		Now let $\tau\in\mathrm{Aut}(S)$.
		Since $G\unlhd \mathrm{Aut}(S)$, conjugation by $\tau$ preserves $G$ and therefore induces an automorphism of $G$ whose restriction to $S$ is exactly $\tau$.
		Hence $\iota$ is surjective, and we conclude that $\iota$ is a group isomorphism.

		By \cite[p.~120]{carterbook} and \cite[Theorem~2.2.7(b)]{cfsg3}, the dual group $\mathbf{G}^*$ is simply connected and $G^*/\mathrm{Z}(G^*)$ is non-abelian simple.
		Hence $\Aut_{\mathbb{F}}(G^*)=\Aut(G^*)$ by \cite[Section~2.4]{cabanes13}.
		It remains to show that $\mathrm{Aut}_\mathbb{F}(G) = \mathrm{Aut}(G)$.
		Since $\mathrm{Aut}_\mathbb{F}(G)$ is a subgroup of $\mathrm{Aut}(G)$, it suffices to show that $|\mathrm{Aut}_\mathbb{F}(G)| = |\mathrm{Aut}(G)|$.
		By \cite[Theorem 2.5.14(d)]{cfsg3}, we have $\mathrm{Aut}(G^*) \cong \mathrm{Aut}(G^*/\mathrm{Z}(G^*))$, and the equality $|\mathrm{Aut}(G^*/\mathrm{Z}(G^*))| = |\mathrm{Aut}(S)|$ holds by \cite[Page 120]{carterbook} and \cite{atlas}.
		From the isomorphism $\mathrm{Aut}(G) \cong \mathrm{Aut}(S)$ established above, we obtain
		\[
		|\mathrm{Aut}(G)| =|\mathrm{Aut}(S)|= |\mathrm{Aut}(G^*)| = |\mathrm{Aut}_\mathbb{F}(G^*)|.
		\]
		Together with the isomorphism \eqref{dual} and the equality $|\mathrm{Inn}(\mathbf{G}_{\mathrm{ad}}^F)|=|\mathrm{Inn}(\mathbf{G}_{\mathrm{ad}}^{*F^*})|$  (see, e.g., \cite[Proposition 4.4.4]{carterbook}), which yields $|\mathrm{Aut}_\mathbb{F}(G)| = |\mathrm{Aut}_\mathbb{F}(G^*)|$, we conclude $|\mathrm{Aut}_\mathbb{F}(G)| = |\mathrm{Aut}(G)|$.
	\end{proof}
	
	\begin{lem}\label{lem: auts/g p-closed}
		Assume Hypothesis~\ref{hy}.
		Then $\Aut(S)/G$ has a normal Sylow $p$-subgroup provided that one of the following conditions holds:
		\begin{enumerate}[label={\rm(\arabic*)}]
			\item $p>2$;
			\item $S$ has an abelian Sylow $p$-subgroup.
		\end{enumerate}
	\end{lem}
	
	\begin{proof}
		Set $X:=\Aut(S)/G$.
		If $X$ is abelian, the conclusion is immediate.
		Suppose that $X$ is non-abelian.
		By \cite[Theorem~2.5.12]{cfsg3}, this can occur only for an untwisted simple group $S=D_4(r^f)$, in which case $X\cong\mathsf{C}_f\times\mathsf{S}_3$.
		Its Fitting subgroup is $\mathrm{F}(X)\cong\mathsf{C}_f\times\mathsf{C}_3$ and has index $2$ in $X$.
		If $p>2$, a Sylow $p$-subgroup of $X$ is contained in $\mathrm{F}(X)$; since $\mathrm{F}(X)$ is nilpotent, its Sylow $p$-subgroup is characteristic in $\mathrm{F}(X)$ and hence normal in $X$.
		
		Suppose now that $S$ has an abelian Sylow $p$-subgroup.
		If $p=2$, Walter's classification \cite[Theorem~I]{walter69} excludes the above untwisted group of type $D_4$.
		Hence either $X$ is abelian or $p>2$, and the assertion follows from the preceding paragraph.
	\end{proof}

	\begin{lem}\label{lem: ZG*=G/S}
		Assume Hypothesis \ref{hy}.
		Let $\mathbf{G}_{\mathrm{ad}}^*$ denote the adjoint-type simple algebraic group corresponding to $\mathbf{G}^*$.
		Then the following hold.
		\begin{enumerate}[\rm (1)]
			\item $(\mathbf{G},F)$, $(\mathbf{G}^*,F^*)$ and $(\mathbf{G}_{\mathrm{ad}}^*,F^*)$ have the same generic order,
			and
			\[
			G/S\cong\mathrm{Z}(G^*)\cong\mathbf{G}_{\mathrm{ad}}^{*F^*}/[\mathbf{G}_{\mathrm{ad}}^{*F^*},\mathbf{G}_{\mathrm{ad}}^{*F^*}].
			\]
			In particular, $|G|=|G^*|=|\mathbf{G}_{\mathrm{ad}}^{*F^*}|$.
			\item Let $p\neq r$ be a prime.
			If $p\nmid|G/S|$, then the Sylow $p$-subgroups of $G$, $G^*$, and $\mathbf{G}_{\mathrm{ad}}^{*F^*}$ are isomorphic.
		\end{enumerate}
	\end{lem}
	\begin{proof}
		Since $\mathbf{G}$ is adjoint, $\mathbf{G}^*$ is simply connected.
		Note that $G^*$ is quasi-simple by \cite[Theorem 2.2.7]{cfsg3}, whence $G/S\cong \mathrm{Z}(G^*)\cong \mathbf{G}_{\mathrm{ad}}^{*F^*}/[\mathbf{G}_{\mathrm{ad}}^{*F^*},\mathbf{G}_{\mathrm{ad}}^{*F^*}]$ by \cite[Remark 4.6]{NT13} and \cite[Theorem 2.5.12(c)]{cfsg3}.
		Moreover, \cite[Proposition 4.4.4]{carterbook} and \cite[Proposition 24.21]{MT11} yield that $(\mathbf{G},F)$, $(\mathbf{G}^*,F^*)$ and $(\mathbf{G}_{\mathrm{ad}}^*,F^*)$ have the same generic order.

		Suppose now that $r\neq p\nmid |G/S|$.
		If $S$ is not a Chevalley group of type $B_n$ or $C_n$, then part (2) follows from part (1), since $S\cong G^*/\mathrm{Z}(G^*)$ and $G\cong \mathbf{G}_{\mathrm{ad}}^{*F^*}$ (see \cite[Page~120]{carterbook}).
		We may therefore assume that $S$ is a Chevalley group of type $B_n$ or $C_n$.
		By part (1), it suffices to show that the finite simple groups $B_n(q)$ and $C_n(q)$ have isomorphic Sylow $p$-subgroups, and the result follows from the main results of \cite{weir55,carter64}.
	\end{proof}

	\subsubsection{Lusztig's parametrization}
	
	Let $\mathbf{G}$, $F$, $G$, $\mathbf{G}^*$, $F^*$ and $G^*$ be as above.
	There is a natural bijection between $G$-conjugacy classes of pairs $(\mathbf{T},\theta)$, where $\mathbf{T}\leq\mathbf{G}$ is an $F$-stable maximal torus and $\theta\in\mathrm{Irr}(\mathbf{T}^F)$, and $G^*$-conjugacy classes of pairs $(\mathbf{T}^*,s)$, where $\mathbf{T}^*\leq\mathbf{G}^*$ is an $F^*$-stable maximal torus and $s\in{\mathbf{T}^*}^{F^*}$ (see \cite[\S~2.5 and Definition~2.6.1]{GeckMalle}).

	For every $F$-stable Levi subgroup $\mathbf{L}$ of a parabolic subgroup $ \mathbf{P} $ of $\mathbf{G}$, Deligne and Lusztig have defined linear maps
	\[
	R_{\mathbf{L}\leq \mathbf{P}}^{\mathbf{G}} : \mathbb{Z}\Irr(\mathbf{L}^F) \longrightarrow \mathbb{Z}\Irr(\mathbf{G}^F), \quad {}^*\!R_{\mathbf{L}\leq \mathbf{P}}^{\mathbf{G}} : \mathbb{Z}\Irr(\mathbf{G}^F) \longrightarrow \mathbb{Z}\Irr(\mathbf{L}^F),
	\]
	called \emph{Deligne--Lusztig induction} and \emph{restriction},
	which are mutually adjoint with respect to the standard inner product of characters.
	In the cases considered in this paper, these maps are independent of the choice of parabolic subgroup $\mathbf{P}$,
	so we will omit $\mathbf{P}$ and write simply $R_{\mathbf{L}}^{\mathbf{G}}$ and ${}^*\!R_{\mathbf{L}}^{\mathbf{G}}$.

	Deligne--Lusztig induction allows one to define the \emph{Lusztig-series} of a semisimple element $s \in G^*$ as the subset
	\[
	\mathcal{E}(G, s) := \{\chi \in \Irr(G) \mid  \chi~\text{is an irreducible constituent of}~R_{\mathbf{T}}^{\mathbf{G}}(\theta)  \text{ for some } (\mathbf{T}, \theta)\}
	\]
	of $\Irr(G)$, where $(\mathbf{T},\theta)$ runs over pairs dual to $(\mathbf{T}^*,s)$, with $\mathbf{T}^*$ an $F^*$-stable maximal torus of $\mathbf{G}^*$ containing $s$.
	By \cite[Theorem 2.6.2]{GeckMalle}, these series form a partition
	\begin{equation}\label{eq_1}
		\Irr(G) = \bigsqcup_{s} \mathcal{E}(G, s)
	\end{equation}
	of $ \Irr(G) $, where the disjoint union runs over semisimple elements $s \in G^*$ up to $G^*$-conjugacy.
	The irreducible constituents of $R_{\mathbf{T}}^{\mathbf{G}}(1)$, as $\mathbf{T}$ runs over all $F$-stable maximal tori of $\mathbf{G}$, are called \emph{unipotent characters} of $G$, and they form the series $\mathcal{E}(G, 1)$.
	
	For a semisimple element $s\in G^*$ with connected algebraic centralizer $\mathrm{C}_{\mathbf{G}^*}(s)$, Lusztig's Jordan decomposition gives a bijection (see \cite[Theorem~2.6.22 and Remark~2.6.23]{GeckMalle})
	\[
	\Psi_s : \mathcal{E}(G, s) \stackrel{1 - 1}{\longrightarrow} \mathcal{E}(\mathrm{C}_{G^*}(s), 1)
	\]
	between the Lusztig series $\mathcal{E}(G, s)$ and the set of unipotent characters of $ \mathrm{C}_{G^*}(s) $, such that the character degrees satisfy
	\[
	\chi(1) = |G^*:\mathrm{C}_{G^*}(s)|_{r'} \cdot \Psi_s(\chi)(1), \quad \text{for all } \chi \in \mathcal{E}(G, s).
	\]
	We call the preimage of the principal character of $\C_{G^*}(s)$ under $\Psi_s$ the \emph{semisimple} character in $\mathcal{E}(G,s)$, denoted $\chi_s$.
	In particular, $\chi_{s}(1)=|G^*:\C_{G^{*}}(s)|_{r'}$.
	
	Assume Hypothesis~\ref{hy}, and let $E$, $E^*$, and the standard dual representative $\sigma^*$ of $\sigma\in E$ be as in the subsubsection \ref{sec: auto}.
	We next record the compatibility of Lusztig's parametrization of $\mathrm{Irr}(G)$ with the field and graph automorphisms introduced above.
	For $\sigma\in E$ and a semisimple element $s\in G^*$, use the convention $\chi^{\sigma}:=\chi\circ\sigma^{-1}$, so that $\chi^\sigma(g)=\chi(\sigma^{-1}(g))$ for $g\in G$, and write $\mathcal{E}(G,s)^\sigma:=\{\chi^\sigma\mid\chi\in\mathcal{E}(G,s)\}$.
	Then \cite[(2.9)]{spath25} gives
	\begin{equation}\label{eq: auto acts on Lusz series}
		\mathcal{E}(G,s)^\sigma
		=\mathcal{E}\bigl(G,\sigma^{*-1}(s)\bigr).
	\end{equation}

	\subsubsection{Principal blocks}

	Let $\mathbf{G}$, $F$, $G$, $\mathbf{G}^*$, $F^*$ and $G^*$ be as above.
	Fix a prime $p\neq r$.
	For each semisimple $p'$-element $s\in G^*$, we define
	\begin{equation}\label{eq_2}
		\mathcal{E}_p(G, s) := \bigcup_{t} \mathcal{E}(G, t),
	\end{equation}
	where the union is taken over all semisimple elements $t\in G^*$ satisfying $t_{p'} = s$.
	
	For semisimple $p'$-elements $s, s' \in G^*$, the sets $\mathcal{E}_p(G, s)$ and $\mathcal{E}_p(G, s')$ either coincide or are disjoint.
	Precisely, $\mathcal{E}_p(G, s) = \mathcal{E}_p(G, s')$ if and only if $s$ and $s'$ are $G^*$-conjugate.
	Since every semisimple element $t\in G^*$ admits a unique decomposition $t = t_{p'}t_p$ into commuting $p'$-part and $p$-part,
	it follows by (\ref{eq_1}) and (\ref{eq_2}) that
	\[
	\mathrm{Irr}(G)=\bigsqcup_{s} \mathcal{E}_p(G,s),
	\]
	where $s$ runs over a set of representatives for the $G^*$-conjugacy classes of semisimple $p'$-elements of $G^*$.

	By a classical result of Brou\'e and Michel \cite[Theorem 2.2]{broue89}, supplemented by work of Hiss \cite{hiss90}, each subset $\mathcal{E}_p(G,s)$ is a union of $\mathrm{Irr}(B)$ for some $p$-blocks $B$ of $G$ such that $\mathrm{Irr}(B)\cap \mathcal{E}(G,s)\neq \varnothing$ (see also \cite[Theorem 9.12]{CE04}).

	A $p$-block of $G$ is called \emph{unipotent} if it contains a unipotent character.
	By the preceding result, $\mathcal{E}_p(G,1)$ is the disjoint union of $\mathrm{Irr}(B)$ over the unipotent $p$-blocks $B$ of $G$.
	Since the principal character is unipotent, the principal $p$-block $B_0(G)$ is unipotent.
	If $G$ has exactly one unipotent $p$-block, then $\mathrm{Irr}(B_0(G))=\mathcal{E}_p(G,1)$.

	Assume Hypothesis \ref{hy}.
	We will frequently make use of the following properties of semisimple characters.

	\begin{lem}\label{lem:semisimple character}
		Assume Hypothesis \ref{hy}.
		Let $p$ be a prime distinct from $r$.
		Let $s$, $s_1$ and $s_2$ be semisimple elements of $G^*$, and let $\chi_s$, $\chi_{s_1}$ and $\chi_{s_2}$ denote the corresponding semisimple characters of $G$.
		Then the following hold.
		\begin{enumerate}[itemsep=1pt,topsep=1pt,label=\emph{(\arabic*)}]%
			\item If $s$ is a $p$-element, then $\chi_s\in \mathrm{Irr}(B_0(G))$.
			Furthermore, every irreducible constituent of $(\chi_s)_S$ lies in $\mathrm{Irr}(B_0(S))$.
			\item If $s$ is not $G^*$-conjugate to $sz$ for any nontrivial $z\in \mathrm{Z}(G^*)$, then every character $\chi\in\cE(G,s)$ restricts irreducibly to $S$.
			In particular, this condition holds whenever $\operatorname{gcd}(o(s),|\mathrm{Z}(G^*)|)=1$.
			\item Let $ \sigma\in  \mathrm{Aut}(S)$ and set $\theta_i = (\chi_{s_i})_S$.
			If $\operatorname{gcd}(o(s_i),|\mathrm{Z}(G^*)|)=1$ for $i=1,2$,
			then $\chi_{s_1}^{\sigma}=\chi_{s_2}$ if and only if $\theta_1^{\sigma}=\theta_2$.
		\end{enumerate}
	\end{lem}
	\begin{proof}
		Parts (1) and (2) follow directly from \cite[Proposition 2.9]{NT16realgroup}.

		We now prove part (3).
		Since $\operatorname{gcd}(o(s_i),|\mathrm{Z}(G^*)|)=1$, by part (2), $\theta_i\in \mathrm{Irr}(S)$.
		Clearly, $\chi_{s_1}^{\sigma}=\chi_{s_2}$ implies $\theta_1^{\sigma}=\theta_2$.
		Conversely, assume $\theta_1^\sigma = \theta_2$.
		As $G\unlhd \mathrm{Aut}(S)$ by (\ref{eq:autg}), $\sigma$ defines a bijection between $\mathrm{Irr}(G|\theta_1)$ and $\mathrm{Irr}(G|\theta_2)$.
		Recall that $\mathrm{Irr}(G|\theta_i) = \{ \chi_{s_i z} \mid z \in \mathrm{Z}(G^*) \}$, and so $\chi_{s_1}^\sigma = \chi_{s_2 z}$ for some $z \in \mathrm{Z}(G^*)$.
		By \eqref{eq:autg}, write $\sigma=g\tau$ with $g\in G$ and $\tau\in E$.
		Since $g$ fixes $\chi_{s_1}$, we may assume that $\sigma=\tau\in E$.
		By \eqref{eq: auto acts on Lusz series},
		\begin{center}
			$\mathcal{E}(G, \sigma^{*-1}(s_1))=\mathcal{E}(G, s_1)^\sigma  = \mathcal{E}(G, s_2 z)$,
		\end{center}
		which implies that $\sigma^{*-1}(s_1)$ and $s_2 z$ are $G^*$-conjugate.
		Comparing their orders forces $z=1$, and hence $\chi_{s_1}^\sigma=\chi_{s_2}$.
	\end{proof}

	\subsubsection{$e$-Harish-Chandra theory}\label{sec:e-Harish-Chandra}

	Let $p$ be a prime and $q$ an integer coprime to $p$.
	Define $e_p(q)$ to be the multiplicative order of $q$ modulo $p$ when $p>2$, and modulo $4$ when $p=2$.
	We write $\Phi_m(x)\in \mathbb{Z}[x]$ for the $m$-th cyclotomic polynomial, $\Phi_m(q)$ for $\Phi_m(x)$ evaluated at $q$, and abbreviate $\Phi_m(q)$ to $\Phi_m$ when $q$ is clear from the context.
	The following elementary number-theoretic fact is well known (see \cite[Lemma 5.2]{malle07} for a proof).
	
	\begin{lem}\label{pdivide}
		Let $p$ be an odd prime, let $q\geq1$ be coprime to $p$, and set $e=e_p(q)$.
		Then $p\mid \Phi_m(q)$ if and only if $m=ep^i$ for some integer $i\geq 0$.
		Moreover, $p^2\mid \Phi_m(q)$ implies $m=e$.
	\end{lem}

	Let $\mathbf{G}$, $F$, and $G=\mathbf{G}^F$ be as above, where $F$ endows $\mathbf{G}$ with an $\mathbb{F}_q$-rational structure for some power $q$ of $r$.
	Assume $F$ is not very twisted.
	Let $p\neq r$ be a prime and set $e=e_p(q)$.
	An $F$-stable torus $\mathbf{T}$ of $\mathbf{G}$ is called an \emph{$e$-torus} if its generic order is a nonnegative power of $\Phi_e(x)$.
	Such a torus is a \emph{Sylow $e$-torus} if its generic order is the full power of $\Phi_e(x)$ dividing the generic order of $(\mathbf{G},F)$, see \cite[Definition~25.6]{MT11}.
	When $F$ is very twisted, we use the terms \emph{$\Phi$-torus} and \emph{Sylow $\Phi$-torus} in place of $e$-torus and Sylow $e$-torus, respectively.
		For the detailed definitions, see \cite[3.5.3--3.5.4]{GeckMalle} or \cite[\S 2]{EM18}.

	We work within the framework of Sylow $e$-theory introduced by Brou\'{e} and Malle (see, e.g., \cite{BMM93,malle07}). The $e$-Harish-Chandra theory is a powerful tool for studying $p$-blocks of finite reductive groups. For instance,
the unipotent $p$-blocks can be studied using unipotent $e$-Harish-Chandra series.
In the setting of \cite[Th\'eor\`emes~A and~A.BIS]{Engunipotent2blok}, each such series is contained in a unipotent $p$-block, and the blocks are parametrized by the unipotent
$e$-cuspidal pairs of central $p$-defect, up to conjugacy.
We use the resulting description of the principal $p$-block below.
	We briefly recall the relevant parts of the theory below.

	The centralizers in $\bG$ of $e$-tori are called \emph{$e$-split Levi subgroups} of $\bG$.
	In particular, the centralizer in $\mathbf{G}$ of a Sylow $e$-torus is a minimal $e$-split Levi subgroup.
		A character $\chi\in \Irr(G)$ is called \emph{$e$-cuspidal} if ${}^{*}\!R_{\bL}^{\bG}(\chi)=0$ for every proper $e$-split Levi subgroup $\bL$ of $\bG$.
	A \emph{unipotent $e$-cuspidal pair} of $(\bG, F)$ is a pair $(\bL, \la)$ consisting of an $e$-split Levi subgroup $\mathbf{L}$ of $\mathbf{G}$ and a unipotent $e$-cuspidal character $\lambda$ of $\mathbf{L}^F$.
	For each unipotent $e$-cuspidal pair $(\mathbf{L},\lambda)$, the corresponding \emph{$e$-Harish-Chandra series} $\mathcal{E}(G,(\mathbf{L},\lambda))$ is defined as the set of all $\chi\in\mathrm{Irr}(G)$ such that $[\chi, R_{\mathbf{L}}^{\mathbf{G}}(\lambda)] \neq 0$. Since $\lambda$ is unipotent, the Deligne--Lusztig induction $R_{\mathbf{L}}^{\mathbf{G}}(\lambda)$ is independent of the choice of parabolic subgroup containing $\mathbf{L}$, see \cite[Theorems 3.3.7, 3.3.8]{GeckMalle}.
	The \emph{relative Weyl group} of the pair $(\mathbf{L},\lambda)$ is defined as
	\[
	W_{\mathbf{G}}(\mathbf{L},\lambda) := \mathrm{N}_{\mathbf{G}}(\mathbf{L},\lambda)^F / \mathbf{L}^F.
	\]
	By \cite[Theorem 3.2]{BMM93} and \cite[Theorem~4.2 and Corollary~6.3]{malle07}, there exists an isometry
	\[
	I_{\mathbf{L},\lambda}^{\mathbf{G}}: \mathbb{Z}\mathrm{Irr}(W_{\mathbf{G}}(\mathbf{L},\lambda)) \longrightarrow \mathbb{Z}\mathcal{E}(G,(\mathbf{L},\lambda))
	\]
	such that $\phi(1)_p \mid |I_{\mathbf{L},\lambda}^{\mathbf{G}}(\phi)(1)|_p$ for all $\phi\in\mathrm{Irr}(W_{\mathbf{G}}(\mathbf{L},\lambda))$.

	Let $\mathbf{L}_e$ be the centralizer of a Sylow $e$-torus $\mathbf{T}_e$ of $\mathbf{G}$. Then $(\mathbf{L}_e,1_{\mathbf{L}_e^F})$ is a unipotent $e$-cuspidal pair, and $\mathcal{E}(G,(\mathbf{L}_e,1_{\mathbf{L}_e^F}))$ is called the \emph{principal $e$-Harish-Chandra series} (see \cite[Example 4.6.22]{GeckMalle}).
	Since this series contains $1_G$, \cite[Th\'eor\`emes~A and~A.BIS]{Engunipotent2blok} gives
	\[
	\mathcal{E}(G,(\mathbf{L}_e,1_{\mathbf{L}_e^F})) \subseteq \mathrm{Irr}(B_0(G)).
	\]
	Here the stabilizer of $1_{\mathbf{L}_e^F}$ is the full normalizer, so the relative Weyl group is $W_{\mathbf{G}}(\mathbf{L}_e)=\mathrm{N}_{\mathbf{G}}(\mathbf{L}_e)^F/\mathbf{L}_e^F$. The isometry $I_{\mathbf{L}_e,1_{\mathbf{L}_e^F}}^{\mathbf{G}}$ therefore provides a tool for analyzing the unipotent characters in $B_0(G)$.

	Under Hypothesis \ref{hy}, the rational types of $\mathbf{L}_e$ and the structure of $W_{\mathbf{G}}(\mathbf{L}_e)$ are given in \cite[Examples 3.5.14, 3.5.15, Tables 3.2, 3.3]{GeckMalle}.
	For readers' convenience, we summarize the results for classical groups in Table \ref{tab:relativeWeyl} below; for exceptional types, we refer to \cite[Tables 3.2, 3.3]{GeckMalle}.

\begin{table}[!h]
\centering
\renewcommand{\arraystretch}{1.3}
\caption{Relative Weyl groups of minimal $e$-split Levi subgroups in classical groups.}
\label{tab:relativeWeyl}
\begin{tabular}{c|cc|c}
\Xhline{2pt}
$G$ & $e$ & $e'$ & $W_{\mathbf{G}}(\mathbf{L}_e)$\\ \Xhline{1pt}
$\mathrm{PGL}_n(q)$ & all & $e$ & $\mathsf{C}_{e'}\wr\mathsf{S}_b$\\ \Xhline{0.7pt}
\multirow{3}{*}{$\mathrm{PGU}_n(q)$} & $4\mid e$ & $e$ & \multirow{3}{*}{$\mathsf{C}_{e'}\wr\mathsf{S}_b$}\\
 & $e\equiv2\pmod4$ & $e/2$ & \\
 & $2\nmid e$ & $2e$ & \\ \Xhline{0.7pt}
\multirow{2}{*}{Types $B_n$, $C_n$, $D_n^\epsilon$} & $2\nmid e$ & $e$ & \multirow{2}{*}{$W_{\mathbf{G}}(\mathbf{L}_e)\leq\mathsf{C}_{2e'}\wr\mathsf{S}_b$}\\
 & $2\mid e$ & $e/2$ & \\ \Xhline{2pt}
\end{tabular}

\smallskip
\small
Here $n=ae'+l$ with $0\leq l<e'$, and we set
$b=a$, except in type $D_n^\epsilon$, where
$b=a-1$ if $l=0$ and $\epsilon\neq\delta^a$,
with $\delta=1$ if $e$ is odd and $\delta=-1$
otherwise.
In types $B_n$ and $C_n$,  the displayed inclusion is an equality.
In type $D_n^\epsilon$ its index is $2$ when $l=0$ and $\epsilon=\delta^a$, and $1$ otherwise.
\end{table}
	We next describe the action of a field automorphism on an abelian Sylow subgroup.
	
	\begin{lem}\label{lem: e-tori, F F0}
			Assume Hypothesis~\ref{hy}, and let $p\neq r$ be an odd prime dividing $|G^*|$ such that $G^*$ has abelian Sylow $p$-subgroups.
			Let $\sigma\in\langle F_r\rangle$ be a field automorphism of $S$ of order $p^a$ with $a\geq1$, let $\sigma^*\in\langle F_r^*\rangle$ be its dual as in \eqref{eq:dual field graph}, and set $P_0^*=\langle\sigma^*\rangle$.
			Then $P_0^*$ normalizes a Sylow $p$-subgroup
			\[
			P^*=P_1^*\times\cdots\times P_n^*
			\]
			of $G^*$, where $c,n\geq1$, each $P_i^*$ is $P_0^*$-invariant, and $P_i^*\cong\mathsf{C}_{p^{c+a}}$ and $\mathrm{C}_{P_i^*}(P_0^*)\cong\mathsf{C}_{p^c}$ for $1\leq i\leq n$.
			Moreover, $\mathrm{C}_{P^*}(P_0^*)\in\mathrm{Syl}_p(\mathrm{C}_{G^*}(P_0^*))$.
	\end{lem}

	\begin{proof}
		The case $p=3$ in type ${}^3D_4$ is excluded by the abelian Sylow hypothesis (see \cite[Theorem~3.2(3)]{EM18} and its proof).
		By \cite[Proposition~2.5.17]{cfsg3}, the proof of \cite[Proposition~4.9.1]{cfsg3} and duality, we may choose a Steinberg endomorphism $F_0^*$ such that $F^*=(F_0^*)^{p^a}$ and $F_0^*|_{G^*}$ generates $P_0^*$.
		Replacing $\sigma^*$ by this generator, write $q=q_0^{p^a}$, $y=q_0^\eta$ and set
		\[
		G_0^*:=(\mathbf{G}^*)^{F_0^*}=\mathrm{C}_{G^*}(P_0^*),
		\qquad e=e_p(q^\eta)=e_p(y).
		\]
		The equality of the two multiplicative orders follows from $q^\eta=y^{p^a}\equiv y\pmod p$.
		The subgroup $G_0^*$ has abelian Sylow $p$-subgroups, and $p\mid|G_0^*|$ by the order formulas in \cite[Proposition~2.11]{EM18}.
		
		Choose a Sylow $\Phi_0$-torus $\mathbf{T}$ for $F_0^*$, where $\Phi_0\mid\Phi_e(x^\eta)$ and $p\mid\Phi_0(q_0)$, as in \cite[Theorem~3.2(2)]{EM18}.
		We claim that $\mathbf{T}$ is also a Sylow $\Phi$-torus for $F^*$, for some $\Phi\mid\Phi_e(x^\eta)$ with $p\mid\Phi(q)$.
		Indeed, write $F_0^*=q_0\phi_0$ on $X(\mathbf{T})\otimes_{\mathbb Z}\mathbb R$.
		By \cite[Lemma~2.5]{EM18}, we have $\phi_0^{e\eta}=1$, whereas $F^*$ induces $q\phi_0^{p^a}$.
		Since $p\nmid e\eta$, taking $p^a$-th powers sends the roots of $\Phi_0$ to those of a factor $\Phi$ of $\Phi_e(x^\eta)$; the corresponding factors have the same multiplicity in the group orders by \cite[Lemma~2.7 and Proposition~2.11]{EM18}.
		Thus the generic orders of $\mathbf{T}$ for $F_0^*$ and $F^*$ are $\Phi_0(x)^n$ and $\Phi(x)^n$, respectively, for some $n\geq1$.
		Also, $\mathbf{T}^{F_0^*}\leq\mathbf{T}^{F^*}$, so $p\mid\Phi(q)$.
		
		Let $P^*$ be the unique Sylow $p$-subgroup of $\mathbf{T}^{F^*}$.
		Then $P_0^*$ normalizes $P^*$, and \cite[Theorem~3.2(2),(3)]{EM18} gives
		\[
		P^*\in\mathrm{Syl}_p(G^*),\qquad
		\mathrm{C}_{P^*}(P_0^*)=P^*\cap\mathbf{T}^{F_0^*}
		\in\mathrm{Syl}_p(G_0^*).
		\]
		By \cite[Theorem~3.2(3)]{EM18}, the abelian Sylow hypothesis implies that
		$e$ is the only cyclotomic index contributing to $|G^*|_p$.
		Thus \cite[Theorem~4.10.2(c)]{cfsg3} shows that $P^*$ is homocyclic of rank $n$ and exponent $\Phi_e(q^\eta)_p$.
		Here \cite[Theorem~3.2(2)]{EM18} ensures that $\Phi(q)_p=\Phi_e(q^\eta)_p$, including when $\eta=2$.
		
		Set $\Phi_e(y)_p=p^c$.
		Since $p\nmid e$, \cite[Lemma~4.1]{EM18} and Lemma~\ref{pdivide} yield
		\[
		\Phi_e(q^\eta)_p
		=(y^{ep^a}-1)_p
		=p^a(y^e-1)_p=p^a\Phi_e(y)_p
		=p^{c+a}.
		\]
		Hence we may write $P^*=P_1^*\times\cdots\times P_n^*$ with $P_i^*\cong\mathsf{C}_{p^{c+a}}$.
		It remains to determine the action of $P_0^*$ on these factors.
		Set $d=e\eta$ and choose $j\geq1$ such that $dj\equiv1\pmod{p^a}$.
		The equality $\phi_0^d=1$ shows that $(F_0^*)^d$ is the $q_0^d$-power map on $\mathbf{T}$.
		Since $(\sigma^*)^{dj}=\sigma^*$, it follows that
		\[
		x^{\sigma^*}=x^{(\sigma^*)^{dj}}=(F_0^*)^{dj}(x)=x^{q_0^{dj}}
		\]
		for all $x\in P^*$.
		In particular, every $P_i^*$ is $P_0^*$-invariant.
		Moreover, $p\nmid j$ and $q_0^{dj}=y^{ej}$, so \cite[Lemma~4.1]{EM18} and Lemma~\ref{pdivide} yield
		\[
		(q_0^{dj}-1)_p=(y^{ej}-1)_p=(y^e-1)_p=p^c.
		\]
		The centralizer $\mathrm{C}_{P_i^*}(P_0^*)$ therefore consists exactly of the elements $x\in P_i^*$ satisfying $x^{q_0^{dj}-1}=1$ and is cyclic of order $p^c$.
	\end{proof}

	\section{Almost simple groups.
		I}\label{sec:simpleabelSyl}

	In this section, we consider almost simple groups $A$ whose socle $S$ has abelian Sylow $p$-subgroups.
		The main difficulty occurs when $p$ divides both $|S|$ and $|A:S|$, and the following structural result from \cite[Lemma~3.1]{malle21} will be used repeatedly.
		We write $(\mathrm{P})\SL_n^\epsilon(q)$ for $(\mathrm{P})\SL_n(q)$ when $\epsilon=+1$ and for $(\mathrm{P})\SU_n(q)$ when $\epsilon=-1$; the same convention applies to $\mathrm{PGL}_n^\epsilon(q)$, $A_{n-1}^\epsilon(q)$, $D_n^\epsilon(q)$, and $E_6^\epsilon(q)$.

	\begin{lem}\label{outofp-power}
		Let $S$ be a non-abelian simple group with abelian Sylow $p$-subgroups, and suppose that there exists a nontrivial element $\sigma\in\mathrm{Out}(S)$ of $p$-power order.
		Then $S$ is of Lie type in characteristic $r$ other than the Tits group and either $\sigma$ is an outer field automorphism (in the sense that $\sigma$ is conjugate in $\mathrm{Out}(S)$ to an element of $\langle F_r\rangle S/S$, see \eqref{eq:autg} and \eqref{eq:fr}) and $p$ does not divide the order of the group of outer diagonal automorphisms of $S$, or $\sigma$ is an outer diagonal automorphism of $S$ and $p$ does not divide the order of the group of field automorphisms of $S$ and one of the following holds.
		\begin{enumerate}[itemsep=1pt,topsep=1pt,label=\emph{(\arabic*)}]%
			\item $p=2$ and $S=\PSL_2(q)$ with $q\equiv \pm3\pmod8$;
			\item $p=3$ and $S=\PSL^{\epsilon}_3(q)$ with $3\parallel q-\epsilon$ and $\epsilon=\pm 1$.
		\end{enumerate}
	\end{lem}

	\begin{lem}\label{lem:psl2(q)psl3(q)}
		Assume Hypothesis \ref{hy}.
		Suppose that $(S,p)$ is either $(\mathrm{PSL}_2(q),2)$ with $q\equiv \pm3\pmod8$, or $(\PSL^{\epsilon}_3(q),3)$ with $3\parallel q-\epsilon$ and $\epsilon=\pm 1$.
		Then the following hold.
		\begin{enumerate}[itemsep=1pt,topsep=1pt,label=\emph{(\arabic*)}]%
			\item $\mathrm{Irr}_p(B_0(G))$ contains a unique character $\chi$ such that the restriction $\chi_S=\theta_1+\cdots +\theta_p$, where each $\theta_j\in \mathrm{Irr}(B_0(S))$ has degree coprime to $p$.
			Moreover, $\chi$ extends to $\mathrm{Aut}(S)$.
			\item
			If $A$ is an almost simple group with socle $S$, then $|\mathrm{Irr}_p(B_0(A))|=1$ if and only if one of the following holds.
			\begin{enumerate}[\rm (i)]
				\item $(S,p)=(\mathrm{PSL}_2(q),2)$ with $q\equiv \pm 3\pmod{8}$ and $G\leq A$, or
				\item $(S,p)=(\mathrm{PSL}^\epsilon_3(q),3)$ with $3\parallel q-\epsilon$ $(\epsilon=\pm 1)$ and $A=G\mathrm{C}_A(P)$ for some $P\in \mathrm{Syl}_p(A)$.
			\end{enumerate}
		\end{enumerate}
	\end{lem}
	\begin{proof}
		Let $G^{*}$ be as in Hypothesis \ref{hy}.
		Then $G^*\cong \mathrm{SL}_2(q)$ if $(S,p)=(\mathrm{PSL}_2(q),2)$ with $q\equiv \pm3\pmod8$, or $G^*\cong \mathrm{SL}_3^\epsilon(q)$ if $(S,p)=(\PSL^{\epsilon}_3(q),3)$ with $3\parallel q-\epsilon$ and $\epsilon=\pm 1$.
		Let $\zeta$ generate the Sylow $p$-subgroup of the cyclic group $\mathbb F_{q^2}^{\times}$.
		We choose a semisimple element $s\in G^*$ as follows: if $(S,p)=(\mathrm{PSL}_2(q),2)$ with $q\equiv \pm 3\pmod{8}$, let $s$ have order $4$ and eigenvalues $\zeta^2,\zeta^{-2}$; if $(S,p)=(\mathrm{PSL}_3^\epsilon(q),3)$ with $3\parallel q-\epsilon$ and $\epsilon=\pm 1$, set $s=\mathrm{diag}(\zeta,\zeta^{-1},1)$.
		Since $s \in G^*$ is a semisimple $p$-element, by Lemma \ref{lem:semisimple character}(1), the corresponding semisimple character $\chi:=\chi_s$ lies in $\mathrm{Irr}(B_0(G))$.
		Recall that the degree formula for semisimple characters yields $\chi(1)=|G^*:\mathrm{C}_{G^*}(s)|_{r'}$.
		We thus obtain
		\begin{align*}
			\begin{aligned}
				\chi(1)= \left\{{\begin{array}{*{10}{l}}
						q+\delta, &\mathrm{if}~(S,p)=(\mathrm{PSL}_2(q),2)~\text{with}~q\equiv \delta\pmod4~\text{and}~\delta=\pm 1,\\
						(q+\eps)\Phi_3(\eps q), &\mathrm{if} ~(S,p)=(\mathrm{PSL}_3^{\epsilon}(q),3)~\text{with}~3\parallel q-\epsilon~\text{and}~\epsilon=\pm 1.
				\end{array}}\right.
			\end{aligned}
		\end{align*}
		In both cases, $p$ divides $\chi(1)$.
		Let $z$ be a nontrivial element of $\mathrm{Z}(G^*)$, and let $\widehat{z}\in\mathrm{Irr}(G/S)$ be the corresponding linear character.
		By \cite[Proposition~24.21]{MT11}, $|G/S|=|\mathrm{Z}(G^*)|=p$, so $\mathrm{Irr}(G/S)$ is cyclic and generated by $\widehat{z}$.
		In each of the two cases, multiplication by $z$ permutes the eigenvalues chosen above; hence $s$ and $sz$ are $G^*$-conjugate.
		It follows from \cite[Proposition~8.26]{CE04} that $\chi=\chi_s=\chi_{sz}=\chi\widehat{z}$.
		Clifford's theorem together with Gallagher's theorem \cite[Corollary 6.17]{isaacsbook} then {gives} $\chi_S=\theta_1+\cdots +\theta_p$ where $\theta_j\in \mathrm{Irr}(B_0(S))$.
		Note that $S$ has abelian Sylow $p$-subgroups, and so \cite[Theorem A]{malle21} forces every character in $\mathrm{Irr}(B_0(S))$ to have degree coprime to $p$.
		The outer diagonal automorphism of $S$ has order $p$, permutes $\theta_1,\dots,\theta_p$, and fixes all remaining characters in $\mathrm{Irr}(S)$ (see \cite[Section~3.2.4]{Bonnafe} for $S=\mathrm{PSL}_2(q)$ and \cite[Lemmas~3.3 and~3.10]{malle08} for $S=\mathrm{PSL}_3^\epsilon(q)$).
		Clifford's theorem therefore yields $\mathrm{Irr}_p(B_0(G))=\{\chi\}$.
		In particular, $\chi$ is $\mathrm{Aut}(S)$-invariant.

		If $\mathrm{Aut}(S)/G$ is cyclic, then $\chi$ extends to $\mathrm{Aut}(S)$.
		It remains to consider $(S,p)=(\mathrm{PSL}_3(q),3)$ with $3\parallel q-1$.
		In this case, $\chi=\theta^G$ for $\theta:=\theta_1\in\mathrm{Irr}(S)$.
		By \cite[Proposition~3.6]{malle08}, $\theta$ extends to a character $\widehat\theta\in\mathrm{Irr}(\mathrm{Aut}(S)_\theta)$.
		Set $\omega=\widehat\theta^{\mathrm{Aut}(S)}\in\mathrm{Irr}(\mathrm{Aut}(S))$.
		Frobenius reciprocity and Clifford's theorem give $[\omega_G,\chi]=[\omega_S,\theta]=1$, so $\chi$ extends to an irreducible character of $\mathrm{Aut}(S)$.

		\vspace{0.3em} Now let $A$ be an almost simple group with socle $S$.
		Since $S$ has abelian Sylow $p$-subgroups and $|G:S|=p$, Lemma~\ref{outofp-power} gives $p\nmid|\mathrm{Aut}(S):G|$.
		By~\eqref{eq:autg}, $G\unlhd\mathrm{Aut}(S)$; hence $AG\leq\mathrm{Aut}(S)$ and $A\cap G\unlhd A$.
		Moreover, $|A:A\cap G|=|AG:G|$ divides $|\mathrm{Aut}(S):G|$, and therefore $p\nmid|A:A\cap G|$.
		Thus every Sylow $p$-subgroup of $A$ is contained in $A\cap G$.

		Let $P\in\mathrm{Syl}_p(A\cap G)$.
		By the Frattini argument, $A=(A\cap G)\mathrm{N}_A(P)$.
		Let $M=(A\cap G)\mathrm{C}_A(P)$, and note that $M\unlhd A$.
		By Lemma \ref{isoblock}, restriction of characters induces a bijection from $\mathrm{Irr}(B_0(M))$ to $\mathrm{Irr}(B_0(A\cap G))$.
		In particular, $|\mathrm{Irr}_p(B_0(M))|=|\mathrm{Irr}_p(B_0(A\cap G))|$.

		We claim that, when $(S,p)=(\mathrm{PSL}_2(q),2)$ with $q\equiv\pm3\pmod8$, the condition $G\leq A$ is equivalent to $A=G\mathrm{C}_A(P)$.
		Only the forward implication requires proof.
		If $G\leq A$, then $A\cap G=G$ and $P\cong\mathsf{D}_8$.
		The quotient $\mathrm{N}_A(P)/P\mathrm{C}_A(P)$ is isomorphic to an odd-order subgroup of $\mathrm{Out}(\mathsf{D}_8)\cong\mathsf{C}_2$, and is therefore trivial.
		Hence $\mathrm{N}_A(P)=P\mathrm{C}_A(P)$, and the equality $A=G\mathrm{N}_A(P)$ gives $A=G\mathrm{C}_A(P)$.

		Suppose first that $A=G\mathrm{C}_A(P)$.
		Part~(1) gives $|\mathrm{Irr}_p(B_0(G))|=1$, and hence $|\mathrm{Irr}_p(B_0(A))|=1$.
		Conversely, assume that $|\mathrm{Irr}_p(B_0(A))|=1$.
		By \cite[Theorem~A]{malle21}, the Sylow $p$-subgroups of $A$ are non-abelian, so $p\mid|A/S|$.
		Consequently, $G\leq A=G\mathrm{N}_A(P)$ and $M=G\mathrm{C}_A(P)$.
		By part (1), $\mathrm{Irr}_p(B_0(G))=\{\chi\}$, so the bijection from Lemma \ref{isoblock} gives $\mathrm{Irr}_p(B_0(M))=\{\alpha\}$ with $\alpha_G=\chi$.
		In particular, $\alpha$ is $A$-invariant.
		Since $\mathrm{C}_{A}(P)\leq M$ with $P\in \mathrm{Syl}_{p}(M)$, \cite[Lemma~3.1]{NT12} ensures that $B_0(A)$ is the unique block of $A$ covering $B_0(M)$.
		Hence every irreducible character of $A$ lying over $\alpha$ belongs to $\mathrm{Irr}_p(B_0(A))$, which forces $|\mathrm{Irr}(A|\alpha)|=1$.
		On the other hand, part~(1) shows that $\chi$ extends to a character $\beta\in\mathrm{Irr}(A)$.
		Since $A/G$ is abelian, Lemma~\ref{extendcharinprincipalblock}(1) allows us to choose $\beta$ in $\mathrm{Irr}_p(B_0(A))$.
		The uniqueness of $\alpha\in\mathrm{Irr}_p(B_0(M))$ then gives $\beta_M=\alpha$.
		Gallagher's theorem now forces $A=M$, completing the proof.
	\end{proof}
	
	For a simple group of Lie type $S$ in defining characteristic $p$, the Steinberg character is the unique irreducible character outside the principal $p$-block (see \cite{Definingcharblock}).

	\begin{lem}\label{specialdegrees}
		Let $A$ be an almost simple group with socle $S$.
		Assume that $S$ has nontrivial abelian Sylow $p$-subgroups.
		\begin{enumerate}[itemsep=1pt,topsep=1pt,label=\emph{(\arabic*)}]%
			\item There exist $\alpha, \beta \in \mathrm{Irr}(A)\smallsetminus\mathrm{Irr}(A/S)$ in the principal $p$-block of $A$ such that $\alpha(1) \neq \beta(1)$.
			\item If $p$ divides $|A/S|$, then there exists some $\chi\in \mathrm{Irr}_p(B_0(A))$ such that the irreducible constituents of $\chi_S$ form an $A$-orbit of size divisible by $p$.
			\item If $p=2$ and $2\nmid|A/S|$, then $\mathrm{Irr}(B_0(S))$ is a union of at least four $A$-orbits.
		\end{enumerate}
	\end{lem}
	\begin{proof}
		Part (1) is \cite[Theorem 2.2]{martinez21}.

		For part~(2), assume that $p\mid|A/S|$.
		Lemma~\ref{outofp-power} implies that $S$ is a group of Lie type other than the Tits group.
		We may therefore assume Hypothesis~\ref{hy}.
		By Lemma~\ref{basicfactsofprincipalblock}(3), it suffices to find $\theta\in\mathrm{Irr}(B_0(S))$ such that $p\mid|A:A_\theta|$.

		We first prove the assertion under the assumption $\mathrm{O}_{p}(A/S)>1$.
		Take a central subgroup $X/S$ of $\mathrm{O}_p(A/S)$ of order $p$.
		Then $X$ is subnormal in $A$.
		By \cite[Lemma 2.3]{qian04}, $X$ has non-abelian Sylow $p$-subgroups.
		Applying \cite[Theorem~A]{malle21} to $X$ and $S$, we obtain $\theta\in\mathrm{Irr}(B_0(S))$ with $p\nmid\theta(1)$ and $\varphi\in\mathrm{Irr}_p(B_0(X))$ lying over $\theta$.
		As $|X:S|=p$, Clifford's theorem forces $|X:X_\theta|=p$.
		Noting that $X$ is subnormal in $A$, we conclude that $p=|X:X_\theta|$ divides $|A:A_\theta|$.

		We may therefore assume $\mathrm{O}_p(A/S)=1$.
		In this case, $S$ is neither isomorphic to $\mathrm{PSL}_2(p^f)$ with $f\geq 1$ nor one of the groups listed in Lemma~\ref{outofp-power}(1)(2).
		Since $S$ has nontrivial abelian Sylow $p$-subgroups, \cite[Theorem~I]{walter69} and \cite[Theorem]{SZ16} imply that $p$ is not the defining characteristic of $S$.
		We now use the decomposition $\mathrm{Aut}(S)=G \rtimes E$ from \eqref{eq:autg}, where $E=\langle F_r\rangle \Gamma$ is defined in \eqref{eq:fr} and $r$ denotes the defining characteristic of $S$.
		By Lemma~\ref{outofp-power}, we have $p\nmid|G:S|$.
		Since $p\mid|A/S|$, the same lemma allows us, after conjugating $A$ in $\mathrm{Aut}(S)$, to assume that $\sigma S\in A/S$ for some $\sigma\in\langle F_r\rangle$ of order $p$.
		As $S\leq A$, we have $\sigma\in A$.
		Moreover, Lemma~\ref{lem: auts/g p-closed} shows that $\mathrm{Aut}(S)/G$ has a normal Sylow $p$-subgroup.
		By \cite[Lemma~2.3]{qian04}, $S\langle\sigma\rangle$, and hence $G\langle\sigma\rangle$, has non-abelian Sylow $p$-subgroups.
		By \cite[Lemma~3.2]{malle21}, there exists a semisimple $p$-element $s\in G^{*}$ whose $G^{*}$-class is not fixed by the dual automorphism $\sigma^{*}$ of $\sigma$.
		Let $\chi_{s}$ denote the semisimple character of $G$ corresponding to $s$, and observe that $\chi_{s}\in\Irr(B_{0}(G))$ is not $\sigma$-invariant by \eqref{eq: auto acts on Lusz series}.
		Since $p\nmid|G:S|=|\mathrm{Z}(G^{*})|$ by \cite[Proposition 24.21]{MT11}, Lemma~\ref{lem:semisimple character} yields that the restriction $\theta:=(\chi_{s})_{S}\in\Irr(B_{0}(S))$ is not $\sigma$-invariant.
		In particular, $A\cap G\leq A_\theta$ and $\sigma\notin A_\theta$.
		Since $A/A\cap G\cong AG/G$ has a normal Sylow $p$-subgroup, and $\sigma \notin A_\theta$, we conclude that $p \mid |A:A_\theta|$.

		For part (3), since $p=2$, Walter's theorem \cite[Theorem I]{walter69} implies that $S$ is one of
		\begin{center}
			$J_1$, $\mathrm{SL}_2(2^f)$ with $f>1$, $\mathrm{PSL}_2(q)$ for $q\equiv \pm3\pmod8$, or ${}^2G_2(3^{2f+1})$ with $f\geq1$.
		\end{center}
		Note that $2\nmid |A/S|$.
		If $S=J_1$ or $S={}^2G_2(3^{2f+1})$, direct computation in $\mathsf{GAP}$ \cite{GAP} or \cite{ward63}, respectively, gives four principal-block characters of pairwise distinct degrees.
			For $S=\mathrm{SL}_2(4)\cong\mathsf{A}_5$, the principal $2$-block has degrees $1,3,3,5$; since $|A:S|$ is odd, $A=S$, giving four $A$-orbits.
			For $S=\mathrm{SL}_2(8)$, the principal block has $1_S$, four characters of degree $7$, and three of degree $9$.
			Since every $A$-orbit has length dividing $3$, these give at least $1+2+1=4$ orbits.
		For $S=\mathrm{SL}_2(2^f)$ with $f>3$, the principal $2$-block $B_0(S)$ contains all irreducible characters of $S$ except the Steinberg character.
		As recorded in \cite[Page~8]{Wh13}, $\mathrm{Irr}(B_0(S))$ consists of $1_S$, $2^{f-1}-1$ characters of degree $2^f+1$, and $2^{f-1}$ characters of degree $2^f-1$.
		Since $|\mathrm{Aut}(S)/S|=f$, the number of $A$-orbits on $\mathrm{Irr}(B_0(S))$ is at least
		\[
		1+\left\lfloor\frac{2^f-1}{f}\right\rfloor\geq 4,
		\]
		where $\lfloor x\rfloor$ denotes the floor function of $x\in\mathbb{R}$.
		Finally, consider $S=\mathrm{PSL}_2(q)$ with $q\equiv\pm 3\pmod{8}$.
		By \cite[Theorem]{his10} and Lemma \ref{lem:psl2(q)psl3(q)}(1), the set $\mathrm{Irr}(B_0(S))$ contains the principal character, the Steinberg character, and a pair of characters of degree $\frac{q+\delta}{2}$, where $q\equiv\delta\pmod{4}$ and $\delta=\pm 1$.
		Again by Lemma \ref{lem:psl2(q)psl3(q)}(1), these two characters form an $\mathrm{Aut}(S)$-invariant pair.
Since $|A:S|$ is odd, each of them is $A$-invariant.
Thus the four characters lie in distinct $A$-orbits, proving part~(3).
	\end{proof}

	\begin{thm}\label{extofabelSyl}
		Let $A$ be an almost simple group with socle $S$ and let $P\in \mathrm{Syl}_{p}(A)$.
		Suppose that $S$ has abelian Sylow $p$-subgroups.
		Then $|\Irr_p(B_{0}(A))|=1$ if and only if one of the following holds.
		\begin{enumerate}[itemsep=1pt,topsep=1pt,label=\emph{(\arabic*)}]%
			\item $p=2$, $S=\PSL_2(q)$, and $G\leq A$ where $G=\PGL_{2}(q)$ with $q\equiv\pm3\pmod8$.
			\item $p=3$, $S=\PSL_3^{\epsilon}(q)$, and $A=G\C_A(P)$ where $G= \PGL_{3}^{\epsilon}(q)$ with $3\parallel q-\epsilon$ and $\epsilon\in \{ \pm 1 \}$.
			\item $p>2$, $S$ is a simple group of Lie type other than the Tits group, $P$ is a non-abelian metacyclic group of order $p^3$, and $\mathrm{N}_{A}(P)/P\C_A(P)$ is a cyclic group of order $p-1$.
		\end{enumerate}
	\end{thm}

	\begin{proof}
		We first show that every group $A$ listed in (1)--(3) satisfies $|\Irr_p(B_{0}(A))|=1$.
		If either (1) or (2) holds, then we are done by Lemma \ref{lem:psl2(q)psl3(q)}.
		For (3), the conclusion is an immediate consequence of \cite[Theorem 8.13]{Sambale}.

		\vspace{0.3em}
		
		Conversely, suppose $|\mathrm{Irr}_p(B_0(A))|=1$.
		Since Brauer's height zero conjecture holds for principal blocks \cite[Theorem A]{malle21}, $A$ has non-abelian Sylow $p$-subgroups, and thus $p\mid |A/S|$.
		If $(S,p)$ is either $(\mathrm{PSL}_2(q),2)$ with $q\equiv \pm 3\pmod{8}$ or $(\mathrm{PSL}^\epsilon_3(q),3)$ with $3\parallel q-\epsilon$ and $\epsilon=\pm 1$, then the assertion follows immediately from Lemma \ref{lem:psl2(q)psl3(q)}.
		By Lemma~\ref{outofp-power}, we may now assume that $S$ is a simple group of Lie type other than the Tits group and that every $p$-element of $\mathrm{Aut}(S)/S$ lies in an $\mathrm{Aut}(S)/S$-conjugate of $\langle F_r\rangle S/S$.
		Here $\mathrm{Aut}(S)=G\rtimes E$ as in~\eqref{eq:autg}, where $E=\langle F_r\rangle\Gamma$ is defined in \eqref{eq:fr}.
		Moreover, by Lemma \ref{lem: auts/g p-closed}, $\mathrm{Aut}(S)/G$ has a normal cyclic Sylow $p$-subgroup.
		Noting that $A/A\cap G$ is isomorphic to a subgroup of $\mathrm{Aut}(S)/G$, we deduce that $A/A\cap G$ also has a normal cyclic Sylow $p$-subgroup.

		We claim next that $p$ is odd and is not the defining characteristic of
		$S$. Otherwise, \cite[Theorem~I]{walter69} and \cite[Theorem]{SZ16} give
		$S\cong\mathrm{PSL}_2(p^f)$.
		The case $S \cong \mathrm{PSL}_2(4) \cong \mathrm{PSL}_2(5)$ with $p = 2$ has already been treated above, so we may further assume $f > 2$ when $p = 2$.
		Since $A/S$ is abelian, Lemma~\ref{extendcharinprincipalblock}(1)(ii) yields that $|\mathrm{cd}(A|\alpha)|=1$ for every $\alpha\in \mathrm{Irr}(S)$, and that
		\[
		\mathrm{cd}(B_0(A)) = \bigcup_{\alpha \in \mathrm{Irr}(B_0(S))} \mathrm{cd}(A|\alpha).
		\]
		In the present situation, $p$ is the defining characteristic of~$S$.
		Thus the Steinberg character $\mathsf{St}$ is the unique irreducible character of~$S$ lying outside $B_0(S)$.
		Since $\mathsf{St}$ extends to $A$ by \cite{Feit93} and $\mathsf{St}(1)=p^f$, we have
		$\mathrm{cd}(A|\mathsf{St})=\{p^f\}$.
		Consequently,
		\[
		\mathrm{cd}(B_0(A)) \supseteq \mathrm{cd}(A) \smallsetminus \{ p^f \}.
		\]
		An application of \cite[Theorem~A]{Wh13}, together with a direct
		calculation, now shows that $\mathrm{Irr}_p(B_0(A))$ contains two characters
		of distinct degrees, a contradiction.

		We may therefore assume Hypothesis~\ref{hy} and adopt the decompositions~\eqref{eq:autg} and~\eqref{eq:autg*}.
		Note that by Lemma \ref{lem: ZG*=G/S},
		\begin{equation}\label{eq_almost_1}
			p\nmid |G:S|=|\mathrm{Z}(G^*)|=|\mathbf{G}_{\mathrm{ad}}^{*F^*}:[\mathbf{G}_{\mathrm{ad}}^{*F^*},\mathbf{G}_{\mathrm{ad}}^{*F^*}]|\quad\text{and}\quad |G|=|G^*|=|\mathbf{G}_{\mathrm{ad}}^{*F^*}|.
		\end{equation}
		Set $\mathcal{A} = GA$.
		Then $\mathcal{A}=G\rtimes\mathcal{B}$ with $\mathcal{B}=\mathcal{A}\cap E$.
		
		Every Sylow $p$-subgroup of $A$ is contained in a Sylow $p$-subgroup of $\mathcal{A}$, and the Sylow $p$-subgroups of $S$ are also Sylow $p$-subgroups of $G$.
		Let $\mathcal{B}^*$ denote the dual of $\mathcal{B}$ as in \eqref{eq:dual field graph}.
		Then $\mathcal{B}\cong \mathcal{B}^*$.
		Choose $P_0\in\mathrm{Syl}_{p}(\mathcal{B})$ so that
		$P_0\leq\langle F_r\rangle$ by Lemma~\ref{outofp-power}.
		Since $p\nmid|G:S|$, the Sylow $p$-subgroups of $A/S$ are Sylow in $\mathcal{A}/S$.
		After conjugating $A$ in $\mathcal{A}$, we may assume that $P_0S/S\leq A/S$, and hence $P_0\leq A$.
		Choose $Q\in\mathrm{Syl}_{p}(A)$ containing $P_0$ and set $P=Q\cap G$.
		Then $Q=P\rtimes P_0$.
		Write $P_0=\langle\sigma\rangle$ with $|P_0|=p^a$, and set $P_0^*=\langle\sigma^*\rangle\in\mathrm{Syl}_{p}(\mathcal{B}^*)$, where $\sigma^*\in\langle F_r^*\rangle$ is dual to $\sigma$.
		Choose $Q^*\in\mathrm{Syl}_p(G^*\rtimes\mathcal{B}^*)$ containing $P_0^*$, and set $P^*=Q^*\cap G^*$.
Then $Q^*=P^*\rtimes P_0^*$.
		By Lemma~\ref{lem: ZG*=G/S}(2), we have $P\cong P^*$.

		Choose the generators $\sigma$ and $\sigma^*$ such that they are induced by Steinberg endomorphisms $F_0$ and $F_0^*$ satisfying $F=(F_0)^{p^a}$ and $F^*=(F_0^*)^{p^a}$ (see \cite[Proposition~2.5.17]{cfsg3}).
		Note that $\mathbf{G}^{*}$ is a simply connected simple algebraic group and that $G^*$ is quasi-simple.
		By \cite[Proposition 4.9.1]{cfsg3}, $\mathrm{C}_{G^*}(P_0^*) = {\mathbf{G}^*}^{F_0^*}$ is of the same type as $G^*$.
		In particular, $F_0$ is very twisted if and only if $F$ is very twisted.
		Let $\eta\in \{ 1,2 \}$ be as in Hypothesis \ref{hy}.
		Then $F_0^\eta$ (resp.\ ($F_0^*)^\eta$) endows $\mathbf{G}$ (resp.\ $\mathbf{G}^*$) with an $\mathbb{F}_{q_0^\eta}$-structure, where $q=q_0^{p^a}$.

	We now complete the proof by establishing several intermediate steps.
	
	\medskip

	\textbf{Step 1.}
	We may choose the Sylow subgroups $P^*$ and $Q^*=P^*\rtimes P_0^*$ such that, for some integers $c,n\geq1$,
		\[
		P^*=P_1^*\times\cdots\times P_n^*,\qquad
		P_i^*\cong\mathsf{C}_{p^{c+a}},\qquad
		\mathrm{C}_{P_i^*}(P_0^*)\cong\mathsf{C}_{p^c}
		\quad(1\leq i\leq n),
		\]
		each $P_i^*$ is $P_0^*$-invariant, and $\mathrm{C}_{P^*}(P_0^*)\in\mathrm{Syl}_p(\mathbf{G}^{*F_0^*})$.
		
		This follows directly from Lemma~\ref{lem: e-tori, F F0}.
	
	\medskip
	
	\textbf{Step 2.}
	For any $p$-element $t\in G^*$ of order larger than $\exp(\mathrm{C}_{P^*}(P_{0}^*))$, the $G^*$-conjugacy class of $t$ is not $P_0^*$-invariant.
	In particular, $P_0^*=\langle \sigma^*\rangle$ acts faithfully on $P^*$.

	Note that $\exp(\mathrm{C}_{P^*}(P_{0}^*))=p^{c}$ by Step 1.
   Let $t\in G^*$ be a $p$-element with $o(t)>p^c$.
Since the Sylow $p$-subgroups of $G^*$ are abelian, the $G^*$-conjugacy class of $t$ has order prime to $p$.
If this class were $P_0^*$-invariant, the action of the $p$-group $P_0^*$ on it would have a
fixed point $t^g$ for some $g\in G^*$.
Then $t^g\in\mathrm{C}_{G^*}(P_0^*)$.
By Step~1, $\mathrm{C}_{P^*}(P_0^*)$ is a Sylow $p$-subgroup of $\mathrm{C}_{G^*}(P_0^*)$ and has
exponent $p^c$, a contradiction.

Let $x$ generate $P_1^*$ and write $x^{\sigma^*}=x^u$.
By Step~1, $(u-1)_p=p^c$.
Since $p$ is odd and $u\equiv1\pmod p$, \cite[Lemma~4.1]{EM18} gives $(u^{p^{a-1}}-1)_p=p^{c+a-1}<p^{c+a}$.
Thus $(\sigma^*)^{p^{a-1}}$ acts nontrivially on $P_1^*$.
Every nontrivial subgroup of the cyclic group $P_0^*$ contains $(\sigma^*)^{p^{a-1}}$, so $P_0^*$ acts faithfully on $P^*$.

	\medskip

	\textbf{Step 3.}
	If there exist non-$A$-conjugate characters $\theta_1,\theta_2\in\mathrm{Irr}(B_0(S))$ such that $A\cap G\leq A_{\theta_i}$ and $P_0\nleq A_{\theta_i}$ for $i=1,2$, then $|\mathrm{Irr}_p(B_0(A))|>1$.
	
	As $A/(A\cap G)\cong AG/G$ has a normal Sylow $p$-subgroup, and $A\cap G \le A_{\theta_i}$ but $P_0(A\cap G) \nleq A_{\theta_i}$, it follows that $p \mid |A:A_{\theta_i}|$.
	Therefore, Clifford's theorem and Lemma~\ref{basicfactsofprincipalblock}(3) force $|\mathrm{Irr}_p(B_0(A))|>1$.

	\medskip

	\textbf{Step 4.}
	If $G^*$ possesses two conjugacy classes of $p$-elements that are not $P_0^*$-invariant and lie in distinct $\mathcal{B}^*$-orbits, then $|\mathrm{Irr}_p(B_0(A))|>1$.

	Let $t_1$ and $t_2$ represent two such conjugacy classes of $p$-elements.
	Since $p\neq r$, the elements $t_i$ are semisimple.
	For each $i$, let $\chi_i\in\mathrm{Irr}(G)$ be the semisimple character corresponding to $t_i$.
	Since $p\nmid |\Z(G^*)| = |G:S|$, by Lemma \ref{lem:semisimple character}(2), the restrictions $\theta_i:=(\chi_i)_S$ lie in $\mathrm{Irr}(B_0(S))$.
	Note that $\chi_1$ and $\chi_2$ are not $P_0$-invariant and lie in distinct $\mathcal{B}$-orbits by \eqref{eq: auto acts on Lusz series}, and so they lie in distinct $A$-orbits.
	Applying Lemma~\ref{lem:semisimple character}(3), we deduce that $\theta_1$ and $\theta_2$ are not $P_0$-invariant and lie in distinct $A$-orbits.
	Thus, Step 3 yields $|\mathrm{Irr}_p(B_0(A))|>1$.

	\medskip

	\textbf{Step 5.}
	Part (3) holds.
	
	Set $p^{b}=\exp(P^*)$.
	Let $U$ be the Frattini subgroup of the homocyclic $p$-group $P^*$.
	Then $U$ is a homocyclic $p$-group with $\exp(U)=\exp(P^*)/p=p^{b-1}$.
	Recall that $Q^*=P^* \rtimes P_0^*\in \mathrm{Syl}_p(G^*\mathcal{B}^*)$ and $P^* \in \mathrm{Syl}_p(G^*)$.
	By Step 2, $P_0^*$ acts faithfully on $P^*$, which forces $b > 1$.

	We claim first that $Q^*/U$ is abelian.
	By Step~1, write $P^*=P_1^*\times\cdots\times P_n^*$, where every $P_i^*$ is cyclic and $P_0^*$-invariant.
	Since $P_i^*U/U\cong \mathsf{C}_{p}$ is a normal subgroup of the $p$-group $P_i^*P_0^*U/U$,
	$P_i^*U/U$ is central in $P_i^*P_0^*U/U$.
	In other words, $[P_0^*,P_i^*]\leq U$ for $1\leq i\leq n$.
	Consequently, $[Q^*,Q^*]=[P_0^*,P^*]\leq U$, i.e. $Q^*/U$ is abelian.

	We next claim that $P_0^*$ acts trivially on $U$.
	Suppose otherwise.
	Then there exists $s\in P^*$ with $o(s)=\exp(P^*)=p^{b}$ such that $s^{p}\notin \mathrm{C}_{P^*}(P_0^*)$, implying $s\notin \mathrm{C}_{P^*}(P_0^*)$.
	Since $P^*$ and $\mathrm{C}_{P^*}(P_0^*)$ are both homocyclic,
	we have $o(s^{p})>\exp(\mathrm{C}_{P^*}(P_0^*))$.
	Note that $o(s)>o(s^{p})>\exp(\mathrm{C}_{P^*}(P_0^*))$.
	Applying Step 2, we deduce that
	$G^*$-conjugacy classes of $s$ and of $s^{p}$ lie in distinct $\mathcal{B}^*$-orbits,
	which contradicts Step 4.

	Thus $U\leq \mathrm{Z}(Q^*)$ and $Q^*/U$ is abelian.
	It follows that $Q^*$ has nilpotency class 2.
	For every $s\in P^*$, since $[s,(\sigma^*)^p] = [s^p,\sigma^*] = 1$, we conclude from Step 2 that $|P_0^*| = o(\sigma^*) = p$.

	Since $P^*=P_1^*\times\cdots\times P_n^*$ with $P_i^*\cong\mathsf{C}_{p^b}$ for $1\leq i\leq n$, the number of elements of order $p^b$ in $P^*$ is
		\[
		p^{bn}-p^{(b-1)n}=p^{(b-1)n}(p^n-1).
		\]
		Set $Y=G^*\mathcal{B}^*$ and $N=\mathrm{N}_Y(P^*)$.
Since $G^*\unlhd Y$ and $P^*$ is an abelian Sylow $p$-subgroup of $G^*$, $N$ controls $Y$-fusion in $P^*$.
	Indeed, if $x,x^y\in P^*$ for some $y\in Y$, then $P^*$ and $(P^*)^y$ are Sylow subgroups of $\C_{G^*}(x^y)$; conjugating them inside this centralizer produces an element of $N$ inducing the same conjugation on $x$.
Thus $x^Y\cap P^*=x^N$.
Since $Q^*\leq N$ and $|Q^*:P^*|=p$, we have $|N|_p=p|P^*|$.
Also $P^*\leq\mathrm{C}_N(x)$, so
\[
|x^Y\cap P^*|_p=|N:\mathrm{C}_N(x)|_p\leq p.
\]
Since every element of order $p^{b}$ in $P^*$ lies in a $G^*$-conjugacy class which is not $P_0^*$-invariant by Step 2, we deduce by Step 4 that all elements of order $p^b$ in $P^*$ lie in one $Y$-class, so that its intersection with $P^*$ would be exactly that set, whose size has $p$-part $p^{(b-1)n}$.
Note that $p^{(b-1)n}\leq p$,
and so $(b-1)n\leq 1$.
Since $b=c+a>1$ by Step 1, we obtain $b=2$ and $n=1$.

	Now since $P_0 \cong P_0^* \cong \mathsf{C}_p$ and $P \cong P^* \cong \mathsf{C}_{p^2}$, it follows from \cite[Lemma 2.3]{qian04} that $Q=P  \rtimes P_0\in \mathrm{Syl}_{p}(A)$ is a non-abelian metacyclic $p$-group of order $p^{3}$.
	Consequently, part (3) follows from \cite[Theorem~8.13]{Sambale}.
\end{proof}

\section{Almost simple groups.
	II}\label{sec:simplenon-abelSyl}

We now consider almost simple groups whose socles have non-abelian Sylow $p$-subgroups.
	The following theorem classifies those whose principal $p$-block contains exactly one irreducible character of degree divisible by $p$.

\begin{thm}\label{simple groups}Let $p$ be a prime, and let $A$ be an almost simple group with socle $S$.
	Assume that the Sylow $p$-subgroups of $S$ are non-abelian.
	Then $|\Irr_p(B_{0}(A))|=1$ if and only if $p=2$ and either $\PSL_{2}(q)=S\leq A\leq \mathrm{O}^{2}(\mathrm{P\Sigma L}_2(q))$ where $2^{3}\parallel q\pm1$, or $A=S\in \{ \mathsf{A}_7, \mathrm{PSL}_3(4) \}$.
\end{thm}

The following result reduces the proof of Theorem~\ref{simple groups} to the cases listed as exceptions in part~(1).
Indeed, two characters in $\Irr_p(B_0(S))$ that are not $\Aut(S)$-conjugate give at least two characters in $\Irr_p(B_0(A))$ by Lemma~\ref{extendcharinprincipalblock}(3).

\begin{thm}\label{almostsimple groups} Let $p$ be a prime, and let $A$ be an almost simple group with socle $S$.
	Assume that the Sylow $p$-subgroups of $S$ are non-abelian.
	\begin{enumerate}[itemsep=1pt,topsep=1pt,label=\emph{(\arabic*)}]%
		\item If $p=2$, then $\Irr_{2}(B_{0}(S))$ contains at least two characters of distinct degrees unless $S$ is isomorphic to one of $\fA_7$, $\PSL_{3}(4)$, ${}^2B_{2}(2^{2f+1})$ with $f\geq 1$, or $\PSL_{2}(q)$ with $q\equiv\pm1\pmod8$.
		\item If $p$ is odd, then $\Irr_p(B_0(S))$ contains two characters that are not conjugate in $\Aut(S)$.
		In particular, $|\Irr_p(B_0(A))|\geq 2$.
	\end{enumerate}
\end{thm}

In the Lie-type arguments below, we will use unipotent characters of $G$ to construct characters of $S$.
We first recall how restriction preserves their degrees, automorphism stabilizers, and principal-block membership.

When $S$ is a simple group of Lie type other than the Tits group ${}^2F_4(2)'$, we adopt Hypothesis~\ref{hy}.
	Restriction identifies the unipotent characters of $G$ with those of $S$, preserving degrees and automorphism stabilizers (see \cite[Proposition~2.1]{malle08}).
	If such a character lies in $B_0(G)$, its restriction lies in $B_0(S)$ by Lemma~\ref{basicfactsofprincipalblock}(4).
	We use the notation and degree formulas in \cite[Sections~13.8 and~13.9]{carterbook} for corresponding unipotent characters in $G$ and in $S$.

Assuming Theorem~\ref{almostsimple groups}, we first prove Theorem~\ref{simple groups}.
	We then establish Theorem~\ref{almostsimple groups} by treating the families of simple groups in turn.

\begin{proof}[Proof of Theorem \ref{simple groups}]
	For every $S\leq X\unlhd A$, the Sylow $p$-subgroups of $X$ are non-abelian, so $\Irr_p(B_0(X))\neq\varnothing$ by \cite[Theorem~A]{malle21}.
	Lemma~\ref{extendcharinprincipalblock}(3) then shows that $\Irr_p(B_0(X))$ contains at most $|\mathrm{Irr}_p(B_0(A))|$ $A$-orbits.

	If $S\cong\fA_7$ or $\PSL_3(4)$, the Sylow hypothesis forces $p=2$.
		For $S=\fA_7$, the tables in \textsf{GAP} \cite{GAP} give $|\Irr_2(B_0(S))|=1$ and $|\Irr_2(B_0(\Aut(S)))|=2$; hence $A=S$.
		For $S=\PSL_3(4)$, set $G=\mathrm{PGL}_3(4)$.
		The same tables in \textsf{GAP} \cite{GAP} give one character of even degree in $B_0(S)$, of degree $20$, and three such characters in $B_0(G)$, all of degree $20$.
		If $G\leq A$, then $A/G$ is a $2$-group, which cannot act transitively on these three characters, contrary to the preceding paragraph.
		Otherwise $A\cap G=S$, so $A/S$ is an abelian $2$-group.
		The unipotent character of $S$ of degree $20$ labeled by the partition $(2,1)$ is $\Aut(S)$-invariant and extends to $A$ by \cite[Theorems~2.4 and~2.5]{malle08}.
		Since it is not the Steinberg character, and the defining characteristic of $S$ is 2, it lies in $B_0(S)$.
		Lemmas~\ref{extendcharinprincipalblock}(1)(i) and~\ref{lem: galagher for B0} then give at least $|A:S|$ characters in $\Irr_2(B_0(A))$, so again $A=S$.
		These computations also prove the converse for these two socles.
	
	We may now exclude these two socles in the remaining proof.

	First assume that $|\Irr_p(B_0(A))|=1$.
		Then $\Irr_p(B_0(X))$ contains a unique $A$-orbit for every $S\leq X\unlhd A$.
		By Theorem~\ref{almostsimple groups}, $p=2$ and $S$ is either ${}^2B_2(q^2)$, where $q^2=2^{2f+1}$ and $f\geq1$, or $\PSL_2(q)$ with $q\equiv\pm1\pmod8$.
	
	Suppose that $S={}^2B_{2}(q^2)$ with $q^2=2^{2f+1}$ and $f\geq 1$.
	Note that the Steinberg character of $S$ is the unique irreducible character of $S$ outside the principal 2-block of $S$ (see \cite{Definingcharblock}).
	We now consider two $\mathrm{Aut}(S)$-invariant unipotent characters of $S$, each of degree $\tfrac{1}{\sqrt{2}}q(q^2-1)$ (see \cite{szq}).
	Since $A/S$ is cyclic, Lemma \ref{extendcharinprincipalblock}(1)(i) implies that both extend to distinct characters in $\mathrm{Irr}_2(B_0(A))$.
	This yields the contradiction $|\mathrm{Irr}_2(B_0(A))|\geq 2$.

	Next, suppose that $S=\PSL_{2}(q)$ with $q\equiv\pm1\pmod8$.
	Let $G=\mathrm{PGL}_2(q)$, and observe that $S$ has non-abelian Sylow 2-subgroups.
	Then both $G$ and $S$ have dihedral Sylow $2$-subgroups (see \cite[Pages 142,143]{carter64}).
	Since $|G:S|=\operatorname{gcd}(2,q-1)=2$, the intersection $N:=A\cap G$ equals either $S$ or $G$, and consequently, $N$ also has dihedral Sylow $2$-subgroups.
	By \cite[Theorem 8.1]{Sambale}, we have $|\mathrm{Irr}_2(B_0(N))|=2^{n-2}-1$, where $2^{n}:=|N|_2\geq 2^{3}$.
	The single $A$-orbit on $\Irr_2(B_0(N))$ has odd length $2^{n-2}-1$.
		Let $T/N$ be the Sylow $2$-subgroup of the cyclic group $A/N$, and choose $\theta\in\Irr_2(B_0(N))$.
		Then $T\unlhd A$ and $T\leq A_\theta$.
		Since $T/N$ is cyclic, $\theta$ extends to $T$.
		Lemma \ref{lem: galagher for B0}
		shows that
		$\Irr(T|\theta)\subseteq\Irr_2(B_0(T))$ has size $|T:N|$.
		The single $A$-orbit on $\Irr_2(B_0(T))$ implies that $A_\theta$ acts transitively on $\Irr(T|\theta)$.
		Thus $|T:N|$ divides the odd number $|A_\theta:T|$, so $T=N$ and $|A:N|$ is odd.
	Let $P\in \mathrm{Syl}_{2}(N)$, so that $P\cong \mathsf{D}_{2^{n}}$ with $n\geq 3$.
	By \cite[Theorem 34.8(a)]{berkovich}, $\mathrm{Aut}(P)$ is a $2$-group. Since $|\mathrm{N}_{A}(P):P\mathrm{C}_{A}(P)|$ is odd, we deduce that $\mathrm{N}_{A}(P)=P\mathrm{C}_{A}(P)$. By the Frattini argument, $A=N\mathrm{N}_{A}(P)$, which yields $A=N \mathrm{C}_{A}(P)$.
	Thus, an application of Lemma \ref{isoblock} yields
	\[
	2^{n-2}-1 = |\mathrm{Irr}_2(B_0(N))| = |\mathrm{Irr}_2(B_0(A))| = 1.
	\]
	Hence $n=3$ and $|N|_2=8$.
	Since $S$ has non-abelian Sylow 2-subgroups and $|G:S|=2$, we deduce that $A \cap G = S$, so that $A/S$ is a cyclic group of odd order.
	Therefore, $\PSL_{2}(q)\leq A\leq \mathrm{O}^{2}(\mathrm{P\Sigma L}_2(q))$ with $2^{3}\parallel q\pm1$.

	Conversely, assume that $\PSL_{2}(q)=S\leq A\leq \mathrm{O}^{2}(\mathrm{P\Sigma L}_2(q))$ with $2^{3}\parallel q\pm1$.
	Then $|A:S|$ is odd.
	Let $P\in \mathrm{Syl}_{2}(S)$, and observe that $P\cong \mathsf{D}_8\cong \mathrm{Aut}(P)$.
	This forces $\mathrm{N}_{A}(P)=P\mathrm{C}_{A}(P)$, and hence the Frattini argument yields $A=S \mathrm{N}_{A}(P)=S \mathrm{C}_{A}(P)$.
	Since $|\mathrm{Irr}_2(B_0(S))|=2^{3-2}-1=1$ by \cite[Theorem 8.1]{Sambale}, we conclude by Lemma \ref{isoblock} that $|\mathrm{Irr}_2(B_0(A))|=1$.
\end{proof}

\subsection{Sporadic simple groups and alternating groups}

It remains to prove Theorem~\ref{almostsimple groups}.
	We begin with the sporadic simple groups and the Tits group, for which character tables provide the required pairs.

\begin{pro}\label{sporadicA} Theorem \ref{almostsimple groups} holds
	if $S$ is isomorphic to either a sporadic simple group, or the Tits group $^2F_{4}(2)^{\prime}$.
\end{pro}

\begin{proof}
	The character tables in \textsf{GAP} \cite{GAP} show that, for each such $S$ and each prime $p$ with non-abelian Sylow $p$-subgroups, $B_0(S)$ contains two characters of distinct degrees divisible by $p$.
		Distinct degrees also rule out conjugacy under $\Aut(S)$, so both parts of the theorem follow.
\end{proof}

For alternating groups, we construct the required characters from partitions.
	We recall the partition notation, degree formulas and block membership criteria from \cite{repSymmetic} used in this construction.
Let $n\in \mathbb{N}$.
A \emph{partition} $\lambda=(\lambda_1,\dots,\lambda_l)$ of $n$ is a weakly decreasing sequence of positive integers summing to $n${;} we write $\mathcal{P}(n)$ for the set of all such partitions.
Its \emph{Young diagram}
\[
[\lambda]=\{(i,j)\in \mathbb{N} \times \mathbb{N}\mid 1\le i\le l,\ 1\le j\le\lambda_i\}
\]
consists of nodes $(i,j)$ whose transpose yields the \emph{conjugate partition} $\lambda'$, i.e. $ [\lambda'] = \{(j, i) \mid (i, j) \in [\lambda]\} $.
The irreducible characters of $ \mathsf{S}_n $ are naturally parametrized by the elements of $ \mathcal{P}(n)$,
with $\chi^\lambda$ denoting the character corresponding to $\lambda$.
For each node $(i, j)$ of $[\la]$, if we denote by $h_{i,j}(\la)$ the corresponding \emph{hook length}
which is the cardinality of the \emph{hook}
\[
H_{i,j}(\lambda) = \{(i,j)\} \sqcup \{(i, y) \mid j + 1 \leq y \leq \lambda_i\} \sqcup \{(x, j) \mid i + 1 \leq x \leq \lambda_j'\},
\]
and $ \mathcal{H}(\lambda) $ the multiset of hook lengths of $ \lambda $,
then the degree of $\chi^{\la}$ is expressed by the hook length formula \cite[Theorem 2.3.21]{repSymmetic}
\[\chi^{\lambda}(1)=\frac{n!}{\prod_{h\in \mathcal{H}(\lambda)}h},\]
whence $\chi^\lambda(1)=\chi^{\lambda'}(1)$.
For $t\in \mathbb{N}$, the $t$-\emph{core} $C_t(\lambda)$ of $\lambda$ is the partition obtained by successively removing all $t$-hooks from $[\lambda]$.
Now fix a prime $p$ and write $n=\alpha_kp^{k}+\cdots+\alpha_1 p+\alpha_0$ in $p$-adic form.
Then $\chi^\lambda$ lies in the principal $p$-block of $\mathsf{S}_n$ precisely when
the $p$-cores of $\lambda$ and $(n)$ coincide (i.e. $C_p(\lambda)=(\alpha_0)$).
For $t\geq1$, let $\mathcal{H}^t(\lambda)$ denote the submultiset of hook lengths divisible by $t$.
	Writing $v_p$ for the $p$-adic valuation, the hook-length formula gives
	\[
	v_p(\chi^\lambda(1))=
	\sum_{j\geq1}\left(\left\lfloor\frac{n}{p^j}\right\rfloor-|\mathcal{H}^{p^j}(\lambda)|\right).
	\]
	Each summand is nonnegative, since $|\mathcal{H}^t(\lambda)|=(n-|C_t(\lambda)|)/t$ where $|C_t(\lambda)|$ denotes the size of the partition $C_t(\lambda)$ (see \cite[\S2.7]{repSymmetic}).
	In particular,
	\[
	|\mathcal{H}^{p^j}(\lambda)|<\alpha_j\quad\text{for some }1\leq j\leq k\quad\Longrightarrow\quad p\mid\chi^\lambda(1),
	\]
	(see also \cite[Lemma~2.4]{macth}).
Passing to the alternating group $\mathsf{A}_n$, every irreducible character arises in one of two ways:
if $ \lambda \neq \lambda' $, then $ (\chi^\lambda)_{\mathsf{A}_n} = (\chi^{\lambda'})_{\mathsf{A}_n} \in \mathrm{Irr}(\mathsf{A}_n) $;
if $ \lambda = \lambda' $, then $(\chi^\lambda)_{\mathsf{A}_n} = \varphi^{\lambda+} + \varphi^{\lambda-} $ with $ \varphi^{\lambda+} \neq \varphi^{\lambda-} \in \mathrm{Irr}(\mathsf{A}_n)$.
Finally, whenever $\lambda\neq\lambda'$ and $\chi^\lambda$ lies in the principal $p$-block of $\mathsf{S}_n$, Lemma~\ref{basicfactsofprincipalblock} ensures that $(\chi^\lambda)_{\mathsf{A}_n}$ also lies in the principal $p$-block of $\mathsf{A}_n$.

\begin{pro}\label{alternating}
	Theorem \ref{almostsimple groups} holds if $S\cong \fA_n$ with $n\geq 5$.
\end{pro}
\begin{proof}
	Let $S=\fA_{n}$ and let $G=\fS_{n}$.
	For $5 \leq n \leq 19$, Theorem \ref{almostsimple groups} holds by direct computation in $\mathsf{GAP}$ \cite{GAP}.
	Now, assume $n > 19$ and let $n=\sum_{j=0}^{k}\alpha_{j}p^{j}$ be its $p$-adic expansion.
	Following the above introduction, we aim to find two distinct partitions $\lambda,\mu$ of $n$ with $C_p(\lambda)=C_p(\mu)=(\alpha_0)$ and $\{\lambda,\mu\}\cap\{\lambda',\mu'\}=\varnothing$, such that $p\mid\chi^\lambda(1)$ and $p\mid\chi^\mu(1)$.
		For $p=2$, we also require distinct degrees.
		For $p>2$, the non-conjugacy condition on the partitions ensures that their restrictions to $S$ are not conjugate in $\Aut(S)\cong\fS_n$, since $n>19$.

	Suppose that $p=2$.
	We define
	\begin{align*}
		\begin{aligned}
			\la=\left\{{\begin{array}{*{10}{l}}
					(n-2,2)&\mathrm{if}~n\equiv0,3\pmod4,&\mathrm{then}&\chi^{\la}(1)=\frac{n(n-3)}{2};\\
					(n-2,1^2)&\mathrm{if}~n\equiv1,2\pmod4,&\mathrm{then}&\chi^{\la}(1)=\frac{(n-1)(n-2)}{2},\\
			\end{array}}\right.
		\end{aligned}
	\end{align*}
	and
	\begin{align*}
		\begin{aligned}
			\mu=\left\{{\begin{array}{*{10}{l}}
					(n-4,1^4)&\mathrm{if}~n\equiv1,2,3,4\pmod8,&\mathrm{then}&\chi^{\mu}(1)=\frac{(n-1)(n-2)(n-3)(n-4)}{2^{3}\cdot3};\\
					(n-4,2^2)&\mathrm{if}~n\equiv0,5\pmod8,&\mathrm{then}&\chi^{\mu}(1)=\frac{n(n-1)(n-4)(n-5)}{2^{2}\cdot3};\\
					(n-6,1^6)&\mathrm{if}~n\equiv6\pmod8,&\mathrm{then}&\chi^{\mu}(1)=\frac{(n-1)(n-2)(n-3)(n-4)(n-5)(n-6)}{2^{4}\cdot3^{2}\cdot5};\\
					(n-4,4)&\mathrm{if}~n\equiv7\pmod8,&\mathrm{then}&\chi^{\mu}(1)=\frac{n(n-1)(n-2)(n-7)}{2^{3}\cdot3}.\\
			\end{array}}\right.
		\end{aligned}
	\end{align*}
	Since $n>19 $, direct computation confirms that both partitions meet all the requirements.

	Now assume $p>2$.
	As $S$ has non-abelian Sylow $p$-subgroups, we have $n\geq \alpha_kp^{k}\geq p^{k}\geq p^{2}\geq 3p\geq 9$.
	
	Suppose that $n\in \{ \alpha_{k}p^{k}+p-1,\alpha_{k}p^{k}+p, \alpha_{k}p^{k}+2p-2, \alpha_{k}p^{k}+3p-3 \}$.
	We list in Table \ref{tab:partition} the chosen partitions $\lambda$ and $\mu$ together with some relevant hook length data.
	A routine check shows that $\{ \lambda ,\mu \}\cap \{ \lambda', \mu' \}=\varnothing$ and $C_{p}(\la)=C_{p}(\mu)=(\alpha_0)$.
	Furthermore, for $j\geq 2$,
	\begin{center}
		$h_{1,j}(\la), h_{1,j}(\mu)\leq \max\{ h_{1,2}(\lambda),h_{1,2}(\mu) \} \leq\alpha_kp^k-1<\alpha_kp^k$,
	\end{center}
	while $h_{1,1}(\la)$ and  $h_{1,1}(\mu)$ are not divisible by $p^{k}$.
	And all remaining hook lengths in $[\la]$ and $[\mu]$ are bounded by $\max\{ h_{2,1}(\lambda),h_{2,1}(\mu) \}<3p\leq p^{k}$.
	Hence $|\cH^{p^{k}}(\la)|,|\cH^{p^{k}}(\mu)|<\alpha_k$, so both partitions satisfy all required properties.

	\begin{table}[h]
		\renewcommand{\arraystretch}{1}
		\caption{Specific partitions $\lambda$ and $\mu$ and their data.}
		\label{tab:partition}
		\begin{center}
			\scalebox{0.71}{
				\begin{tabular}{cccccc}
					\Xhline{2pt}
					$n$  & $\lambda$ & $\mu$ & $(h_{1,1}(\lambda),h_{1,1}(\mu))$  & $\max\{ h_{1,2}(\lambda),h_{1,2}(\mu) \}$ & $\max\{ h_{2,1}(\lambda),h_{2,1}(\mu) \}$\\
					\toprule
					$\alpha_{k}p^{k}+p-1$      & $(n-p,1^{p})$             & $(n-2p,p,p)$ & $(n,\alpha_{k}p^{k}-p+1)$ & $\alpha_kp^{k}-2$ & $p+1$\\
					$\alpha_{k}p^{k}+p$      & $(n-p,1^{p})$             & $(n-2p,p,p)$ & $(n,\alpha_{k}p^{k}-p+2)$ & $\alpha_kp^k-1$ & $p+1$\\
					$\alpha_{k}p^{k}+2p-2$      & $(n-2p,1^{2p})$             & $(n-2p,p,1^{p})$ & $(n,\alpha_{k}p^{k}+p-1)$ & $\alpha_kp^{k}-2$ & $2p$\\
					$\alpha_{k}p^{k}+3p-3$      & $(n-3p,p,p,1^{p})$             & $(n-3p,p,p-1,1^{p+1})$ & $(\alpha_{k}p^{k}+p-1,\alpha_{k}p^{k}+p)$ & $\alpha_kp^{k}-2$ & $2p+2$\\
					\Xhline{2pt}
			\end{tabular}}
		\end{center}
	\end{table}

	Henceforth we assume $n\notin \{ \alpha_{k}p^{k}+p-1,\alpha_{k}p^{k}+p, \alpha_{k}p^{k}+2p-2, \alpha_{k}p^{k}+3p-3 \}$.
	Therefore, $p^{k}\nmid m$ for $m\in \{ n-p+1, n-p, n-2p+2, n-3p+3 \}$.
	Indeed, as $(\alpha_k-1)p^{k} < m<n< (\alpha_k+1)p^{k}$, $p^{k}\mid m$ would force $m=\alpha_kp^{k}$, contradicting the exclusion of the four values above.

	Assume $n<\alpha_k p^k+p+2$ and define
	\[
	\la=(\alpha_{k}p^{k}+\alpha_{0}-p,p,1^{n-\alpha_{k}p^{k}-\alpha_{0}}),~~\mu=(\alpha_{k}p^{k}+\alpha_{0}-2p,2^p,1^{n-\alpha_{k}p^{k}-\alpha_{0}}).
	\]
	A straightforward verification shows that $\la$ and $\mu$ are partitions of $n$ such that $\{ \lambda ,\mu \}\cap \{ \lambda', \mu' \}=\varnothing$ and $C_{p}(\la)=C_{p}(\mu)=(\alpha_0)$.
	Moreover, for $j\geq 2$,
	\begin{center}
		$h_{1,j}(\la), h_{1,j}(\mu)\leq \max\{ h_{1,2}(\lambda), h_{1,2}(\mu) \}= h_{1,2}(\lambda)=\alpha_{k}p^{k}+\alpha_{0}-p<\alpha_{k}p^{k}$,
	\end{center}
	while $h_{1,1}(\la)=n-p+1$ and  $h_{1,1}(\mu)=n-p$ are not divisible by $p^{k}$.
	And all remaining hook lengths in $[\la]$ and $[\mu]$ are bounded by $\max\{ h_{2,1}(\lambda),h_{2,1}(\mu) \}=n-\alpha_{k}p^{k}-\alpha_{0}+p+1<2p+3\leq 3p\leq p^{k}$.
	Consequently, $|\cH^{p^{k}}(\la)|,|\cH^{p^{k}}(\mu)|<\alpha_k$, and both partitions satisfy every required property.

	Finally, we assume that $n\ge \alpha_k p^k+p+2$.
	Given that  $\sum_{j=0}^k \alpha_j p^j$ is the $p$-adic expansion of $n$ with $k \geq 2$, we deduce $\alpha_j>0$ for some $1\leq j\leq k-1$, and so $n-\alpha_k p^k-\alpha_0-p\ge 0$.
	Now, define
	\begin{align*}
		\begin{aligned}		\la&=(\alpha_{k}p^{k}+\alpha_{0}-2p,p,p,p,1^{n-\alpha_{k}p^{k}-\alpha_{0}-p}),\\[2pt]
			\mu&=\left\{{\begin{array}{*{10}{l}}(\alpha_{k}p^{k}+\alpha_{0}-p,2^p,1^{n-\alpha_{k}p^{k}-\alpha_{0}-p}), &\mathrm{if}~ \alpha_{0}\neq1,\\[2pt]
					(\alpha_{k}p^{k}+\alpha_{0}-p,p,p,1^{n-\alpha_{k}p^{k}-\alpha_{0}-p}), &\mathrm{if} ~ \alpha_{0}=1. \end{array}}\right.
		\end{aligned}
	\end{align*}
	Since $\alpha_k p^k+\alpha_0-3p\ge p^k-3p\ge 0$, both $\lambda$ and $\mu$ are partitions of $n$.
	A routine check gives $\{ \lambda ,\mu \}\cap \{ \lambda', \mu' \}=\varnothing$ and $C_{p}(\la)=C_{p}(\mu)=(\alpha_0)$.
	Furthermore, for $i\geq 2$,
	\[
	h_{i,j}(\la), h_{i,j}(\mu)\leq  \max \{ h_{2,1}(\lambda), h_{2,1}(\mu) \}=h_{2,1}(\lambda)=n-\alpha_kp^{k}-\alpha_0+2<1+\sum_{j=0}^{k-1} (p-1) p^{j}=p^{k},
	\]
	while $ h_{1,j}(\la), h_{1,j}(\mu) \leq \alpha_kp^k+\alpha_0-p<\alpha_{k}p^{k}$ for $j\geq 3$.
	The remaining first-row hook lengths are
	$h_{1,1}(\lambda)=n-3p+3$, $h_{1,2}(\lambda)=\alpha_k p^k+\alpha_0-2p+2$ and
	\[
	h_{1,1}(\mu)=\begin{cases}
		n-p, &\mathrm{if}~\alpha_0\ne 1,\\[2pt]
		n-2p+2, &\mathrm{if}~\alpha_0=1,
	\end{cases}  ~~~~h_{1,2}(\mu) =
	\begin{cases}
		\alpha_k p^k+\alpha_0-1, &\mathrm{if}~ \alpha_0\ne 1,\\[2pt]
		\alpha_k p^k+\alpha_0-p+1, &\mathrm{if}~ \alpha_0=1,
	\end{cases}{;}
	\]
	none of them is divisible by $p^{k}$.
	As a consequence, $|\cH^{p^{k}}(\la)|,|\cH^{p^{k}}(\mu)|<\alpha_k$,
	and both partitions satisfy all required properties.
\end{proof}

\subsection{Simple groups of Lie type}

The sporadic and alternating cases leave the simple groups of Lie type.
	We treat the Suzuki and Ree groups separately, using their unipotent character degrees.

\begin{pro}\label{suzukiree}
	Theorem \ref{almostsimple groups} holds if $S$ is isomorphic to a Suzuki or Ree group.
\end{pro}

\begin{proof}
	Since Sylow $p$-subgroups of $S$ are non-abelian, it follows from \cite[Theorem I]{walter69} and \cite[Theorem]{SZ16} that
	\begin{center}
		$(S,p)\in \{ ({}^{2}B_2(2^{2f+1}),2), ({}^{2}G_2(3^{2f+1}),3), ({}^{2}F_4(2^{2f+1}),2), ({}^{2}F_4(2^{2f+1}),3) \}$.
	\end{center}
	We observe that, in all these cases, the principal $p$-block $B_0(S)$ is the unique unipotent $p$-block of positive defect.
	Indeed, if $p$ is the defining prime, then the principal $p$-block is the unique block of positive defect by \cite{Definingcharblock}.
	If $p$ is non-defining, then necessarily $(S,p)=({}^{2}F_4(2^{2f+1}),3)$.
	The assertion then follows from \cite[Bemerkung~1]{malle90}.

	We first consider $(S,p)=({}^{2}B_2(2^{2f+1}),2)$.
	Note that, as shown in \cite{szq}, $\mathrm{Irr}_2(B_0(S))=\{ \theta_1,\theta_2 \}$ with $\theta_1(1)=\theta_2(1)=2^{f}(2^{2f+1}-1)$.
	Since $A/S$ is cyclic of odd order, Clifford's theorem shows that every character in $\Irr(A|\theta)$ has odd degree whenever $\theta\in\Irr(B_0(S))$ has odd degree.
	Therefore, every character in $\mathrm{Irr}_2(B_0(A))$ must lie over $\theta_1$ or $\theta_2$.
	Each $\theta_i$ is $\Aut(S)$-invariant by \cite[Theorem~2.5]{malle08}, and hence extends to $A$ because $A/S$ is cyclic.
	Consequently, every character in $\mathrm{Irr}_2(B_0(A))$ shares the same degree by Lemma \ref{extendcharinprincipalblock}(1)(ii).

	We now assume that $(S,p)\in \{ ({}^{2}G_2(3^{2f+1}),3), ({}^{2}F_4(2^{2f+1}),2), ({}^{2}F_4(2^{2f+1}),3) \}$.
	It suffices to find two unipotent characters $\theta_1,\theta_2$ of $S$ with distinct degrees and $1<\theta_i(1)_p<|S|_p$.
		They are $\Aut(S)$-invariant by \cite[Theorem~2.5]{malle08}, and lie in $B_0(S)$ by the positive-defect assertion above.
	Indeed, if two such characters $\theta_1,\theta_2$ exist, then since $A/S$ is cyclic, Lemma~\ref{extendcharinprincipalblock}(1) shows that each $\theta_i$ extends to some $\chi_i\in\operatorname{Irr}_p(B_0(A))$ for $i=1,2$, so that $\chi_1(1)\neq \chi_2(1)$.
	
	These characters may be read off from the list of unipotent character degrees in \cite[Section~13.9]{carterbook}.
	Retaining the notation in \cite[Section~13.9]{carterbook},
	if $(S,p)=({}^{2}G_2(3^{2f+1}),3)$, we take two unipotent characters of distinct degrees
	\[
	\frac{1}{\sqrt{3}} q\Phi_1(q)\Phi_2(q)\Phi_4(q)
	\quad\text{and}\quad
	\frac{1}{2\sqrt{3}} q\Phi_1(q)\Phi_2(q)\Phi_{12}'(q),
	\]
	respectively, where $q^2=3^{2f+1}$ and $\Phi_{12}'(q)=q^2-\sqrt{3}q+1$;
	if $S={}^{2}F_4(2^{2f+1})$ with $p\in\{2,3\}$, we take $\theta_1=\varepsilon'$ and $\theta_2=\varepsilon''$, of distinct degrees
	\[
	q^2\Phi_{12}(q)\Phi_{24}(q)
	\quad\text{and}\quad
	q^{10}\Phi_{12}(q)\Phi_{24}(q),
	\]
	respectively, where $q^2=2^{2f+1}$.
	When $p$ is the defining prime, it is straightforward to verify that the $\theta_i$ satisfy our requirements.
	Finally, suppose that $(S,p)=({}^{2}F_4(2^{2f+1}),3)$.
	Then $3$ divides both $\Phi_{12}(q)$ and $\Phi_4(q)$, and $\Phi_4(q)\Phi_{12}(q)\Phi_{24}(q)$ divides $|S|$ (with $q^2=2^{2f+1}$), so the $\theta_i$ again satisfy the required conditions.
\end{proof}

For the other groups of Lie type, we will mainly use unipotent characters.
	The following lemma supplies semisimple characters for the low-rank linear and unitary cases in non-defining characteristic.

\begin{lem}\label{lem: L3-L5}
	Assume Hypothesis \ref{hy}, and let $S=\PSL_{n}^{\eps}(q)$ with $n\in \{ 3,4 \}$ and $p\mid q-\eps$.
		Let $\zeta$ be a generator of the Sylow $p$-subgroup of the cyclic group $\mathbb{F}_{q^{2}}^{\times}$, and choose a semisimple element $s_2\in G^*=\SL_{n}^{\eps}(q)$ with eigenvalues $\zeta$, $\zeta^{\epsilon q}$, $\zeta^{-\epsilon q-1}$, and $1$ with multiplicity $n-3$.
		In case (2), also let $s_1=\mathrm{diag}(\zeta,\zeta^{-1},1)$.
		Write $\chi_i:=\chi_{s_i}$ for the corresponding semisimple characters of $G$ whenever $s_i$ is defined.
		Then the following hold.
	\begin{enumerate}[itemsep=1pt,topsep=1pt,label=\emph{(\arabic*)}]
		\item If $p = 2$, then $(\chi_2)_S \in \mathrm{Irr}_2(B_0(S))$, with degree $q^3-\epsilon$ when $n = 3$ and $(q^4-1)\Phi_3(\epsilon q)$ when $n = 4$.
		
		\item If $p=n=3$ and $9\mid q-\eps$, then $(\chi_1)_S,(\chi_2)_S\in\Irr_3(B_0(S))$ have degrees $(q+\eps)\Phi_3(\eps q)$ and $\Phi_3(\eps q)$, respectively.
	\end{enumerate}
\end{lem}
\begin{proof}
	First note that
	$|\mathrm{C}_{G^*}(s_1)| = |\mathrm{GL}_{n-2}^\epsilon(q)| \cdot (q - \epsilon)$,
	and
	\[
	|\mathrm{C}_{G^*}(s_2)| =
	\begin{cases}
		|\mathrm{GL}_{n-3}^\epsilon(q)| \cdot (q^2 - 1), & \text{if } p = 2, \\
		|\mathrm{GL}_{n-3}^\epsilon(q)| \cdot |\mathrm{GL}_2^\epsilon(q)|, & \text{if } p > 2 \text{ and } 3 \nparallel q - \epsilon.
	\end{cases}
	\]
	Recall that  $|\mathrm{GL}_n^{\epsilon}(q)|=q^{n(n-1)/2}\prod_{j=1}^{n} (q^{j}-\epsilon^{j})$ and $|\mathrm{SL}_n^{\epsilon}(q)|=q^{n(n-1)/2}\prod_{j=2}^{n} (q^{j}-\epsilon^{j})$, and so
	\[
	\chi_1(1) = |G^* : \mathrm{C}_{G^*}(s_1)|_{r'} = (q + \epsilon) \Phi_3(\epsilon q) \quad \text{if } n = 3,
	\]
	and
	\[
	\chi_2(1) = |G^* : \mathrm{C}_{G^*}(s_2)|_{r'} =
	\begin{cases}
		q^3-\epsilon, & \text{if } p = 2 \text{ and } n = 3, \\
		(q^4-1)\Phi_3(\epsilon q), & \text{if } p = 2 \text{ and } n = 4, \\
		\Phi_3(\epsilon q), & \text{if } p=n=3 \text{ and } 9 \mid q - \epsilon.
	\end{cases}
	\]
	It is routine to check that $p \mid \chi_i(1)$.
	Since each $s_i$ under consideration is a $p$-element,
	Lemma~\ref{lem:semisimple character} gives $\chi_i \in \mathrm{Irr}(B_0(G))$.
	A comparison of eigenvalues and their multiplicities shows that $s_i$ and $s_i z$ are never $G^*$-conjugate for any nontrivial $z \in \mathrm{Z}(G^*)$.
	Since $\chi_i \in \mathrm{Irr}_p(B_0(G))$, it follows from Lemma~\ref{lem:semisimple character} that $(\chi_i)_S \in \mathrm{Irr}_p(B_0(S))$.
\end{proof}

We now treat the case $p=2$.

\begin{pro}\label{Lie type} Theorem \ref{almostsimple groups} holds for $S$ a simple group of Lie type and $p=2$.
\end{pro}
\begin{proof}
	Assume that $S$ is not one of $\fA_7$, $\PSL_3(4)$, ${}^2B_2(2^{2f+1})$ with $f\geq1$, or $\PSL_2(q)$ with $q\equiv\pm1\pmod8$.
		We will prove that $\Irr_2(B_0(A))$ contains two characters of distinct degrees.
		Since $S$ has non-abelian Sylow $2$-subgroups, Walter's theorem \cite[Theorem~I]{walter69} and our exclusions imply that $S\ncong\PSL_2(q)$.
		We may also exclude the groups already treated in Propositions~\ref{sporadicA} and~\ref{suzukiree}.
		Assume Hypothesis~\ref{hy}, and write $q=r^f$.
		We use the notation and degrees for unipotent characters from \cite[Sections~13.8 and~13.9]{carterbook}.
		For a unipotent character $\rho$ of $S$, we write $\widetilde{\rho}$ for the corresponding unipotent character of $G$ with $\widetilde{\rho}_S=\rho$ (see \cite[Proposition~2.1]{malle08}).
		Corresponding characters share the same label and degree.

	 By Lemma \ref{basicfactsofprincipalblock}(4), it suffices to find $\alpha,\beta\in\Irr_2(B_0(S))$ with $\alpha(1)<\beta(1)$ such that $\alpha$ is the restriction of a unipotent character $\widetilde{\alpha}\in\Irr(B_0(G))$,
		$\widetilde{\alpha}$ extends to $\Aut(S)$ when $S\ncong D_4(q)$, and $\beta(1)/\alpha(1)\geq q^6$ when $S\cong D_4(q)$.

	Indeed, suppose first that $S\ncong D_4(q)$, and set $H=A\cap G$.
		By \cite[Theorem~2.5.12]{cfsg3}, $\Aut(S)/G$ is abelian, so $A/H\cong AG/G$ is abelian.
		Since $\widetilde{\alpha}_S=\alpha$ is irreducible,
		$\theta:=\widetilde{\alpha}_H$ is irreducible and lies in $B_0(H)$ by Lemma~\ref{basicfactsofprincipalblock}(4).
		Moreover, $\theta$ extends to $A$.
		Lemma~\ref{extendcharinprincipalblock}(1)(i) therefore gives an extension
		$\chi\in\Irr(B_0(A))$ of $\theta$, and $\chi(1)=\alpha(1)$.
		Choose $\psi\in\Irr(B_0(A))$ lying above $\beta$ by Lemma~\ref{basicfactsofprincipalblock}(3).
		Clifford's theorem gives $\beta(1)\mid\psi(1)$, so
		$\psi(1)\geq\beta(1)>\alpha(1)=\chi(1)$.
		Thus $\chi,\psi\in\Irr_2(B_0(A))$ have distinct degrees.
	If $S\cong D_4(q)$, then $|\Aut(S):S|\leq24f<r^{6f}=q^6$.
		Choose $\chi,\psi\in\Irr(B_0(A))$ lying above $\alpha,\beta$, respectively.
		Since $\chi$ is an irreducible constituent of $\alpha^A$, Clifford's theorem gives
		\[
		\chi(1)\leq |A:S|\alpha(1)\leq |\Aut(S):S|\alpha(1)<q^{6}\alpha(1)
		\leq \beta(1)\leq\psi(1).
		\]
		Both degrees are even, as required.
	
	We now construct $\alpha$ and $\beta$.
	For unipotent characters $\widetilde{\alpha}$ and $\alpha=\widetilde{\alpha}_S$ chosen below with $S\ncong D_4(q)$, \cite[Theorems 2.4 and 2.5]{malle08} shows that both $\widetilde{\alpha}$ and $\alpha$ extend to $\Aut(S)$.

Suppose first that $S$ is an exceptional simple group of Lie type.
Then $p=2$ is a bad prime for $\mathbf{G}$.
If $r=2$, every unipotent character of $G$ other than the Steinberg character lies in $B_0(G)$ by \cite{Definingcharblock}.
If $r>2$, the unipotent characters in $B_0(G)$ are described in \cite[Th\'eor\`emes~A and~A.BIS, Section~3.2]{Engunipotent2blok}.
We now take two unipotent characters $\widetilde{\alpha},\widetilde{\beta}\in \mathrm{Irr}_2(B_0(G))$ and list $\alpha=\widetilde{\alpha}_S$ and $\beta:=\widetilde{\beta}_S$ in increasing order of degree in Table \ref{tab:type Ex}.
In particular, for $E_7(q)$ and $E_8(q)$, the characters $\widetilde{\alpha}$ and $\widetilde{\beta}$ (corresponding to $\alpha$ and $\beta$ in Table~\ref{tab:type Ex}) belong to the principal $e$-Harish--Chandra series for both $e=1$ and $e=2$, where $e=e_2(q)$.
It is then routine to check that $\alpha$ and $\beta$ satisfy our requirements.

\begin{table}[h]
	\renewcommand{\arraystretch}{1.1} \centering \tabcolsep=1.1cm
	
	\caption{Some unipotent characters in $\Irr_{2}(B_{0}(S))$ for exceptional groups.}
	\label{tab:type Ex}
	\begin{tabular}{ccc}
		\Xhline{1.5pt}
		Type   & Characters  & Character Degrees\\ \Xcline{1-3}{1pt}
		\multirow{2}{*}{$G_{2}(q)$} &$G_2[-1]$& $\frac{1}{2}q\Phi_{1}^{2}\Phi_{3}$\\
		&                    $\phi_{2,2}$ & $\frac{1}{2}q\Phi_{2}^{2}\Phi_{6}$ \\ \Xcline{1-3}{0.7pt}
		
		\multirow{2}{*}{${}^{3}D_{4}(q)$} &${}^{3}D_{4}[1]$& $\frac{1}{2}q^{3}\Phi_{1}^{2}\Phi_{12}$\\
		&                    $\phi_{2,1}$ & $\frac{1}{2}q^{3}\Phi_{2}^{2}\Phi_{6}^{2}$ \\ \Xcline{1-3}{0.7pt}
		
		\multirow{2}{*}{$F_{4}(q)$} &$F_{4}[i]$& $\frac{1}{4}q^{4}\Phi_{1}^{4}\Phi_{2}^{4}\Phi_{3}^{2}\Phi_{6}^{2}$\\
		&                   $B_{2},\eps$ & $\frac{1}{2}q^{13}\Phi_{1}^{2}\Phi_{3}^{2}\Phi_{8}$ \\ \Xcline{1-3}{0.7pt}

		\multirow{2}{*}{ $E_{6}(q)$} &$D_{4},1$ &
		$\frac{1}{2}q^{3}\Phi_{1}^{4}\Phi_{3}^{2}\Phi_{5}\Phi_{9}$\\
		&                   $D_{4},\eps$
		& $\frac{1}{2}q^{15}\Phi_{1}^{4}\Phi_{3}^{2}\Phi_{5}\Phi_{9}$ \\ \Xcline{1-3}{0.7pt}
		
		\multirow{2}{*}{ ${}^{2}E_{6}(q)$} &${}^{2}A_{5},1$ &
		$q^{4}\Phi_{1}^{3}\Phi_{3}^{2}\Phi_{4}^{2}\Phi_{8}\Phi_{12}$\\
		&                   ${}^{2}A_{5},\eps$
		& $q^{13}\Phi_{1}^{3}\Phi_{3}^{2}\Phi_{4}^{2}\Phi_{8}\Phi_{12}$ \\ \Xcline{1-3}{0.7pt}
		
		\multirow{2}{*}{ $E_{7}(q)$} &$\phi_{168,6}$ &
		$q^6\Phi_4^2\Phi_7\Phi_8\Phi_9\Phi_{12}\Phi_{14}\Phi_{18}$\\
		& $\phi_{168,21}$ &
		$q^{21}\Phi_4^2\Phi_7\Phi_8\Phi_9\Phi_{12}\Phi_{14}\Phi_{18}$\\ \Xcline{1-3}{0.7pt}
		
		\multirow{2}{*}{$E_{8}(q)$} &$\phi_{28,8}$&
		$\frac{1}{2}q^3\Phi_4^2\Phi_7\Phi_8\Phi_{12}\Phi_{14}\Phi_{15}\Phi_{18}\Phi_{20}\Phi_{24}$\\
		& $\phi_{28,68}$ &
		$\frac{1}{2}q^{63}\Phi_4^2\Phi_7\Phi_8\Phi_{12}\Phi_{14}\Phi_{15}\Phi_{18}\Phi_{20}\Phi_{24}$\\ \Xhline{1.5pt}

	\end{tabular}

\end{table}

Now suppose that $S$ is a classical simple group of Lie type.
	If $r=2$, all unipotent characters of $G$ other than the Steinberg character lie in $B_0(G)$ by \cite{Definingcharblock}.
	If $r>2$, all unipotent characters of $G$ lie in $B_0(G)$ by \cite[Theorem~21.14]{CE04}.
	In particular, the unipotent characters of $G$ chosen below lie in $B_0(G)$, and their restrictions lie in $B_0(S)$.

Assume first that $S\cong\PSL_3^\epsilon(q)$.
	Let $\alpha$ be the unipotent character of $S$ labeled by the partition $(2,1)$, of degree $q(q+\eps)$.
	If $r>2$, Lemma~\ref{lem: L3-L5}(1) gives a semisimple character $\widetilde{\beta}\in\Irr(B_0(G))$ of degree $q^3-\eps$ such that $\beta=\widetilde{\beta}_S\in \mathrm{Irr}(B_0(S))$.
	Both $\alpha(1)$ and $\beta(1)$ are even, and $\alpha(1)<\widetilde{\beta}(1)=\beta(1)$.
Suppose that $r=2$ in this case.
	Since $S$ is simple and is isomorphic to neither $\PSL_3(2)\cong\PSL_2(7)$ nor $\PSL_3(4)$, we have $q\geq4$, with $q=4$ possible only when $\epsilon=-1$.
By the character tables in \cite{FS73}, choose $\beta\in\mathrm{Irr}(S)$ of degree $q(q^2+\eps q+1)$.
Then $\beta(1)_2=q$, so $\beta$ is not the Steinberg character.
	Since every non-Steinberg irreducible character of $S$ lies in $B_0(S)$, $\beta\in\Irr(B_0(S))$.
	Moreover,
	\[
	\beta(1)=q(q^2+\eps q+1)>q(q+\eps)=\alpha(1),
	\]
	where the strict inequality holds for $q\geq4$ and $\eps\in\{\pm1\}$.

Assume next that $S\cong\PSL_4^\epsilon(q)$.
	Let $\alpha$ be the unipotent character of $S$ labeled by the partition $(2,2)$, of degree $q^2(q^2+1)$.
	If $r>2$, Lemma~\ref{lem: L3-L5}(1) gives a semisimple character $\widetilde{\beta}\in\Irr(B_0(G))$ of degree $(q^{4}-1)\Phi_3(\eps q)$ such that $\beta=\widetilde{\beta}_S\in \mathrm{Irr}(B_0(S))$.
	If $r=2$, take $\widetilde{\beta}$ to be the unipotent character of $G$ labeled by the partition $(2,1,1)$, of degree $q^3(q^2+\eps q+1)$.
	In both cases, $\alpha\in \mathrm{Irr}(B_0(S))$ and $\beta=\widetilde{\beta}_S\in \mathrm{Irr}(B_0(S))${;} $\alpha(1)$ and $\beta(1)$ are even and $\alpha(1)<\beta(1)$.

Assume that $S=B_n(2)\cong C_n(2)$.
Then $n>2$, since $B_2(2)\cong\fS_6$ is not simple.
With $q=2$, choose the unipotent characters $\alpha$ and $\beta$ of $S$ labeled by
$\left(\begin{smallmatrix}1~2~n\\0~1 \end{smallmatrix}\right)$ and
$\left(\begin{smallmatrix}1~n-1\\ 1 \end{smallmatrix}\right)$, respectively.
Their degrees are
\[
\alpha(1)=2^3\frac{(2^{2(n-1)}-1)(2^{n-2}-1)(2^n+1)}{(2^2-1)^2}
,\qquad
\beta(1)=2^3\frac{(2^{2n}-1)(2^{2(n-2)}-1)}{(2^2-1)^2}.
\]
Both degrees are even, and $\alpha(1)<\beta(1)$ for $n>2$.

For the remaining classical groups, choose the unipotent characters $\alpha,\beta$ in Table~\ref{tab:BCD}.
	The formulas give distinct even degrees with $\alpha(1)<\beta(1)$.
	For $S\cong D_4(q)$, they give $\alpha(1)=q(q^2+1)^2$ and $\beta(1)=q^7(q^2+1)^2$, so $\beta(1)/\alpha(1)=q^6$, as required.

\begin{table}[h]
	\renewcommand{\arraystretch}{1.2}
	\caption{Some unipotent characters in $\Irr_{2}(B_{0}(S))$ for classical groups. }%
	\label{tab:BCD}
	\begin{center}
		\tabcolsep=0.17cm
		\resizebox{0.96\textwidth}{!}{%
		\begin{tabular}{c|cccc}
			\Xhline{1.5pt}
			Type &     Character   & Condition on $n$ & Partition/Symbol& Character Degree\\
			\Xhline{1pt}
			\multirow{6}{*}{$A_{n}^{\epsilon}(q)~(n\geq4)$}    &\multirow{3}{*}{$\alpha$} & $ n\equiv 0,2\pmod4$&$(n,1)$& $\frac{q(q^{n}-\eps^{n})}{q-\eps}$\\
			& &                    $ n\equiv 1\pmod4$ &$(n-1,1^2)$& $\frac{q^{3}(q^{n}-\eps^{n})(q^{n-1}-\eps^{n-1})}{(q-\eps)(q^{2}-1)}$\\
			& &                    $ n\equiv 3\pmod4$&$(n-1,2)$ & $\frac{q^{2}(q^{n+1}-\eps^{n+1})(q^{n-2}-\eps^{n-2})}{(q-\eps)(q^{2}-1)}$ \\
			\cline{2-5}
			&\multirow{3}{*}{$\beta$} & $ n\equiv 0\pmod4$&$(n-1,1^2)$& $\frac{q^{3}(q^{n}-\eps^{n})(q^{n-1}-\eps^{n-1})}{(q-\eps)(q^{2}-1)}$\\
			& &                    $ n\equiv 2\pmod4$ &$(n-1,2)$ & $\frac{q^{2}(q^{n+1}-\eps^{n+1})(q^{n-2}-\eps^{n-2})}{(q-\eps)(q^{2}-1)}$ \\
			& &                    $ n\equiv 1,3\pmod4$&$(n-2,2,1)$ & $\frac{q^{4}(q^{n+1}-\eps^{n+1})(q^{n-1}-\eps^{n-1})(q^{n-3}-\eps^{n-3})}{(q-\eps)^{2}(q^{3}-\eps)}$
			\\  \Xhline{0.7pt}
			
			\multirow{3}{*}{\begin{tabular}{@{}c@{}}$B_n(q)$, $C_n(q)$\\ $(n\geq 2,\ q>2)$\end{tabular}} &     $\alpha$    &     all $n$           & \begin{math}\left(
				\begin{smallmatrix}
					0~1~n\\
					-
				\end{smallmatrix}\right)
			\end{math}                                      & $\frac{1}{2}q\cdot\frac{(q^{n}-1)(q^{n-1}-1)}{q+1}$ \\  \cline{2-5}
			
			&\multirow{2}{*}{$\beta$} & $2\mid n$&\begin{math}\left(
				\begin{smallmatrix}
					0~n\\
					1
				\end{smallmatrix}\right)
			\end{math} & $\frac{1}{2}q\cdot\frac{(q^{n}-1)(q^{n-1}+1)}{q-1}$\\
			&                    & $2\nmid n$ &\begin{math}\left(
				\begin{smallmatrix}
					1~n\\
					0
				\end{smallmatrix}\right)
			\end{math} & $\frac{1}{2}q\cdot\frac{(q^{n}+1)(q^{n-1}-1)}{q-1}$ \\    \Xhline{0.7pt}

			\multirow{4}{*}{$D_{n}(q)$~$(n\geq 4)$}   &\multirow{2}{*}{$\alpha$} & $2\mid n$&\begin{math}\left(
				\begin{smallmatrix}
					n-1\\
					1
				\end{smallmatrix}\right)
			\end{math} & $q\cdot\frac{(q^{n}-1)(q^{n-2}+1)}{q^2-1}$\\
			&                    & $2\nmid n$ &\begin{math}\left(
				\begin{smallmatrix}
					1&n\\
					0&1
				\end{smallmatrix}\right)
			\end{math} & $q^{2}\cdot\frac{(q^{n-1}+1)(q^{n-1}-1)}{q^2-1}$  \\  \cline{2-5}
			
			&\multirow{2}{*}{$\beta$} &     $n\neq4$           & \begin{math}\left(
				\begin{smallmatrix}
					0~1~2~n-1\\
					~~-~~
				\end{smallmatrix}\right)
			\end{math}                                      & $\frac{1}{2}q^3\cdot\frac{(q^{n}-1)(q^{n-1}-1)(q^{n-2}-1)(q^{n-3}-1)}{(q+1)^{2}(q^2+1)}$ \\
			
			&                    & $n=4$ &\begin{math}\left(
				\begin{smallmatrix}
					1&2&3\\
					0&1&3
				\end{smallmatrix}\right)
			\end{math} & $q^{7}\cdot(q^2+1)^2$ \\  \Xhline{0.7pt}

			\multirow{6}{*}{${}^{2}D_{n}(q)$~$(n\geq 4)$} &\multirow{2}{*}{$\alpha$} & $2\mid n$&\begin{math}\left(
				\begin{smallmatrix}
					1~n-1\\
					-~~
				\end{smallmatrix}\right)
			\end{math} & $q\cdot\frac{(q^{n}+1)(q^{n-2}-1)}{q^2-1}$\\
			&                    & $2\nmid n$ &\begin{math}\left(
				\begin{smallmatrix}
					0~1~n\\
					1
				\end{smallmatrix}\right)
			\end{math}  & $q^{2}\cdot\frac{(q^{n-1}+1)(q^{n-1}-1)}{q^2-1}$ \\ \cline{2-5}
			
			&\multirow{4}{*}{$\beta$} & $ n\equiv 1,2\pmod4$&
			\begin{math}\left(
				\begin{smallmatrix}
					0~1~n-1\\
					2~~
				\end{smallmatrix}\right)
			\end{math} & $\frac{1}{2}q^3\cdot\frac{(q^{n}+1)(q^{n-1}-1)(q^{n-2}-1)(q^{n-3}+1)}{(q^2-1)^2}$\\
			&                                                                          &                    $ n\equiv 3\pmod4$ &\begin{math}\left(
				\begin{smallmatrix}
					1~2~n-1\\
					0
				\end{smallmatrix}\right)
			\end{math} & $\frac{1}{2}q^3\cdot\frac{(q^{n}+1)(q^{n-1}+1)(q^{n-2}-1)(q^{n-3}-1)}{(q^2-1)^2}$ \\
			
			&                                                                          &                   $ 4\mid n$ and $n>4$ &\begin{math}\left(
				\begin{smallmatrix}
					2~n-2\\
					~-~
				\end{smallmatrix}\right)
			\end{math} & $q^2\cdot\frac{(q^{n}+1)(q^{2n-2}-1)(q^{n-4}-1)}{(q^2-1)(q^4-1)}$ \\
			&                                                                          &                    $n=4$ &\begin{math}\left(
				\begin{smallmatrix}
					0~1~2~3\\
					1~3
				\end{smallmatrix}\right)
			\end{math} & $q^{7}(q^{4}+1)$ \\ \Xhline{1.5pt}
		\end{tabular}%
		}
	\end{center}
\end{table}

We illustrate the verification of the required conditions on $\alpha$ and $\beta$ in type $A$.
	Let $S\cong\PSL_{n+1}^\epsilon(q)$ with $n\geq4$; by the preceding block and extension arguments, only the degree conditions remain to be checked.
	If $q$ is even, all denominators in these rows are odd, and the displayed powers of $q$ show that both degrees are even.
	Suppose that $q$ is odd.
	When $n$ is even, $\alpha(1)=q(q^n-\eps^n)/(q-\eps)$ is divisible by the even number $q+\eps$.
	For $n\equiv1\pmod4$, the factor $q^{n-1}-\eps^{n-1}$ in $\alpha(1)$ is divisible by $\Phi_4(q)$; for $n\equiv3\pmod4$, the same holds for $q^{n+1}-\eps^{n+1}$.
	The denominators contain no factor $\Phi_4(q)$, so this factor remains after cancellation.
	The same argument applies to $\beta(1)$ when $n\equiv0,2\pmod4$.
	When $n$ is odd, all three exponents $n+1,n-1,n-3$ in $\beta(1)$ are even and at least one is divisible by $4$.
	Thus $\Phi_4(q)$ also divides $\beta(1)$ after cancellation.
	Since $\Phi_4(q)=q^2+1$ is even, both degrees are even in every case.
	Comparison of the formulas gives $\alpha(1)<\beta(1)$; the other classical types are checked in the same way.
	This completes the construction of the required pair and hence the proof.
	\end{proof}

	We turn to part (2) of Theorem~\ref{almostsimple groups} for groups of Lie type.
For odd primes, we distinguish defining from non-defining characteristic, beginning with the former.

\begin{pro}\label{defining Lie}
Theorem~\ref{almostsimple groups} holds for $S$ a simple group of Lie type in odd defining characteristic $p$.
\end{pro}

\begin{proof}
 We may exclude the groups already treated in Propositions~\ref{sporadicA} and~\ref{suzukiree}.
	Since the Sylow $p$-subgroups of $S$ are non-abelian, we also exclude $S\cong\PSL_2(q)$.
	By \cite{Definingcharblock}, the Steinberg character is the only irreducible character of $S$ outside $B_0(S)$.
	It therefore suffices to find two non-Steinberg irreducible characters of $S$ of distinct degrees divisible by $p$: distinct degrees ensure that they are not conjugate in $\Aut(S)$.

If $S\cong\PSL_3^\eps(q)$, the character tables in \cite{FS73} give two irreducible characters of $S$ of degrees $q(q+\eps)$ and $q(q^2+\eps q+1)$.
	Their degrees are distinct and have $p$-part $q$, so neither is Steinberg.

If $S\cong\PSL_4^\eps(q)$, take the unipotent characters of $S$ labeled by the partitions $(2,2)$ and $(3,1)$, of degrees $q^2(q^2+1)$ and $q(q^2+\eps q+1)$, respectively (see \cite[Section~13.8]{carterbook}).
	Their degrees are distinct and have $p$-parts $q^2$ and $q$, respectively, so neither is Steinberg.

If $S\cong\PSp_4(q)$,
take the unipotent characters of $S$ labeled by
$\left(\begin{smallmatrix}0~1~2\\ - \end{smallmatrix}\right)$ and
$\left(\begin{smallmatrix}0~2\\1 \end{smallmatrix}\right)$,
of degrees $q(q-1)^2/2$ and $q(q+1)^2/2$.
Their degrees are distinct and have $p$-part $q$, so neither is Steinberg.

For the remaining groups, use the pairs of unipotent characters selected in the proof of Proposition~\ref{Lie type} and listed in Tables~\ref{tab:type Ex} and~\ref{tab:BCD}.
	Their displayed degrees are distinct, divisible by $p$, and have $p$-parts strictly smaller than $|S|_p$.
	Thus both characters are non-Steinberg and belong to $\Irr_p(B_0(S))$, as required.
	\end{proof}
	
	It remains to treat odd primes in non-defining characteristic, where the choice of characters must also ensure membership in the principal $p$-block.
	
	\begin{pro}\label{non-defining Lie}
Theorem~\ref{almostsimple groups} holds for $S$ a simple group of Lie type in defining characteristic $r\neq p$, where $p$ is odd.
	\end{pro}
	
	\begin{proof}
Assume that the Sylow $p$-subgroups of $S$ are non-abelian.
	As in the preceding proposition, we may exclude the groups covered by Propositions~\ref{sporadicA} and~\ref{suzukiree}.
	Assume Hypothesis~\ref{hy}, and set $e=e_p(q)$.
	Let $W$ be the Weyl group of $\bG$.
	By \cite[Proposition~2.2]{malle14} and \cite[Theorem~25.14]{MT11},
	we have $p\mid|W|$, and the generic order of $(\bG,F)$ contains a factor $\Phi_{ep^i}$ for some $i\geq1$.
	Note that, by \cite[Proposition~2.1]{malle08},
	restriction gives an $\Aut(S)$-equivariant bijection between the unipotent characters of $G$ and those of $S$, preserving degrees.
	Moreover, a unipotent character in $B_0(G)$ restricts to an irreducible character in $B_0(S)$ by Lemma~\ref{basicfactsofprincipalblock}(4).
	We will use these facts to construct two characters in $\Irr_p(B_0(S))$ that are not conjugate in $\Aut(S)$.

First suppose that $S$ is of exceptional Lie type.
	The divisibility $p\mid|W|$ gives $p=3$ for types $G_2$, $F_4$ and ${}^3D_4$; $p\in\{3,5\}$ for type $E_6^\eps$ with $\epsilon\in \{ \pm 1 \}$; and $p\in\{3,5,7\}$ for types $E_7$ and $E_8$.
	The generic-order condition above gives $e\in\{1,2\}$, except that $e=4$ is also possible for $(G,p)=(E_8(q),5)$.
	For type $E_6^\eps$ with $p=5$, it gives $e=1$ when $\eps=1$ and $e=2$ when $\eps=-1$.

Suppose that $G={}^3D_4(q)$, so that $G=S$ and $p=3$.
	By \cite[Th\'eor\`eme~A and the table on Page 348]{Engunipotent2blok}, there is a unipotent character $\widetilde{\alpha}\in\Irr_3(B_0(G))$ labeled by ${}^3D_4[1]$ when $e=1$ and by $\phi_{2,2}$ when $e=2$.
	To obtain a second character, use the notation of \cite[Table~2.1]{DMof3D4}.
	Choose a semisimple $3$-element $s\in G^*=G$ of type $s_3=(t,t^2,t,t)$ if $e=1$, where $t\in\mathbb F_q^\times$ has order $(q-1)_3$; if $e=2$, choose $s$ of type $s_7=(t,t^2,t,t)$, where $t\in\mathbb F_{q^2}^\times$ has order $(q+1)_3$.
	The corresponding semisimple character $\chi_s$ has degree $(q-\eps)\Phi_3(q)\Phi_6(q)\Phi_{12}(q)$, where $\eps=-1$ for $e=1$ and $\eps=1$ for $e=2$ (see \cite[Tables~2.1 and~2.2b]{DMof3D4}).
	This degree is divisible by $3$, and $\chi_s\in \mathrm{Irr}(B_0(G))$ by Lemma~\ref{lem:semisimple character}(1).
	Since $s\neq1$, the character $\chi_s$ is non-unipotent.
On the other hand, $\widetilde{\alpha}$ is unipotent.
Since automorphisms preserve the unipotent characters, the two
characters cannot be conjugate under $\Aut(S)$.
	Thus $\alpha:=(\widetilde{\alpha})_S$ and $\beta:=(\chi_s)_S$ are two non-$\Aut(S)$-conjugate characters in
$\Irr_3(B_0(S))$.

For the remaining exceptional groups, the unipotent characters in
$B_0(G)$ are described in
\cite[Th\'eor\`eme~A and Section~3.2]{Engunipotent2blok}
for bad primes and in \cite[Theorem~22.9]{CE04} for good primes. Using these results, together with the tables on
pp.~351--354 of \cite{Engunipotent2blok} and computations
with \textsf{CHEVIE} \cite{CHEVIE}, we obtain, in each case,
two unipotent characters in $B_0(G)$ of distinct degrees
divisible by $p$, as listed in Table~\ref{tab:excep2}. More specifically, we choose these unipotent characters in some series $\cE(G,(\bL,\la))$ for a suitable unipotent $e$-cuspidal pair $(\bL,\la)$, where either $\bL=\bT$ is a maximal torus containing a Sylow $e$-torus and $\la=1_{\bT^F}$, or $\bL=\bG$ and $\la$ is an $e$-cuspidal unipotent character of $G$ of non-central defect, such that $\cE(G,(\bL,\la))\subseteq\Irr(B_0(G))$.

We illustrate the verification for $E_8(q)$. The unipotent characters $\phi_{1575,10}$ and $\phi_{1575,34}$ belong to the principal $e$-Harish--Chandra series for $e\in\{1,2,4\}$, as can be checked using \textsf{CHEVIE}. 
In particular, both characters lie in $B_0(G)$.
For $p=7$, we have $e\in\{1,2\}$, and the degrees of both characters are divisible by $\Phi_7(q)\Phi_{14}(q)$.
By Lemma~\ref{pdivide}, we have $7\mid\Phi_7(q)$ if $e=1$ and $7\mid\Phi_{14}(q)$ if $e=2$. Similarly, for $p=5$, the factors $\Phi_5(q)$, $\Phi_{10}(q)$ and $\Phi_{20}(q)$ yield the required divisibility for $e=1,2,4$, respectively.
For $p=3$, the factors $\Phi_3(q)^3$ and $\Phi_6(q)^3$ in the degree formulas ensure that both degrees are divisible by $3$.
The remaining entries of Table~\ref{tab:excep2} are verified similarly.
The restrictions of each pair to $S$ lie in $B_0(S)$ and have distinct degrees divisible by $p$.
This completes the proof for the exceptional groups.

\begin{table}[h]
	\renewcommand{\arraystretch}{1.1}
	
	\caption{Some unipotent characters in $\Irr_p(B_0(G))$ for exceptional groups with $p>2$.}
	\label{tab:excep2}
	\tabcolsep=0.44cm
	\begin{center}
		
		\begin{tabular}{c|ccc}
			\Xhline{2pt}
			Type                              & $e=e_{p}(q)$    & Character & Degree\\ \Xhline{1pt}
			\multirow{4}{*}{\begin{tabular}[c]{@{}l@{}}$G_{2}(q)$\\ $p=3$\end{tabular}} & \multirow{2}{*}{$e=1$} & $G_{2}[1]$ & $\frac{1}{6}q\Phi_{1}^{2}\Phi_{6} $\\
			&                     & $G_{2}[\theta] $& $\frac{1}{3}q\Phi_{1}^{2}\Phi_{2}^{2}$ \\ \cline{2-4}
			& \multirow{2}{*}{$e=2$} &$\phi_{2,1}$ & $\frac{1}{6}q\Phi_{2}^{2}\Phi_{3}$ \\
			&                    & $G_{2}[\theta]$ & $\frac{1}{3}q\Phi_{1}^{2}\Phi_{2}^{2}$ \\ \Xhline{0.7pt}
			
			\multirow{2}{*}{\begin{tabular}[c]{@{}l@{}}$F_{4}(q)$\\ $p=3$\end{tabular}} & \multirow{2}{*}{$e=1,2$} & $\phi_{9,2}$ & $q^2\Phi_3^2\Phi_6^2\Phi_{12}$\\
			& & $\phi_{9,10}$& $q^{10}\Phi_3^2\Phi_6^2\Phi_{12}$\\ \Xhline{0.7pt}
			
			\multirow{2}{*}{\begin{tabular}[c]{@{}l@{}}$E_6(q)$\\ $p=3$\end{tabular}} & \multirow{2}{*}{$e=1,2$} & $E_6[\theta]$ & $\frac13q^7\Phi_1^6\Phi_2^4\Phi_4^2\Phi_5\Phi_8$ \\
			& & $\phi_{81,6}$ & $q^6\Phi_3^3\Phi_6^2\Phi_9\Phi_{12}$\\ \Xhline{0.7pt}
			\multirow{2}{*}{\begin{tabular}[c]{@{}l@{}}${}^2E_6(q)$\\ $p=3$\end{tabular}} & \multirow{2}{*}{$e=1,2$} & ${}^2E_6[\theta]$ & $\frac13q^7\Phi_1^4\Phi_2^6\Phi_4^2\Phi_8\Phi_{10}$ \\
			& & $\phi_{9,6'}$ & $q^6\Phi_3^2\Phi_6^3\Phi_{12}\Phi_{18}$\\ \Xhline{0.7pt}
			
			\multirow{2}{*}{\begin{tabular}[c]{@{}l@{}}$E_{6}(q)$\\ $p=5$\end{tabular}} & \multirow{2}{*}{$e=1$} & $\phi_{20,2}$ & $q^{2}\Phi_{4}\Phi_{5}\Phi_{8}\Phi_{12}$ \\
			&                    & $\phi_{60,5}$ & $q^{5}\Phi_{4}\Phi_{5}\Phi_{8}\Phi_{9}\Phi_{12}$\\ \Xhline{0.7pt}
			
			\multirow{2}{*}{\begin{tabular}[c]{@{}l@{}}${}^{2}E_{6}(q)$\\ $p=5$\end{tabular}} & \multirow{2}{*}{$e=2$} & $\phi_{4,1}$ & $q^{2}\Phi_{4}\Phi_{8}\Phi_{10}\Phi_{12}$ \\
			&                    & $\phi_{4,13}$ & $q^{20}\Phi_{4}\Phi_{8}\Phi_{10}\Phi_{12}$\\ \Xhline{0.7pt}
			
			 \multirow{2}{*}{\begin{tabular}[c]{@{}l@{}}$~~E_{7}(q)$\\ $p=3,5,7$\end{tabular}} & \multirow{2}{*}{$e=1,2$} &$\phi_{210,10}$ & $q^{10}\Phi_{5}\Phi_{7}\Phi_{8}\Phi_{9}\Phi_{10}\Phi_{12}\Phi_{14}\Phi_{18}$ \\
			&                    & $\phi_{210,13}$ & $q^{13}\Phi_{5}\Phi_{7}\Phi_{8}\Phi_{9}\Phi_{10}\Phi_{12}\Phi_{14}\Phi_{18}$\\
			\Xhline{0.7pt}
			
			\multirow{2}{*}{\begin{tabular}[c]{@{}l@{}}$~~E_{8}(q)$\\ $p=3,5,7$\end{tabular}} & \multirow{2}{*}{$e=1,2,4$} & $\phi_{1575,10}$ & $\frac{1}{3}q^{8}\Phi_{3}^{3}\Phi_{5}^{2}\Phi_{6}^{3}\Phi_{7}\Phi_{10}^{2}\Phi_{12}^{2}\Phi_{14}\Phi_{15}\Phi_{20}\Phi_{24}\Phi_{30}$ \\
			& &                    $\phi_{1575,34}$ & $\frac{1}{3}q^{32}\Phi_{3}^{3}\Phi_{5}^{2}\Phi_{6}^{3}\Phi_{7}\Phi_{10}^{2}\Phi_{12}^{2}\Phi_{14}\Phi_{15}\Phi_{20}\Phi_{24}\Phi_{30}$\\ \Xhline{2pt}
			
		\end{tabular}
	\end{center}
\end{table}

Now suppose that $S$ is classical.
	Let $\bL_e$ be the centralizer of a Sylow $e$-torus of $\bG$, and set $W_e=W_{\bG}(\bL_e)$.
	By Section~\ref{sec:e-Harish-Chandra}, the principal $e$-Harish-Chandra series $\cE(G,(\bL_e,1_{\bL_e^F}))$ is contained in $\Irr(B_0(G))$.
	Its relative Weyl group has a quotient isomorphic to $\fS_b$, with $b=a$ or $a-1$ as in Table~\ref{tab:relativeWeyl} (see \cite[Example~3.5.15]{GeckMalle} for the index-two case).  %
We claim that $p\leq b$. Indeed, since the Sylow $p$-subgroups of $G$ are non-abelian, \cite[Proposition~2.2]{malle14} implies that $\Phi_{ep^i}(q)$ occurs in the order polynomial of $G$ for some $i\geq1$. As in the argument of \cite[Section~4]{HSF23}, the occurrence of $\Phi_{ep^i}(q)$ in the order polynomial of $G$ implies $e'p^i\leq n$, by inspection of the order
formulas for classical groups. Hence $a=\lfloor n/e'\rfloor\geq p^i\geq p$,
and the claim follows when $b=a$. Thus we may assume
that $G$ is of type $D_n^\epsilon$ with
$n=ae'$ and $\epsilon\neq\delta^a$ (see Table~\ref{tab:relativeWeyl}), so $b=a-1$. Recall that the order polynomial of $G$ is
\[
 q^{n(n-1)}(q^n-\epsilon)
 \prod_{j=1}^{n-1}(q^{2j}-1).
\]
Since $\epsilon\neq\delta^a$,  it is routine to check that $\Phi_{ep^i}(q)$ cannot occur as a factor of $q^n-\epsilon$. Thus  $\Phi_{ep^i}(q)$ divides $q^{2j}-1$ for some $j<n$, so $e'p^i\mid j$.
Hence $b=a-1\geq p^i$, so $b\geq p$, as claimed.

Suppose that $S=D_4(q)$. Then $p=3$ and $e\in\{1,2\}$.
Let $\tilde{\alpha}$ and $\tilde{\beta}$ be the unipotent characters of $G$ labeled by the symbols
$\left(\begin{smallmatrix}
					2\\2
				\end{smallmatrix}\right)$ and $\left(\begin{smallmatrix}
					1&2\\1&2
				\end{smallmatrix}\right)$,
 of degrees $q^2\Phi_3(q)\Phi_6(q)$ and $q^6\Phi_3(q)\Phi_6(q)$, respectively.
Their symbols have empty $1$-core and empty $1$-cocore, so both lie in the principal $e$-Harish--Chandra series for $e\in\{1,2\}$ (see \cite[Corollary~4.6.16]{GeckMalle}). 
Hence both belong to $B_0(G)$ by Section \ref{sec:e-Harish-Chandra}. 
Thus the restrictions of
$\tilde{\alpha}$ and $\tilde{\beta}$ to $S$ lie in $\Irr_3(B_0(S))$
and have distinct degrees, as required.
We may therefore assume that $S\not\cong D_4(q)$.

For each $\phi\in\Irr(W_e)$, let $\theta_\phi$ be the unipotent
character corresponding to $\phi$ under the isometry
$I_{\bL_e,1_{\bL_e^F}}^{\bG}$. By Section~\ref{sec:e-Harish-Chandra},
if $p\mid\phi(1)$, then $(\theta_\phi)_S\in\Irr_p(B_0(S))$.
If $S$ is not of type $D_n(q)$ with $n$ even, the unipotent characters
of $S$ are $\Aut(S)$-invariant by \cite[Theorem~4.5.11]{GeckMalle};
here type $B_2$ cannot occur, since $p$ is odd and $p\mid |W|$.
Thus, in this case, it suffices to find two distinct irreducible
characters of $W_e$ of $p$-divisible degree.

For the case $S=D_n(q)$ with $n>4$ even, we claim that it suffices to find
two irreducible characters $\phi_1,\phi_2$ of $W_e$ of distinct degrees
divisible by $p$. Indeed, by the $e$-Harish--Chandra comparison theorem (\cite[Theorem~4.6.21]{GeckMalle}),
\[
 \big|[\theta_{\phi_i},R_{\bL_e}^{\bG}(1_{\bL_e^F})]\big|
 =\phi_i(1)\qquad(i=1,2).
\]
By transitivity of Lusztig induction and Asai's formula \cite[Theorem~4.6.9]{GeckMalle}, the two unipotent characters labeled by the same degenerate symbol occur with equal multiplicities in $R_{\mathbf{L}_e}^{\mathbf{G}}(1_{\mathbf{L}_e^F})$.
Consequently, $\theta_{\phi_1}$ and $\theta_{\phi_2}$ cannot be labeled by the same degenerate symbol.
By \cite[Theorem~4.5.11]{GeckMalle}, they are not in the same automorphism orbit.
Thus $(\theta_{\phi_1})_S$ and $(\theta_{\phi_2})_S$ are not conjugate
in $\Aut(S)$.

Suppose  that $b\geq7$. By \cite[Proposition~7.2]{IMNT09},  there are two
irreducible characters of $\fS_b$ of distinct degrees divisible by $p$. Then  we obtain the required characters of $W_e$ by inflation from $\fS_b$.

We may therefore assume that $3\leq p\leq b\leq6$, so that
$p\in\{3,5\}$. 
Assume that $S=D_n(q)$ with $n>4$ even. For $p=3$, we have $e'=1$ and $b=n=6$, so $W_e\cong W(D_6)\cong G(2,2,6)$, which has irreducible characters of degrees $6$ and $9$.
For $p=5$, we have $e'\in\{1,2\}$, and Table~\ref{tab:relativeWeyl} shows that
$b$ is even, forcing $b=6$. Thus, by inflation from $\fS_6$, we obtain
two irreducible characters of $W_e$ of degrees $5$ and $10$.  This completes the proof for type $D_n$ with $n$ even.

We now assume that $S$ is not of type $D_n(q)$ with $n$ even.
By the It\^o--Michler theorem and \cite[Main theorem]{goldstein14}, inspection of the groups in Table~\ref{tab:relativeWeyl} shows that $W_e$ has at least two irreducible characters of degree divisible by $p$, unless $p=3$ and $W_e\cong\fS_{b}$ with $b\in\{3,5\}$.
In the exceptional cases, we have that $a=b\in\{3,5\}$ and $S=\PSL_a^\eps(q)$ with $3\mid q-\eps$.

If $a=3$, the non-abelian Sylow assumption gives $9\mid q-\eps$.
	Lemma~\ref{lem: L3-L5}(2) then provides two characters in $\Irr_3(B_0(S))$ of distinct degrees $\Phi_3(\eps q)$ and $(q+\eps)\Phi_3(\eps q)$.

If $a=5$, let $\widetilde\alpha$ be the unipotent character of $G$ labeled by $(3,1,1)$.
It belongs to the principal $e$-Harish-Chandra series and has degree $q^3\Phi_3(\eps q)\Phi_4(q)$.
Choose $\zeta\in\mathbb F_{q^2}^\times$ of order $3$ and set
$s=\mathrm{diag}(\zeta,\zeta,\zeta^{-1},\zeta^{-1},1)\in G^*=\SL_5^\eps(q)$.
The corresponding semisimple character $\chi_s$ has degree
\[
	\chi_s(1)=|G^*:\mathrm{C}_{G^*}(s)|_{r'}
	=\Phi_3(\eps q)\Phi_4(q)\Phi_5(\eps q).
	\]
By Lemma~\ref{lem:semisimple character}(1),(2),
$\beta=(\chi_s)_S\in\Irr(B_0(S))$, since $o(s)=3$ is coprime to $|\mathrm{Z}(G^*)|$, which divides $5$.
Also $\alpha=(\widetilde\alpha)_S\in\Irr(B_0(S))$.
As $3\mid\Phi_3(\eps q)$, both degrees are divisible by $3$.
Finally, $\Phi_5(\eps q)>q^3$ for $q\geq2$, so $\beta(1)>\alpha(1)$.
This completes the exceptional cases and the proof. 
\end{proof}
	
	The results for the individual families now allow us to complete the proof of Theorem~\ref{almostsimple groups}.
	
	\begin{proof}[Proof of Theorem~\ref{almostsimple groups}]
Propositions~\ref{sporadicA} and~\ref{alternating} treat the sporadic, Tits and alternating groups.
	Proposition~\ref{suzukiree} treats the Suzuki and Ree groups.
	For the remaining simple groups of Lie type, Proposition~\ref{Lie type} proves part (1), and Propositions~\ref{defining Lie} and~\ref{non-defining Lie} prove part (2).
	The final assertion follows from Lemma~\ref{extendcharinprincipalblock}(3), since two characters in different $\Aut(S)$-orbits also lie in different $A$-orbits.
	\end{proof}

	\section{$p$-semiregular partitions for permutation groups}\label{sec:semiregularpartition}
	
	We use partitions into three parts to construct orbits whose lengths are divisible by a prescribed prime.
	Following Dolfi \cite{dolfi00}, we reduce the problem to primitive constituents and show that, for odd primes, the parts can be chosen with sizes that are not all equal.
	
	Let $G$ be a permutation group on a nonempty finite set $\Omega$, which we also denote by $(G, \Omega)$.
	If $\Delta \subseteq \Omega$, we denote by $G_\Delta=\{ g\in G\mid  \alpha g\in \Delta~\text{for all}~\alpha \in \Delta \}$ the \emph{setwise stabilizer} of $\Delta$ in $G$ and, if $\Delta$ is $G$-stable (i.e. $G=G_\Delta$), we denote by $G^\Delta$ the permutation group induced by $G$ on $\Delta$.
	If $\Delta$ is a nonempty $G$-block (i.e. either $\Delta g\cap \Delta=\varnothing$ or $\Delta g=\Delta$ for every $g\in G$), $\Gamma$ is a maximal proper $G$-subblock of $\Delta$, and $\Sigma=\{ \Gamma g \mid g\in G_\Delta  \}$ is the corresponding $G_\Delta$-orbit, we call $((G_\Delta)^{\Sigma},\Sigma)$ a \emph{primitive constituent} of $(G,\Omega)$.

	Given a finite set $\Omega$ and a positive integer $n$ larger than $1$, let
	\[
	\mathcal{P}_n(\Omega)=\{ (\Omega_1,\Omega_2,\dots,\Omega_n )\mid \Omega_i\subseteq \Omega,~ \Omega=\bigsqcup_{i=1}^n \Omega_i\},
	\]
	where $\bigsqcup_{i=1}^n \Omega_i$ denotes the disjoint union of $\Omega_1,\Omega_2,\dots,\Omega_n $, be the set of (ordered) partitions of $\Omega$ with $n$ parts (we allow $\Omega_i=\varnothing$ for some $1\leq i\leq n$).
	We also call $\Omega=\bigsqcup_{i=1}^n \Omega_i$ a partition of $\Omega$ with $n$ parts.
	A partition $\Lambda=(\Lambda_1,\ldots,\Lambda_n)\in\mathcal{P}_n(\Omega)$ is called \emph{unbalanced} if $|\Lambda_j|\neq|\Lambda_k|$ for some $j,k\in\{1,\ldots,n\}$.

	Suppose that $G$ is a permutation group on $\Omega$.
	Then $G$ becomes in a natural way a permutation group on $\mathcal{P}_n(\Omega)$ by defining, for every $\Lambda=(\Lambda_1, \Lambda_2, \ldots, \Lambda_{n}) \in \mathcal{P}_n(\Omega)$ and $g \in G$,
	$\Lambda g=(\Lambda_1 g, \Lambda_2 g, \ldots, \Lambda_{n}g)$.
	As usual, let
	\[
	G_{\Lambda}=\{g \in G \mid \Lambda g=\Lambda\}=\bigcap_{i=1}^{n} G_{\Lambda_i}
	\]
	be the stabilizer of $\Lambda=(\Lambda_1, \Lambda_2, \ldots, \Lambda_{n}) \in \mathcal{P}_n(\Omega)$.
	Let $\Lambda=(\Lambda_1, \Lambda_2, \ldots, \Lambda_{n}) \in \mathcal{P}_n(\Omega)$ and $\pi$ a set of primes.
	We say that $\Omega=\bigsqcup_{i=1}^{n} \Lambda_i$ is a \emph{$\pi$-semiregular} partition for $G$ with $n$ parts, if $\pi\cap \pi(G)\subseteq \pi(|G:\bigcap_{i=1}^nG_{\Lambda_i}|)$;
	equivalently, we say the orbit $\Lambda G=\{ \Lambda g\mid g\in G \}$ is $\pi$-semiregular.
	When $\pi=\{p\}$, we write $p$-semiregular.
	We call $\Omega=\bigsqcup_{i=1}^{n}\Lambda_i$ an \emph{unbalanced $\pi$-semiregular} partition for $G$ if it is both $\pi$-semiregular and unbalanced.
	Equivalently, we call $\Lambda G=\{\Lambda g\mid g\in G\}$ an unbalanced $\pi$-semiregular orbit of $G$.

	The proof of the next result follows that of \cite[Theorem~2]{dolfi00}.

	\begin{pro}\label{prop: unbalanced pi-semiregular}
Let $G$ be a permutation group on a nonempty finite set $\Omega$, $n$ a positive integer larger than $1$, and $\pi$ a set of primes.
Assume that every primitive constituent $(H,\Delta)$ of $G$ has an unbalanced $\pi$-semiregular orbit on $\mathcal{P}_n(\Delta)$.
Then $G$ has an unbalanced $\pi$-semiregular orbit on $\mathcal{P}_n(\Omega)$.
\end{pro}
\begin{proof}
We proceed by induction on $|\Omega|$.
The case $|\Omega|=1$ is immediate.
Suppose first that $G$ is intransitive, with orbits $\Omega_1,\ldots,\Omega_m$.
The primitive constituents of each $G^{\Omega_j}$ are primitive constituents of $G$.
By induction, choose a $\pi$-semiregular partition $\Lambda^j=(\Lambda_1^j,\ldots,\Lambda_n^j)$ of $\Omega_j$ with $|\Lambda_1^j|>|\Lambda_2^j|$, relabeling its parts if necessary.
Set $\Lambda_i=\bigsqcup_j\Lambda_i^j$ and $\Lambda=(\Lambda_1,\ldots,\Lambda_n)$.
Then $|\Lambda_1|>|\Lambda_2|$.
Let $T_j$ be the inverse image in $G$ of the stabilizer of $\Lambda^j$ in $G^{\Omega_j}$.
Since $G_\Lambda=\bigcap_jT_j$, each $|G:T_j|$ divides $|G:G_\Lambda|$.
Moreover, $G$ embeds in $\bigtimes_jG^{\Omega_j}$, so $\pi(G)=\bigcup_j\pi(G^{\Omega_j})$.
Thus $\pi\cap\pi(G)\subseteq\pi(|G:G_\Lambda|)$, as required.

We may therefore assume that $G$ is transitive and imprimitive, since the primitive case is a hypothesis.
Choose a minimal nontrivial block $\Delta$, with $1<|\Delta|<|\Omega|$, and let $\Sigma=\{\Delta g\mid g\in G\}$, $H=(G_\Delta)^\Delta$ and $K=G^\Sigma$.
By \cite[Proposition~1]{dolfi00}, identify $\Omega$ with $\Delta\times\Sigma$ and $G$ with a subgroup of $H\wr K$.
Here $H$ is a primitive constituent of $G$, and every primitive constituent of $K$ is also a primitive constituent of $G$.
By induction, choose an unbalanced $\pi$-semiregular partition $\Theta=(\Theta_1,\ldots,\Theta_n)$ of $\Sigma$.
Let $\rho:G\longrightarrow K$ be the action on $\Sigma$ and $N=\ker\rho$.
Then $N$ embeds in $\bigtimes_{\sigma\in \Sigma} H_\sigma$ where $H_\sigma\cong H$.
In particular, $\pi(N)\subseteq \pi(H)$.

If $\pi\cap\pi(H)=\varnothing$, take $\Gamma_i=\Delta\times\Theta_i$.
The partition $\Gamma=(\Gamma_1,\dots, \Gamma_n)$ of $\Omega$ is unbalanced, and $G_\Gamma=\rho^{-1}(K_\Theta)$.
Since $\pi\cap\pi(N)=\varnothing$, we have $\pi\cap\pi(G)=\pi\cap\pi(K)\subseteq\pi(|K:K_\Theta|)=\pi(|G:G_\Gamma|)$.
Hence we may assume that $\pi\cap\pi(H)\neq\varnothing$.

Choose an unbalanced $\pi$-semiregular partition
$\Lambda=(\Lambda_1,\ldots,\Lambda_n)$ of $\Delta$, with $|\Lambda_1|<|\Lambda_2|$.
Its $H$-orbit has length greater than $1$, so at least two of its parts are nonempty.
For $2\leq k\leq n$, let $\Xi_k\in \mathcal{P}_n(\Delta)$ have $\Delta$ in its $k$-th part and all other parts empty.
Then $\Lambda H,\Xi_2H,\ldots,\Xi_nH$ are distinct $H$-orbits.
Relabel the parts of $\Theta$ so that $\Theta_1\neq\varnothing$.
For $\sigma\in\Theta_1$ set $\Lambda^\sigma=\Lambda$, and for $\sigma\in\Theta_k$, $k\geq2$, set $\Lambda^\sigma=\Xi_k$.
Define
\[
\Gamma_i=\bigsqcup_{\sigma\in\Sigma}(\Lambda_i^\sigma\times\{\sigma\}),
\qquad \Gamma=(\Gamma_1,\ldots,\Gamma_n).
\]
Then
\[
|\Gamma_2|-|\Gamma_1|
=(|\Lambda_2|-|\Lambda_1|)|\Theta_1|+|\Delta||\Theta_2|>0,
\]
so $\Gamma$ is unbalanced.

Set $C=G_\Gamma$.
For $g\in C$, if $(\Delta\times \{ \sigma \})g=\Delta\times \{ \tau \}$, then the partitions $\Lambda^\sigma$ and $\Lambda^\tau$ of $\Delta$ lie in the same $H$-orbit.
Since the $H$-orbits $\Lambda H,\ \Xi_2H,\ldots,\Xi_nH$ are pairwise distinct, it follows that $\sigma$ and $\tau$ belong to the same part of $\Theta$.
Hence $\rho(C)\leq K_\Theta$.
Consequently, $|K:K_\Theta|$ divides $|G:C|$.
Since $\Theta$ is a $\pi$-semiregular partition of $\Sigma$, we conclude that $\pi\cap\pi(K) \subseteq \pi(|K:K_\Theta|)\subseteq \pi(|G:C|)$.

Now let $p\in(\pi\cap\pi(G))\smallsetminus\pi(K)$, and choose $\sigma_0\in\Theta_1$.
Write $B=\Delta\times\{\sigma_0\}$ and let $L$ be the stabilizer in $G_B$ of the ordered partition $(\Lambda_1\times\{\sigma_0\},\ldots,\Lambda_n\times\{\sigma_0\})$ of $B$.
Then $(G_B)^{B}\cong H$, so $|G_B:L|=|H:H_\Lambda|$.
Since $\pi(N)\subseteq \pi(H)$
and $p\notin\pi(K)=\pi(G/N)$, we have
\[
p\in \pi\cap \pi(N)\subseteq \pi\cap\pi(H) \subseteq \pi(|H:H_\Lambda|),
\]
where the last inclusion holds because $\Lambda$ is a $\pi$-semiregular partition of $\Delta$.
Hence $p\mid|G_B:L|$.
Also $N\leq G_B$, and $|G_B:NL|$ divides $|K|$.
The equality
\[
|G_B:L|=|G_B:NL|\,|N:N\cap L|
\]
therefore gives $p\mid|N:N\cap L|$.
Finally, $C\cap N\leq L$, so $p\mid|N:C\cap N|$, which divides $|G:C|$.
Thus $\pi\cap\pi(G)\subseteq\pi(|G:C|)$, proving that $\Gamma$ is $\pi$-semiregular.
\end{proof}

\begin{lem}\label{lem: prim. p-semiregular orbit}
Let $p$ be a prime, and $(H,\Delta)$ be a primitive permutation group.
Then the following hold.
\begin{enumerate}[itemsep=0pt,topsep=0pt,label=\emph{(\arabic*)}]%
	\item $\Delta$ has a $p$-semiregular partition for $H$ with $3$ parts.
	\item $\Delta$ has an unbalanced $p$-semiregular partition for $H$ with $3$ parts, except when $p=2$, $|\Delta|=3$ and $H=\mathsf{Sym}(\Delta)$.
	In particular, such an unbalanced partition exists whenever $p>2$.
\end{enumerate}
\end{lem}
\begin{proof}
Write $d=|\Delta|$.
If $p\nmid|H|$, the partition $(\Delta,\varnothing,\varnothing)$ is unbalanced and $p$-semiregular.
Assume henceforth that $p\mid|H|$.
If $d\geq5$ and $\mathsf{Alt}(\Delta)\leq H$, then $p\leq d$.
Choose a partition $\Lambda$ with part sizes $(1,p-1,d-p)$.
It is unbalanced, and, for both $H=\mathsf{Alt}(\Delta)$ and $H=\mathsf{Sym}(\Delta)$,
\[
|H:H_\Lambda|=\frac{d!}{(p-1)!(d-p)!}
\]
is divisible by $p$.
Indeed, at least one part has size at least $2$, so intersecting its stabilizer in $\mathsf{Sym}(\Delta)$
with $\mathsf{Alt}(\Delta)$ halves both the group order and the stabilizer order.

We may now assume that $\mathsf{Alt}(\Delta)\nsubseteq H$ whenever $d\geq5$.
If $H$ has a regular orbit on the power set of $\Delta$, a representative $X$ gives the unbalanced partition $(X,\Delta\smallsetminus X,\varnothing)$ with trivial stabilizer.
Thus \cite[Theorem~1]{dolfi00} reduces us to its listed groups.
For $H=\mathsf{Sym}(\Delta)$ with $d=3$, a partition with sizes $(1,1,1)$ has orbit length $6$, and one with sizes $(2,1,0)$ has orbit length $3$.
Every unbalanced partition in this action has orbit length $1$ or $3$.
This proves both assertions in this case, including the stated exception for $p=2$.

For every other listed group, \cite[Lemma~1(b)]{dolfi00} supplies a $\pi(H)$-semiregular orbit on ordered partitions into three parts.
If $3\nmid d$, then every such partition is unbalanced.
It remains to consider the fourteen listed groups in \cite[Theorem~1]{dolfi00} whose degrees are divisible by $3$.
We compute with \textsf{GAP}~4.15.1 and \textsf{PrimGrp}~4.0.1.
Table~\ref{tab:semiregular-checks} records the Sims numbers $k_3$ used in \cite[Theorem~1]{dolfi00}
and the corresponding \textsf{GAP}~4 numbers $k_4$, verified using \texttt{SimsNo}.
The displayed indices are computed in the actions returned by \texttt{PrimitiveGroup}$(d,k_4)$ \cite{GAP} for
\[
\Lambda=(\{1,2\},\{3,4,5\},\{6,\ldots,d\}).
\]
In every case $\pi(|H:H_\Lambda|)=\pi(H)$, and the sizes $(2,3,d-5)$ are not all equal.
Thus this partition is unbalanced and $p$-semiregular for every $p\in\pi(H)$.

\begin{table}[H]
	\caption{Corresponding primitive-group numbers and indices in \textsf{GAP}~4.15.1.}
	\label{tab:semiregular-checks}
	\centering
	\resizebox{0.96\textwidth}{!}{%
	\begin{tabular}{ccccc}
		\Xhline{2pt}
		$d$ & Sims numbers $k_3$ & \textsf{GAP}~4 numbers $k_4$ & indices $|H:H_\Lambda|$ & $|H|$\\
		\toprule
		$6$ & $1,2$ & $1,2$ & $30,60$  & $60,120$\\
		$9$ & $2,5,6,7,8,9$ & $2,5,6,7,8,9$ & $36,144,216,216,252,756$ & $72,144,216,432,504,1512$\\
		$12$ & $2,3,4$ & $4,1,2$ & $660,660,7920$ & $1320,7920,95040$\\
		$15$ & $4$ & $4$ & $1260$ & $20160$\\
		$21$ & $7$ & $7$ & $10080$ & $120960
		$\\
		$24$ & $3$ & $1$ & $425040$ & $244823040$\\
		\Xhline{2pt}
	\end{tabular}%
	}
\end{table}
\end{proof}

\begin{thm}\label{thm: p-semiregular orbit}
Let $p$ be a prime, and let $G$ be a permutation group on a nonempty finite set $\Omega$.
Then $\Omega$ has a $p$-semiregular partition for $G$ with $3$ parts.
If in addition $p>2$, then $\Omega$ has an unbalanced $p$-semiregular partition for $G$ with $3$ parts.
\end{thm}
\begin{proof}
By Lemma~\ref{lem: prim.
	p-semiregular orbit}(1), every primitive constituent has a $p$-semiregular partition into three parts.
An application of \cite[Corollary~1]{dolfi00} with $n=2$ in Dolfi's notation yields such a partition for $G$.
If $p>2$, Lemma~\ref{lem: prim.
	p-semiregular orbit}(2) and Proposition~\ref{prop: unbalanced pi-semiregular} give an unbalanced one.
	\end{proof}

	\section{Main results}\label{sec:Thm}

In this section, we prove Theorem~\ref{thmA} and derive its corollaries.
We begin with a lemma on quasi-simple groups.

\begin{lem}\label{quasi-simple}
Let $G$ be a quasi-simple group with center $Z$, and let $p$ be a prime dividing $|Z|$.
If $S=G/Z$ has abelian Sylow $p$-subgroups, then there exist $\alpha,\beta\in\mathrm{Irr}(G|Z)\cap\mathrm{Irr}_p(B_0(G))$ with $\alpha(1)\neq\beta(1)$.
\end{lem}
\begin{proof}
We proceed by induction on $|G|$.
	If $|Z|>p$, choose $K<Z$ of index $p$.
	Then $G/K$ is quasi-simple with center $Z/K$ and simple quotient $S$.
	Since $K\neq1$, the induction hypothesis applies to $G/K$.
	By Lemma~\ref{basicfactsofprincipalblock}(1), the resulting characters inflate to characters in $\mathrm{Irr}(G|Z)\cap\mathrm{Irr}_p(B_0(G))$ of distinct degrees.
	Thus we may assume that $|Z|=p$.
	
	Suppose first that $p=2$.
Walter's classification \cite[Theorem~I]{walter69}, together with the Schur multipliers of the groups in that classification \cite{atlas,MT11}, implies that $G\cong\SL_2(q)$, where $q\geq5$ and $q\equiv\pm3\pmod8$.
Choose $\eps\in\{\pm1\}$ such that $q\equiv\eps\pmod4$, and let $T_1,T_2$ be cyclic maximal tori of $G$ of orders $q-\eps$ and $q+\eps$, respectively.
Then $(q-\eps)_2=4$ and $(q+\eps)_2=2$.
Choose linear characters $\lambda\in\mathrm{Irr}(T_1)$ of order $4$ and $\mu\in\mathrm{Irr}(T_2)$ of order $2$.
In the parametrization of \cite[Table~5.4]{Bonnafe}, $\lambda$ labels an irreducible character $\alpha\in \mathrm{Irr}(G)$ of degree $q+\eps$, whereas $\mu$ labels two irreducible characters of $G$ {of} degree $(q-\eps)/2$; choose one of the latter as $\beta$.
Since $\lambda(-I)=\mu(-I)=-1$, both characters are nontrivial on $Z$.
Moreover, their labels have $2$-power order, so $\alpha,\beta\in\mathrm{Irr}(B_0(G))$ by \cite[Theorem~7.1.1(e)]{Bonnafe}.
Their degrees are distinct and even, as required.

Assume now that $p$ is odd. If $S$ is alternating or sporadic, its Schur multiplier \cite{atlas} and the classification in \cite[Theorem]{SZ16} give $p=3$ and $G\in\{3.\mathsf{A}_6,3.\mathsf{A}_7,3.M_{22},3.O'N\}$.
Checking their ordinary character tables and their $3$-blocks in $\mathsf{GAP}$ \cite{GAP}, one finds faithful irreducible characters in the principal $3$-block with the following pairs of degrees, all divisible by $3$:
\[
\begin{array}{c|rrrr}
	G&3.\mathsf{A}_6&3.\mathsf{A}_7&3.M_{22}&3.O'N\\ \hline
	(\alpha(1),\beta(1))&(3,6)&(15,21)&(105,231)&(342,495).
\end{array}
\]

It remains to consider groups of Lie type.
For generic Schur multipliers, an odd central prime occurs only for $S=\PSL_n^{\eps}(q)$ with $\eps\in\{\pm1\}$ and $p\mid(n,q-\eps)$, or for $S$ of type $E_6$, where $p=3$ \cite[Table~24.2]{MT11}.
	By \cite[Theorem]{SZ16}, the abelian Sylow condition excludes type $E_6$ and restricts type $A$ to $p=n=3$ with $3\parallel q-\eps$; among the groups with an odd divisor of the exceptional multiplier in \cite[Table~24.3]{MT11}, it leaves only $\PSL_2(9)\cong\mathsf{A}_6$, already treated, and $\PSL_3(4)$.
	Since $|Z|=p$, the remaining covers are $G\cong\SL_3^{\eps}(q)$, where $\eps\in\{\pm1\}$ and $3\parallel q-\eps$.
Let $H=\PGL_3^{\eps}(q)$ be the dual group of $G$, and choose $\zeta\in\mathbb{F}_{q^2}^{\times}$ of order $3$ with $\zeta^{q-\eps}=1$.
Let $s\in H$ be the image of $\mathrm{diag}(\zeta,\zeta,1)\in\GL_3^{\eps}(q)$.
Its algebraic centralizer is connected, and $C:=\mathrm{C}_H(s)\cong\GL_2^{\eps}(q)$.
Jordan decomposition therefore gives characters $\alpha,\beta\in\mathcal{E}(G,s)$ corresponding to $1_C$ and $\mathrm{St}_C$, with degrees $d$ and $qd$, respectively, where $d=q^2+\eps q+1$.
These degrees are distinct and divisible by $3$.

Write $G=\mathbf{G}^F$ with $\mathbf{G}$ simply connected of type $A_2$, and set $e=\operatorname{ord}_3(q)$.
	Since $3\mid q-\eps$, we have $\mathbf{G}=\mathbf{G}_a$ as in \cite[Definition~22.4]{CE04}.
	By \cite[Lemma~22.17(i) and Theorem~22.9]{CE04}, the $e$-cuspidal unipotent pairs form a single $G$-conjugacy class, represented by $(\mathbf{T},1)$ for a diagonal torus $\mathbf{T}$, and hence $G$ has a unique unipotent $3$-block.
Hence $\mathcal{E}(G,s)\subseteq\mathcal{E}_3(G,1)=\mathrm{Irr}(B_0(G))$.
Finally, the determinant $\zeta^2$ is not a cube in the cyclic group of order $q-\eps$, since $3\parallel q-\eps$.
Thus $s\notin S$ and $H=S\langle s\rangle$. Since $H'=S$ and $|Z|=|H/H'|=3$, we have $[H:\langle s,H'\rangle]=1$.
	Thus \cite[Proposition~4.5(ii)]{NT13} gives $\ker(\chi)\cap Z=1$ for every $\chi\in\mathcal{E}(G,s)$.
In particular, $\alpha,\beta\in\mathrm{Irr}(G|Z)\cap\mathrm{Irr}_3(B_0(G))$, completing the proof.
\end{proof}

\begin{pro}\label{t>1 => two character in Irr_p(B0)}
Let $G$ be a finite group with a non-abelian minimal normal subgroup $N$, and let $p$ be a prime dividing both $|N|$ and $|G/N\mathrm{C}_G(N)|$.
If $N$ is not simple, then there exist two distinct characters in $\mathrm{Irr}_p(B_0(G))\cap\mathrm{Irr}(G|N)$.
\end{pro}
\begin{proof}
Suppose that $G$ is a counterexample of minimal order.
Write $N=S_1\times\cdots\times S_t$, where $S:=S_1$ is non-abelian simple, $S_i=S^{x_i}$ for $x_i\in G$, $x_1=1$, and $t>1$.
Set $B=\bigcap_{i=1}^t\mathrm{N}_G(S_i)$, $H=\mathrm{N}_G(S)$, and $K=\mathrm{C}_G(S)$.
Since $N\cap\mathrm{C}_G(N)=1$, the quotient $G/\mathrm{C}_G(N)$ satisfies the hypotheses, and its required characters inflate to characters in $\mathrm{Irr}_p(B_0(G))\cap\mathrm{Irr}(G|N)$ by Lemma~\ref{basicfactsofprincipalblock}(1).
Minimality of $G$ therefore gives $\mathrm{C}_G(N)=1$.
In particular, $N$ is the unique minimal normal subgroup of $G$.

We may assume that $S$ has abelian Sylow $p$-subgroups.
Otherwise, \cite[Theorem~A]{malle21} gives $\alpha\in\mathrm{Irr}_p(B_0(S))$.
Set
\begin{equation}\label{eq:theta}
\theta_1=\alpha\times(1_S)^{x_2}\times\cdots\times(1_S)^{x_t},\qquad
\theta_2=\alpha\times\alpha^{x_2}\times\cdots\times\alpha^{x_t}.
\end{equation}
These characters lie in $B_0(N)$ and have distinct degrees.
By Lemma~\ref{basicfactsofprincipalblock}(3) and Clifford's theorem, characters $\chi_i\in\mathrm{Irr}(B_0(G))$ lying over $\theta_i$ have degrees divisible by $p$ and are distinct, a contradiction.

Suppose that $p\mid|G:H|$.
By Lemma~\ref{specialdegrees}(1), there exist $\alpha,\beta\in\mathrm{Irr}(B_0(H/K))\smallsetminus\mathrm{Irr}(H/SK)$ with distinct degrees.
Inflating to $H$ and applying Lemma~\ref{lem: induction in B0}, we obtain $\alpha^G,\beta^G\in\mathrm{Irr}_p(B_0(G))\cap\mathrm{Irr}(G|N)$ of distinct degrees, again a contradiction.
Thus $p\nmid|G:H|$.

We next show that $p\nmid|B:N|$. Suppose otherwise. Since
\[
N=\bigcap_{i=1}^t S_i\mathrm{C}_G(S_i)
=\bigcap_{i=1}^t S_i\mathrm{C}_B(S_i),
\]
the quotient $B/N$ embeds in $\bigtimes_{i=1}^t B/S_i\mathrm{C}_B(S_i)$. These quotients are isomorphic, since $B\unlhd G$ and the $S_i$ are $G$-conjugate. Hence $p\mid|B:S(K\cap B)|$. Applying Lemma~\ref{specialdegrees}(2) to the almost simple group $B/(K\cap B)$, we obtain $\alpha\in\mathrm{Irr}(B_0(S))$ such that $p\mid|B:B_\alpha|$. Define $\theta_1,\theta_2\in \mathrm{Irr}(B_0(N))$ as in \eqref{eq:theta}. Then $B_{\theta_i}\leq B_\alpha$, and
\[
p\mid|B:B_\alpha|\mid|B:B_{\theta_i}|\mid|G:G_{\theta_i}|.
\]
By Lemma~\ref{basicfactsofprincipalblock}(3) and Clifford's theorem, there exist $\chi_i\in\mathrm{Irr}_p(B_0(G))\cap\mathrm{Irr}(G|N)$ lying over $\theta_i$. Since $\alpha\neq1_S$, the degrees of $\theta_1$ and $\theta_2$ are distinct, so $\chi_1\neq\chi_2$, a contradiction.

It follows that $p\mid|G:B|$. Let $\Omega=\{1,\ldots,t\}$. For $g\in G$ and $i\in\Omega$, write $x_i g=h_i(g)x_{i\pi(g)}$ with $h_i(g)\in H$. Then $\pi:G\longrightarrow\mathrm{Sym}(\Omega)$ is a homomorphism with kernel $B$. Applying Theorem~\ref{thm: p-semiregular orbit} to $G/B$, we obtain a partition $\Omega=\Delta_1\sqcup\Delta_2\sqcup\Delta_3$ such that
\[
p\mid|G:G_{\Delta_1}\cap G_{\Delta_2}\cap G_{\Delta_3}|.
\]
If $p>2$, we may also choose the partition so that the three part sizes are not all equal.

Suppose first that one part is empty. Relabeling the parts, we may assume that $\Delta_1\neq\varnothing$ and $\Delta_3=\varnothing$. Choose $\alpha,\beta\in\mathrm{Irr}(B_0(S))\smallsetminus\{1_S\}$ of distinct degrees by Lemma~\ref{specialdegrees}(1), and set
\[
\theta_1=\bigtimes_{i\in\Delta_1}\alpha^{x_i}\times\bigtimes_{j\in\Delta_2}1_S^{x_j},\qquad \theta_2=\bigtimes_{i\in\Delta_1}\beta^{x_i}\times\bigtimes_{j\in\Delta_2}1_S^{x_j}.
\]
Then $G_{\theta_i}\leq G_{\Delta_1}\cap G_{\Delta_2}\cap G_{\Delta_3}$, so $p\mid|G:G_{\theta_i}|$. Lemma~\ref{basicfactsofprincipalblock}(3) and Clifford's theorem give characters $\chi_i\in\mathrm{Irr}_p(B_0(G))\cap\mathrm{Irr}(G|N)$ lying over $\theta_i$. The degrees of $\theta_1$ and $\theta_2$ are distinct, so $\chi_1\neq\chi_2$, a contradiction.

We may therefore assume that all three parts are nonempty. If $p>2$, relabel them so that $|\Delta_1|\neq|\Delta_2|$. Choose $\alpha,\beta\in\mathrm{Irr}(B_0(S))\smallsetminus\{1_S\}$ of distinct degrees by Lemma~\ref{specialdegrees}(1), and set
\[
\theta_1=\bigtimes_{i\in\Delta_1}\alpha^{x_i}\times\bigtimes_{j\in\Delta_2}\beta^{x_j}\times\bigtimes_{k\in\Delta_3}1_S^{x_k},\qquad \theta_2=\bigtimes_{i\in\Delta_1}\beta^{x_i}\times\bigtimes_{j\in\Delta_2}\alpha^{x_j}\times\bigtimes_{k\in\Delta_3}1_S^{x_k}.
\]
Again $G_{\theta_i}\leq G_{\Delta_1}\cap G_{\Delta_2}\cap G_{\Delta_3}$, so $p\mid|G:G_{\theta_i}|$. Moreover, $\theta_1(1)\neq\theta_2(1)$ because $|\Delta_1|\neq|\Delta_2|$ and $\alpha(1)\neq\beta(1)$. Lemma~\ref{basicfactsofprincipalblock}(3) and Clifford's theorem therefore yield two distinct characters in $\mathrm{Irr}_p(B_0(G))\cap\mathrm{Irr}(G|N)$, a contradiction.

It remains to consider $p=2$. Suppose first that $2\mid|H:SK|$. Lemma~\ref{specialdegrees}(2) gives $\varphi\in\mathrm{Irr}_2(B_0(H/K))$ with $S\nleq\ker(\varphi)$. By Lemma~\ref{lem: induction in B0}, its inflation to $H$ induces to a character $\chi:=\varphi^G\in\mathrm{Irr}_2(B_0(G))\cap\mathrm{Irr}(G|N)$. Choose an irreducible constituent $\alpha$ of $\varphi_S$. Then $\alpha\in\mathrm{Irr}(B_0(S))\smallsetminus \{ 1_S \}$, and Lemma~\ref{specialdegrees}(1) gives $\beta\in\mathrm{Irr}(B_0(S))\smallsetminus\{1_S\}$ with $\beta(1)\neq\alpha(1)$. Set
\[
\theta=\bigtimes_{i\in\Delta_1}\alpha^{x_i}\times\bigtimes_{j\in\Delta_2}1_S^{x_j}\times\bigtimes_{k\in\Delta_3}\beta^{x_k}.
\]
Then $G_\theta\leq G_{\Delta_1}\cap G_{\Delta_2}\cap G_{\Delta_3}$, so $2\mid|G:G_\theta|$. Choose $\omega\in\mathrm{Irr}(B_0(G))$ lying over $\theta$. Clifford's theorem gives $\omega\in\mathrm{Irr}_2(B_0(G))\cap\mathrm{Irr}(G|N)$. Every irreducible constituent of $\chi_N$ is nonprincipal on exactly one simple factor, whereas $\theta$ is nonprincipal on at least two. Thus $\omega\neq\chi$, a contradiction.

Finally, suppose that $|H:SK|$ is odd. By Lemma~\ref{specialdegrees}(3), choose $1_S,\alpha,\beta,\gamma\in\mathrm{Irr}(B_0(S))$ in four distinct $H$-orbits. Set
\[
\theta_1=\bigtimes_{i\in\Delta_1}\alpha^{x_i}\times\bigtimes_{j\in\Delta_2}1_S^{x_j}\times\bigtimes_{k\in\Delta_3}\gamma^{x_k},\qquad \theta_2=\bigtimes_{i\in\Delta_1}\beta^{x_i}\times\bigtimes_{j\in\Delta_2}1_S^{x_j}\times\bigtimes_{k\in\Delta_3}\gamma^{x_k}.
\]
The distinctness of these $H$-orbits gives $G_{\theta_i}\leq G_{\Delta_1}\cap G_{\Delta_2}\cap G_{\Delta_3}$ and ensures that $\theta_1$ and $\theta_2$ are not $G$-conjugate. Thus $2\mid|G:G_{\theta_i}|$, and Lemma~\ref{basicfactsofprincipalblock}(3) and Clifford's theorem give two distinct characters in $\mathrm{Irr}_2(B_0(G))\cap\mathrm{Irr}(G|N)$, the final contradiction.
\end{proof}

We also need the following result on principal-block characters that factor through a quotient.

\begin{pro}\label{G=G/N}
Let $G$ be a finite group, let $N\unlhd G$, and let $p$ be a prime dividing $|N|$.
If $\mathrm{Irr}_p(B_0(G))=\mathrm{Irr}_p(B_0(G/N))$, then $\mathrm{Irr}_p(B_0(G))=\varnothing$.
\end{pro}
\begin{proof}
We proceed by induction on $|G|+|N|$. By Lemma~\ref{basicfactsofprincipalblock}(2), we may factor out $\mathrm{O}_{p'}(N)$ and assume that $\mathrm{O}_{p'}(N)=1$. Let $M\leq N$ be a minimal normal subgroup of $G$. Then $p\mid|M|$, and Lemma~\ref{basicfactsofprincipalblock}(1) gives
\[
\mathrm{Irr}_p(B_0(G/N))\subseteq\mathrm{Irr}_p(B_0(G/M))\subseteq\mathrm{Irr}_p(B_0(G)).
\]
All three sets are therefore equal. Induction applied to $(G,M)$ allows us to assume that $N=M$.

Set $K=\mathrm{O}^{p'}(G)$.
Since $G/K$ is a $p'$-group and $N$ is minimal normal of order divisible by $p$, we have $N\leq K$.
If $\varphi\in\mathrm{Irr}_p(B_0(K))$, Lemma~\ref{basicfactsofprincipalblock}(3) gives $\chi\in\mathrm{Irr}_p(B_0(G))$ lying over $\varphi$.
By hypothesis, $N\leq\ker(\chi)$, so $N\leq\ker(\varphi)$.
Consequently, $\mathrm{Irr}_p(B_0(K))=\mathrm{Irr}_p(B_0(K/N))$.
If $K<G$, induction and \cite[Theorem~A]{malle21} show that the Sylow $p$-subgroups of $K$, and hence of $G$, are abelian, proving the assertion.
Thus we may assume that $G=\mathrm{O}^{p'}(G)$.

Every character in $\mathrm{Irr}(B_0(N))$ has $p'$-degree.
In fact, otherwise, Lemma~\ref{basicfactsofprincipalblock}(3) and Clifford's theorem would give a character in $\mathrm{Irr}_p(B_0(G))$ not containing $N$ in its kernel.
Hence $N$ has abelian Sylow $p$-subgroups by \cite[Theorem~A]{malle21}.
Since $N$ is minimal normal, it is either an elementary abelian $p$-group or a direct product of isomorphic non-abelian simple groups.

Suppose first that $N$ is elementary abelian.
Choose $1_N\neq\lambda\in\mathrm{Irr}(N)$ and $\chi\in\mathrm{Irr}(B_0(G))$ lying over $\lambda$.
Then $p\nmid\chi(1)$ by hypothesis.
Let $I=G_\lambda$, and let $\psi\in\mathrm{Irr}(I|\lambda)$ be the Clifford correspondent of $\chi$.
Thus $p\nmid|G:I|\psi(1)$.
Let $P$ be a Sylow $p$-subgroup of $G$ contained in $I$.
Then  $\chi_P$, the restriction of $\chi$ to $P$, has a linear constituent $\mu$ such that $\mu_N=\lambda$.
Observe that $o(\lambda)\lambda(1)=p$, and so $\lambda$ extends to $Q$ for every Sylow subgroup $Q/N$ of $I/N$.
Then by \cite[Corollary~11.31]{isaacsbook}, $\lambda$ extends to $I$.
By Lemma~\ref{extendcharinprincipalblock}(2), $\lambda$ has an extension $\alpha\in\mathrm{Irr}(B_0(I))$.
For every $\beta\in\mathrm{Irr}(B_0(I/N))$, Lemma~\ref{lem: galagher for B0} gives $\alpha\beta\in\mathrm{Irr}(B_0(I))$.
Clifford's theorem and \cite[Corollary~6.2 and Theorem~6.7]{navarrobook} give $(\alpha\beta)^G\in\mathrm{Irr}(B_0(G))$.
This character lies over $\lambda$, so its degree is coprime to $p$.
Hence $p\nmid\beta(1)$.
By \cite[Theorem~A]{malle21}, $I/N$ has abelian Sylow $p$-subgroups.
Since $p\nmid|G:I|$, the same holds for $G/N$.
\cite[Theorem~A]{malle21} now gives $\mathrm{Irr}_p(B_0(G))=\varnothing$.

Suppose now that $N$ is non-abelian.
Set $C=\mathrm{C}_G(N)$, $\overline G=G/C$, and $\overline N=NC/C\cong N$.
Then $\mathrm{C}_{\overline G}(\overline N)=1$, so $\overline N$ is the unique minimal normal subgroup of $\overline G$.
Every character in $\mathrm{Irr}_p(B_0(\overline G))$ contains $\overline N$ in its kernel, since it inflates to a character in $\mathrm{Irr}_p(B_0(G))$.
If $p\mid|\overline G:\overline N|$, Proposition~\ref{t>1 => two character in Irr_p(B0)} contradicts this when $\overline N$ is not simple, while Lemma~\ref{specialdegrees}(2) does so when $\overline N$ is simple.
Thus $p\nmid|G:NC|$.
As $G=\mathrm{O}^{p'}(G)$, we obtain $G=NC=N\times C$.
Choose $1_N\neq\theta\in\mathrm{Irr}(B_0(N))$.
If $\gamma\in\mathrm{Irr}_p(B_0(C))$, then $\theta\times\gamma\in\mathrm{Irr}_p(B_0(G))$ does not contain $N$ in its kernel, a contradiction.
Hence $\mathrm{Irr}_p(B_0(C))=\varnothing$.
Since the Sylow $p$-subgroups of $N$ are abelian, those of $G=N\times C$ are also abelian, and the conclusion follows from \cite[Theorem~A]{malle21}.
\end{proof}

Now, we are ready to prove Theorem~\ref{thmA}, which we restate below.

\begin{thm}\label{thm3}
Let $p$ be a prime, let $G$ be a finite group with $\mathrm{O}_{p'}(G)=1$, and let $P\in\mathrm{Syl}_p(G)$.
Then $|\mathrm{Irr}_p(B_0(G))|=1$ if and only if one of the following holds:
\begin{enumerate}[itemsep=0pt,topsep=0pt,label=\emph{(\arabic*)}]
\item $p=2$ and $G$ is an extraspecial $2$-group.
\item $p=2$ and $G\cong\mathsf{S}_4$.
\item $p=3$ and $G\cong\mathrm{ASL}_2(3)$.
\item $G=P\rtimes H$, where $P$ is semi-extraspecial, $|H|=|P'|-1$, and $P'H$ is a doubly transitive Frobenius group.
\item $G$ has an elementary abelian normal $p$-subgroup $V$ of order $q^2$ such that $G/V\cong\mathrm{SL}_2(q)$ and $V$ is its natural $2$-dimensional module over $\mathbb F_q$, where $q=p^a\geq4$.
\item $p=2$, and one of the following holds: $\mathrm{PSL}_2(q)\leq G\leq\mathrm{O}^{2}(\mathrm{P\Sigma L}_2(q))$ with $(q-\eps)_2=8$ for some $\eps\in\{\pm1\}$; $\PGL_2(q)\leq G\leq\mathrm{Aut}(\mathrm{PSL}_2(q))$ with $q\geq5$ and $q\equiv\pm3\pmod8$; or $G\cong\mathsf{A}_7$ or $\mathrm{PSL}_3(4)$.
\item $p=3$, $G$ is almost simple with socle $\mathrm{PSL}_3^{\eps}(q)$, and $G=H\mathrm{C}_G(P)$, where $H=\mathrm{PGL}_3^{\eps}(q)\leq G$, $\eps\in\{\pm1\}$, and $3\parallel q-\eps$.
\item $p$ is odd, $G$ is almost simple, $P$ is non-abelian metacyclic of order $p^3$, and $\mathrm{N}_G(P)/P\mathrm{C}_G(P)$ is cyclic of order $p-1$.
\end{enumerate}
\end{thm}

\begin{proof}
First suppose that $G$ satisfies one of (1)--(5).
In each case, $\mathrm{C}_G(\mathrm{O}_p(G))\leq\mathrm{O}_p(G)$, so $G$ has a unique $p$-block.
The conclusion follows from \cite[Main Theorem]{goldstein14}.
Cases (6) and (7) follow from Theorems~\ref{extofabelSyl} and~\ref{simple groups}.
In (8), $P$ is metacyclic and minimal non-abelian, and $B_0(G)$ has inertial index $e=|\mathrm{N}_G(P):P\mathrm{C}_G(P)|=p-1$.
Writing $k_i(B_0(G))$ for the number of characters of height $i$, \cite[Theorem~8.13]{Sambale} gives $k_1(B_0(G))=(p-1)/e=1$ and $k_i(B_0(G))=0$ for $i\geq2$.
Since $B_0(G)$ has defect group $P$, positive height is equivalent to having degree divisible by $p$, proving the conclusion.

Conversely, assume that $|\mathrm{Irr}_p(B_0(G))|=1$.
We prove the assertion in three steps.

\medskip

\noindent\textbf{Step 1.}
$G$ has a unique minimal normal subgroup $N$, and $G/N$ has abelian Sylow $p$-subgroups.

Let $N$ be a minimal normal subgroup of $G$.
Since $\mathrm{O}_{p'}(G)=1$, we have $p\mid|N|$.
The inclusion $\mathrm{Irr}_p(B_0(G/N))\subseteq\mathrm{Irr}_p(B_0(G))$ and Proposition~\ref{G=G/N} imply that $\mathrm{Irr}_p(B_0(G/N))=\varnothing$.
Thus $G/N$ has abelian Sylow $p$-subgroups by \cite[Theorem~A]{malle21}.
If $M\neq N$ is another minimal normal subgroup, the same holds for $G/M$.
Since $G$ embeds in $G/N\times G/M$, its Sylow $p$-subgroups would then be abelian, contrary to \cite[Theorem~A]{malle21}.
Hence $N$ is unique.

\medskip \noindent\textbf{Step 2.}
If $\mathrm{O}_p(G)>1$, then $G$ satisfies one of (1)--(5).

In this case, $N\leq\mathrm{O}_p(G)$, so $N$ is elementary abelian.
Set $E=\mathrm{E}(G)$.
Assume that $E=1$.
Since $\mathrm{O}_{p'}(G)=1$, we now have $\mathrm{F}^*(G)=\mathrm{O}_p(G)$.
The generalized Fitting subgroup contains its centralizer, so $\mathrm{C}_G(\mathrm{O}_p(G))\leq\mathrm{O}_p(G)$.
Thus $G$ has a unique $p$-block, and $\mathrm{Irr}_p(G)$ consists of one character.
Applying \cite[Main Theorem]{goldstein14}, we conclude that $G$ satisfies one of (1)--(5).

So, it remains to show that $E=1$.
Suppose otherwise.
Uniqueness of $N$ gives $N\leq E$, and $[\mathrm{O}_p(G),E]=1$ gives $N\leq\mathrm{Z}(E)$.
Also, $\mathrm{Z}(E)$ is a $p$-group, since $\mathrm{O}_{p'}(G)=1$.

For every component $X$ of $G$, the quotient $X/(X\cap N)$ has abelian Sylow $p$-subgroups, since it embeds in $G/N$.
Its center is $\mathrm{Z}(X)/(X\cap N)$, a $p$-group.
If this center is nontrivial, Lemma~\ref{quasi-simple} gives a character of $p$-divisible degree in its principal block, contradicting \cite[Theorem~A]{malle21}.
Thus $\mathrm{Z}(X)\leq N$ for every component $X$, and consequently $\mathrm{Z}(E)=N$.

Since $\mathrm{Z}(E)=N>1$, we choose a component $X$ of $G$ with $\mathrm{Z}(X)\neq 1$.
Also, $X/\mathrm{Z}(X)$ has abelian Sylow $p$-subgroups.
Let $K$ be a maximal subgroup of $\mathrm{Z}(X)$.
An application of Lemma~\ref{quasi-simple} to
the quasi-simple group $X/K$ with center $\mathrm{Z}(X)/K$
gives
\[
\alpha,\beta\in\mathrm{Irr}_p(B_0(X/K))\cap\mathrm{Irr}(X/K|\mathrm{Z}(X/K)) \subseteq \mathrm{Irr}_p(B_0(X))\cap\mathrm{Irr}(X|\mathrm{Z}(X))
\]
of distinct degrees, where the last inclusion holds by Lemma \ref{basicfactsofprincipalblock}(1).
Since $\mathrm{Z}(X)/K$ is cyclic of order $p$, all nonprincipal characters in $\mathrm{Irr}(\mathrm{Z}(X)/K)$ are Galois conjugate.
Note that Galois conjugation preserves characters in the principal block.
Thus, after replacing $\beta$ by a suitable Galois conjugate if necessary, we may assume that both $\alpha$ and $\beta$ lie over the same nonprincipal character $\lambda\in\mathrm{Irr}(\mathrm{Z}(X))$.
Let $\mu\in\mathrm{Irr}(N)$ be an extension of $\lambda$.

Set $K=XN$, and let $L$ be generated by $N$ and the other components of $E$.
Then $K=X*N$ with $X\cap N=\mathrm{Z}(X)$, and $E=K*L$ with $K\cap L=N$.
By Lemma~\ref{basicfactsofprincipalblock}(6), $\widehat\alpha=\alpha*\mu$ and $\widehat\beta=\beta*\mu$ lie in $\mathrm{Irr}_p(B_0(K))$ and have distinct degrees.
Choose $\gamma\in\mathrm{Irr}(B_0(L)|\mu)$ by Lemma~\ref{basicfactsofprincipalblock}(3).
Another application of Lemma~\ref{basicfactsofprincipalblock}(6) gives $\widehat\alpha*\gamma,\widehat\beta*\gamma\in\mathrm{Irr}_p(B_0(E))$ of distinct degrees.
Lemma~\ref{basicfactsofprincipalblock}(3) and Clifford's theorem then give two distinct characters in $\mathrm{Irr}_p(B_0(G))$, a contradiction.
Hence $E=1$.

\medskip \noindent\textbf{Step 3.}
If $\mathrm{O}_p(G)=1$, then $G$ satisfies one of (6)--(8).

By Step 1 and $\mathrm{O}_{p'}(G)=\mathrm{O}_p(G)=1$, the unique minimal normal subgroup $N$ is non-abelian.
Write $N=S_1\times\cdots\times S_t$ and set $S=S_1$, where the $S_i=S^{x_i}$ are $G$-conjugate non-abelian simple groups and $x_1=1$.
Since $N$ is centerless and is the unique minimal normal subgroup, $\mathrm{C}_G(N)=1$.
Also, $P$ is non-abelian by \cite[Theorem~A]{malle21}, whereas $PN/N$ is abelian by Step 1.

We show that $t=1$. If $p\mid|G:N|$ and $t>1$, Proposition~\ref{t>1 => two character in Irr_p(B0)} gives a contradiction. If $p\nmid|G:N|$, then $P\leq N$, so the Sylow $p$-subgroups of $S$ are non-abelian. Choose $\alpha\in\mathrm{Irr}_p(B_0(S))$ by \cite[Theorem~A]{malle21}, and set
\[
\theta_1=\alpha\times\alpha^{x_2}\times\cdots\times\alpha^{x_t},\qquad
\theta_2=\alpha\times1_{S_2}\times\cdots\times1_{S_t}.
\]
If $t>1$, these characters lie in $\mathrm{Irr}_p(B_0(N))$ and have distinct degrees. Lemma~\ref{basicfactsofprincipalblock}(3) and Clifford's theorem again give two distinct characters in $\mathrm{Irr}_p(B_0(G))$, a contradiction. Thus $N$ is simple and $G$ is almost simple with socle $N$. Theorems~\ref{extofabelSyl} and~\ref{simple groups} now give (6)--(8).
\end{proof}

We next describe $P$ and its outer automizer $\mathrm{N}_{G}(P)/P\mathrm{C}_{G}(P)$ in each case of Theorem~\ref{thm3}.
This description will yield Corollaries~\ref{cor:normalizer-quotient} and~\ref{corB}.

Let $q$ be a power of $p$. We write $\mathrm{UT}_3(q)$ for the group of $3 \times 3$ upper unitriangular matrices over $\mathbb{F}_q$.
It is well known that $\mathrm{UT}_3(q)$ is a special $p$-group whose center is an elementary abelian $p$-group of order $q$.
When $q$ is an odd prime, $\mathrm{UT}_3(q)$ is an extraspecial group of order $q^3$ with exponent $q$.

\begin{cor}\label{cor:normalizer-quotient-structure}
Let $p$ be a prime, let $G$ be a finite group with $\mathrm{O}_{p'}(G)=1$, and let $P\in\mathrm{Syl}_p(G)$.
Set $O_G(P)=\mathrm{N}_G(P)/P\mathrm{C}_G(P)$.
Suppose that $|\mathrm{Irr}_p(B_0(G))|=1$.
Then the structures of $P$ and $O_G(P)$ are as follows, with the numbering of Theorem~\ref{thm3}:
\begin{enumerate}[itemsep=0pt,topsep=0pt,label=\emph{(\arabic*)}]
\item $P=G$ is an extraspecial $2$-group, and $O_G(P)$ is trivial.
\item $P\cong\mathsf{D}_8$, and $O_G(P)$ is trivial.
\item $P$ is an extraspecial $3$-group of order $27$ with exponent $3$, and $O_G(P)$ is isomorphic to $\mathsf{C}_2$.
\item $P$ is the semi-extraspecial normal Sylow subgroup in the decomposition $G=P\rtimes H$ from Theorem~\ref{thm3}(4), and $O_G(P)$ is isomorphic to the complement $H$.
\item The subgroup $V$ in Theorem~\ref{thm3}(5) is contained in $P$, with
	$V$ an elementary abelian $p$-group of order $q^{2}$,
	$P/V$ an elementary abelian $p$-group of order $q$, while $O_G(P)$ is isomorphic to $\mathsf{C}_{q-1}$.
\item For the two families with socle $\mathrm{PSL}_2(q)$ and for $G\cong\mathsf{A}_7$, one has $P\cong\mathsf{D}_8$ and $O_G(P)$ is trivial.
For $G\cong\mathrm{PSL}_3(4)$, one has $P\cong\mathrm{UT}_3(4)$ and $O_G(P)$ is isomorphic to $\mathsf{C}_3$.
\item $P$ is an extraspecial $3$-group of order $27$ with exponent $3$, and $O_G(P)$ is isomorphic to $\mathsf{C}_2$.
\item $P$ is the non-abelian metacyclic group of order $p^{3}$, and $O_G(P)$ is isomorphic to $\mathsf{C}_{p-1}$.
\end{enumerate}
In particular, if $P$ is not normal in $G$, then $O_G(P)$ is cyclic.
\end{cor}

\begin{proof}
Theorem~\ref{thm3} reduces the proof to the eight listed cases.

In cases~(1) and~(2), the assertion is immediate.
Indeed, in case~(1), $G=P$, so $O_G(P)=1$.
In case~(2), $P\cong\mathsf{D}_8$, and hence $O_G(P)$ is an odd-order subgroup of $\mathrm{Out}(\mathsf{D}_8)\cong\mathsf{C}_2$.
Thus $O_G(P)=1$.
Case (3) follows directly via verification by $\mathsf{GAP}$ \cite{GAP}.
Case~(8) follows directly from Theorem~\ref{thm3}(8).

For case~(5), let $V$ be the normal elementary abelian subgroup from Theorem~\ref{thm3}(5),
let $\pi$ be an epimorphism from $G$
onto $\mathrm{SL}_2(q)$,
and set $U=\pi(P)\in\mathrm{Syl}_p(\mathrm{SL}_2(q))$.
Then $P=\pi^{-1}(U)$, so
$V$ is an elementary abelian $p$-group of order $q^{2}$,
and $P/V\cong U$ is an elementary abelian $p$-group of order $q$.
Moreover,
\[
\mathrm{N}_G(P)/P\cong\mathrm{N}_{\mathrm{SL}_2(q)}(U)/U\cong\mathsf{C}_{q-1}.
\]
Furthermore, the action of $G/V$ on $V$ is faithful, so $\mathrm{C}_G(V)=V$ and hence $\mathrm{C}_G(P)\leq V\leq P$.
Therefore $O_G(P)\cong\mathsf{C}_{q-1}$.

In case~(4), $P\unlhd G=P\rtimes H$, so $\mathrm{N}_G(P)=G$.
Suppose that $xh\in\mathrm{C}_G(P)$, where $x\in P$ and $h\in H$.
Then the automorphism of $P$ induced by $h$ is inner, so $h$ centralizes $P'\leq\mathrm{Z}(P)$.
Since $P'H$ is a Frobenius group, $h=1$.
Thus $\mathrm{C}_G(P)=\mathrm{Z}(P)$ and $O_G(P)= G/P\cong H$.

In case~(6), the groups in the two families with socle $\mathrm{PSL}_2(q)$ and the group $\mathsf{A}_7$ have $P\cong\mathsf{D}_8$.
The argument used in case~(2) gives $O_G(P)=1$ for these groups.
If $G\cong\mathrm{PSL}_3(4)$, then $P\cong\mathrm{UT}_3(4)$ and $\mathrm{N}_G(P)=P\rtimes T$, where $T$ is the diagonal torus of order $(4-1)^2/\gcd(3,4-1)=3$.
The action of $T$ on $P$ is faithful, so $\mathrm{C}_G(P)\leq P$.
Consequently, $O_G(P)\cong T\cong\mathsf{C}_3$.

In case~(7), $G=H\mathrm{C}_G(P)$, where $H=\mathrm{PGL}_3^{\epsilon}(q)$ and $3\parallel q-\epsilon$.
This condition implies that the field degree of $q$ is prime to $3$.
Since $G/H$ embeds in the field-graph outer automorphism group, $3\nmid|G:H|$ and $P\in\mathrm{Syl}_3(H)$.
Since $\mathrm{N}_G(P)=\mathrm{N}_H(P)\mathrm{C}_G(P)$, we have
\[
O_G(P)\cong\mathrm{N}_H(P)/P\mathrm{C}_H(P)=O_H(P).
\]
Let $\widetilde{H}=\mathrm{GL}_3^{\epsilon}(q)$, let $Z=\mathrm{Z}(\widetilde{H})$, and let $\pi:\widetilde{H}\to H$ be the natural epimorphism.
Let $D$ be the diagonal torus of $\widetilde{H}$, let $R\in\mathrm{Syl}_3(D)$, and let $\widetilde{w}$ be the permutation matrix corresponding to $(1\,2\,3)$.
By the Sylow subgroup description in \cite{weir55}, after conjugating $P$ we may assume that
\[
\widetilde{P}=R\rtimes\langle\widetilde{w}\rangle\cong\mathsf{C}_3\wr\mathsf{C}_3,
\qquad P=\pi(\widetilde{P}).
\]
Set $T=\pi(D)$, $Q=\pi(R)$, and $w=\pi(\widetilde{w})$.
Then $T\cong\mathsf{C}_{q-\epsilon}\times\mathsf{C}_{q-\epsilon}$, $Q\cong\mathsf{C}_3\times\mathsf{C}_3$, and $P=Q\rtimes\langle w\rangle\cong\widetilde{P}/\mathrm{Z}(\widetilde{P})$ is {an} extraspecial 3-group of order $27$ and exponent $3$.

The monomial matrices give $\mathrm{N}_H(Q)=T\rtimes W$ and $\mathrm{C}_H(Q)=T$, where $W\cong\mathsf{S}_3$ is the image of the group of all permutation matrices in $\widetilde{H}$.
Moreover, $R=\mathrm{C}_{\widetilde{P}}(\widetilde{P}')$ is characteristic in $\widetilde{P}$, which is the unique Sylow $3$-subgroup of $\pi^{-1}(P)=\widetilde{P}\times\mathrm{O}_{3'}(Z)$.
Thus every lift of an element of $\mathrm{N}_H(P)$ normalizes $R$, and hence $\mathrm{N}_H(P)\leq T\rtimes W$.
The cyclic permutation of diagonal entries gives $\mathrm{C}_T(w)=\mathrm{Z}(P)\cong\mathsf{C}_3$.
For $t\in T$, the condition $t\in\mathrm{N}_H(P)$ is equivalent to $[t,w]\in Q$, which forces
the Hall $3'$-subgroup of $\langle t\rangle$
to centralize $w$ and hence to be trivial.
Consequently, $\mathrm{N}_T(P)=Q$.
Since $W$ normalizes $P$, we obtain that
$\mathrm{N}_H(P)=Q\rtimes W$
and $\mathrm{C}_H(P)=\mathrm{C}_T(w)=\mathrm{Z}(P)$.
As $\langle w\rangle$ has index 2 in $W$, it follows that
\[
O_G(P)\cong O_H(P)\cong W/\langle w\rangle\cong\mathsf{C}_2,
\]
as required.
\end{proof}

It remains to prove Corollary~\ref{corB}.

\begin{proof}[Proof of Corollary~\ref{corB}]
If the principal $p$-block of $G$ contains no irreducible character of degree divisible by $p$, then $P$ is abelian by \cite[Theorem~A]{malle21}.
Suppose that it contains exactly one such character.
Factoring out $\mathrm{O}_{p'}(G)$ does not change the isomorphism type of $P$ or the principal-block characters, so Theorem~\ref{thm3} and Corollary~\ref{cor:normalizer-quotient-structure} apply.
In cases (1), (3), (4), and (7), the group $P$ has nilpotency class at most two; in case (5), both $V$ and $P/V$ are abelian, so $P$ is metabelian; in cases (2) and (6), it is either dihedral of order $8$ or isomorphic to $\mathrm{UT}_3(4)$, again of class at most two; and in case (8), it is metacyclic.
Hence $P$ is metabelian in every case.
\end{proof}

\section*{Acknowledgement}

No AI tool contributed to the mathematical reasoning, proof construction, or content of this work.
The authors gratefully acknowledge the support of the NSF of China (No. 12671032, 12501029).
The authors would like to thank Professor Silvio Dolfi for helpful conversations on $p$-semiregular partitions for permutation groups.

\end{document}